\documentclass[11pt,reqno]{amsart}
\usepackage{amsmath,amssymb,amsthm,mathtools}
\usepackage[letterpaper,margin=1in,headheight=14pt]{geometry}
\usepackage{microtype}
\allowdisplaybreaks[2]
\usepackage{enumerate}
\usepackage[x11names]{xcolor}
\definecolor{linkink}{RGB}{18,60,108}
\usepackage[colorlinks=true,linkcolor=linkink,citecolor=linkink,urlcolor=linkink,
  pdfauthor={Jian Liang, Zongyan Lv, Zhongwei Tang},pdftitle={Construction and Morse index of multi-bubble solutions on the Heisenberg group}]{hyperref}

\newtheorem{theorem}{Theorem}[section]
\newtheorem{proposition}[theorem]{Proposition}
\newtheorem{lemma}[theorem]{Lemma}
\newtheorem{corollary}[theorem]{Corollary}
\theoremstyle{definition}

\newtheorem{remark}[theorem]{Remark}
\numberwithin{equation}{section}

\newcommand{\Hn}{\mathbb{H}^n}
\newcommand{\R}{\mathbb{R}}
\newcommand{\C}{\mathbb{C}}
\newcommand{\eps}{\epsilon}
\newcommand{\Lap}{\Delta_{H}}
\newcommand{\nH}{\nabla_{H}}
\newcommand{\cB}{\mathcal{B}}
\newcommand{\cD}{\mathcal{D}}
\newcommand{\cI}{\mathcal{I}}
\newcommand{\cP}{\mathsf{P}}
\newcommand{\wP}{\mathcal{P}}
\newcommand{\cQ}{\mathsf{Q}}
\newcommand{\wQ}{\mathcal{Q}}
\newcommand{\cA}{\mathsf{A}}
\newcommand{\bc}{\mathbf{c}}
\newcommand{\bd}{\mathbf{d}}
\newcommand{\dscale}{\widehat{\mathbf{d}}}
\newcommand{\Ostar}{\Omega_*}
\newcommand{\cU}{\mathcal{U}}
\newcommand{\Atwo}{\mathcal{A}_2}
\newcommand{\fS}{\mathcal{S}_2}
\newcommand{\fg}{\mathfrak{g}}
\newcommand{\bL}{\boldsymbol{\Lambda}}
\newcommand{\bw}{\mathbf{w}}
\newcommand{\bG}{\mathbf{G}}
\newcommand{\tW}{\widetilde{W}}
\newcommand{\tu}{\widetilde{u}}
\newcommand{\tv}{\widetilde{v}}
\newcommand{\Ss}{S^{1}_{0}(\Omega)}
\newcommand{\ind}{\operatorname{ind}}
\newcommand{\diag}{\operatorname{diag}}
\newcommand{\loc}{\mathrm{loc}}

\title[Multi-bubble solutions on the Heisenberg group]{Construction and Morse index of multi-bubble solutions\\ for slightly subcritical equations\\ on the Heisenberg group}
\author[J. Liang]{Jian Liang}
\address[J. Liang]{School of Mathematical Sciences, Laboratory of Mathematics and Complex Systems, MOE, Beijing Normal University, Beijing 100875, China}
\email{liangjian2020@amss.ac.cn}

\author[Z. Lv]{Zongyan Lv}
\address[Z. Lv]{School of Mathematics and Physics, University of Science and Technology Beijing, Beijing 100083, P.R. China}
\email{zongyanlv0535@163.com}

\author[Z. Tang]{Zhongwei Tang}
\address[Z. Tang]{School of Mathematical Sciences, Laboratory of Mathematics and Complex Systems, MOE, Beijing Normal University, Beijing 100875, China}
\email{tangzw@bnu.edu.cn}
\date{}

\begin{document}

\begin{abstract}
We construct positive solutions with $m$ interior bubbles for a slightly subcritical Dirichlet problem on a bounded domain in the Heisenberg group $\mathbb{H}^n$. The concentration parameters converge to a prescribed isolated critical point of nonzero local degree or approach a prescribed compact $C^0$-stable critical set of the reduced energy $\Upsilon_m$.
For families with distinct interior limiting centres and positive limiting rescaled widths, we study the first $(2n+3)m$ eigenpairs of the weighted linearization.
At a nondegenerate limiting critical point $x^*$, the solutions are nondegenerate for small $\epsilon$ and have Morse index $m+\mathrm{ind}_{\Upsilon_m}(x^*)$. On the spectral subspace near one, the second variation in a basis of projected symmetry derivatives has matrix $\frac{\epsilon}{2}\mathcal{H}+o(\epsilon)$, where $\mathcal{H}$ is the Hessian of $\Upsilon_m$ in the scale and centre frame.
If the horizontal block of the translation matrix is invertible, the horizontal and vertical eigenvalues admit separate expansions at orders $\epsilon^{Q/(Q-2)}$ and $\epsilon^{(Q+2)/(Q-2)}$, respectively. We also construct nondegenerate solutions of index $m+1$ for which this block is singular.
\end{abstract}

\maketitle

\section{Introduction}

Let $\Omega$ be a bounded domain in the Heisenberg group $\Hn$, $n\ge1$, and let $Q=2n+2$ be its homogeneous dimension. We consider the slightly subcritical problem
\begin{equation}\label{eq:main}
 \begin{cases}
 -\Lap u=u^{p-\eps},\quad u>0 &\text{in }\Omega,\\
 u\in \Ss,
 \end{cases}
 \qquad p=\dfrac{Q+2}{Q-2},\qquad 0<\eps\ll1 .
\end{equation}
Here $\Lap$ is the sub-Laplacian and $\Ss$ is the completion of $C^\infty_c(\Omega)$ in the norm $\|\nH u\|_2$. We study the existence and Morse index of solutions concentrating at $m$ distinct interior points as $\eps\to0$.

For the Euclidean problem, Brezis and Peletier \cite{BP} studied concentration in a ball. Rey \cite{Rey90} and Han \cite{Han} related the location of a single blow-up point to the Robin function. For several bubbles, Bahri, Li and Rey \cite{BLR} and Rey \cite{Rey99} identified a reduced function of the centres and scales. Musso and Pistoia \cite{MP} constructed solutions near stable critical configurations.

Grossi and Pacella \cite{GP} studied the Morse index of a single bubble. In dimension $N$, Choi, Kim and Lee \cite{CKL} obtained asymptotic expansions for the first $(N+2)m$ eigenvalues and described the corresponding eigenfunctions. They expressed bounds for the Morse index in terms of a symmetric matrix involving the Green function, the Robin function and their derivatives.

On $\Hn$, Jerison and Lee \cite{JL} determined the extremals of the sharp Sobolev inequality. Malchiodi and Uguzzoni \cite{MU} proved their nondegeneracy modulo translations and dilations. For global compactness we refer to Citti and Uguzzoni \cite{CU} and Palatucci, Piccinini and Temperini \cite{PPT}. On smooth bounded domains without characteristic boundary points, Maalaoui, Martino and Pistoia \cite{MMP} constructed solutions concentrating at a nondegenerate critical point of the Robin function. For centred-symmetric normalized maximizers in a Kor\'anyi ball, Palatucci and Piccinini \cite{PP} obtained the blow-up rate and the exterior limit under a uniform bound near the boundary.

Under the Heisenberg dilations $\delta_s(z,t)=(sz,s^2t)$, the $2n$ horizontal translation fields have degree one and the vertical field has degree two. The two degrees give different orders in the eigenvalue expansions. A vertical eigenfunction may nevertheless have a limit away from the centres involving horizontal derivatives of the Green function.

\subsection{Multi-bubble solutions}

Write $\eta=(z,t)\in\C^n\times\R$, $z=x+iy$, and denote the group operation by $\circ$ as in \eqref{eq:law}. For $\lambda>0$ and $\xi\in\Hn$ set
\begin{equation}\label{eq:bubble}
 U_{\lambda,\xi}(\eta)=\lambda^{-\frac{Q-2}{2}}
 U\big(\delta_{1/\lambda}(\xi^{-1}\circ\eta)\big),\qquad
 U(z,t)=U_{1,0}(z,t)=\frac{c_0}{((1+|z|^2)^2+t^2)^{n/2}},
\end{equation}
where $c_0=(2n)^n$. These functions solve $-\Lap U_{\lambda,\xi}=U_{\lambda,\xi}^p$ in $\Hn$. Their Dirichlet projections are defined by
\[
  -\Lap PU_{\lambda,\xi}=U_{\lambda,\xi}^p\quad\text{in }\Omega,\qquad
  PU_{\lambda,\xi}\in\Ss .
\]
Put $\alpha_0=1/(Q-2)$. An $m$-bubble family of solutions of \eqref{eq:main} has the form
\begin{equation}\label{eq:profile}
 u_\eps=\sum_{i=1}^mPU_{\lambda_{i\eps}\eps^{\alpha_0},\xi_{i\eps}}+R_\eps,
 \qquad \|R_\eps\|_{\Ss}=o(1),
\end{equation}
where $\lambda_{i\eps}\to\lambda_{i0}>0$ and $\xi_{i\eps}\to\xi_{i0}\in\Omega$, with $\xi_{i0}\ne\xi_{j0}$ for $i\ne j$. We use the parameter space
\[
\mathcal X=\{(\lambda,\xi)\in(0,\infty)^m\times\Omega^m:
                  \xi_i\ne\xi_j\text{ for }i\ne j\}.
\]

Let $G(\xi,\eta)$ denote the Dirichlet Green function of $-\Lap$ in $\Omega$ and $\Gamma(\zeta)=\gamma_Q|\zeta|^{2-Q}$ the fundamental solution of $-\Lap$ on $\Hn$ \cite{Fo73}, where $|(z,t)|=(|z|^4+t^2)^{1/4}$. Write $\Gamma_\xi=\Gamma(\xi^{-1}\circ\cdot)$. The regular part of $G$ and the Robin function are
\[
 H(\xi,\eta)=\Gamma(\eta^{-1}\circ\xi)-G(\xi,\eta),\qquad
 \tau(\xi)=H(\xi,\xi).
\]
In the notation of \cite{CKL}, we define the reduced energy on $\mathcal X$ by
\begin{equation}\label{eq:Ups}
\Upsilon_m(\lambda,\xi)=c_1\Big(\sum_{i=1}^m\tau(\xi_i)\lambda_i^{Q-2}-\sum_{i\ne j}G(\xi_i,\xi_j)(\lambda_i\lambda_j)^{\frac{Q-2}{2}}\Big)-c_2\sum_{i=1}^m\log\lambda_i ,
\end{equation}
where
\begin{equation}\label{eq:const}
\begin{gathered}
 C_2=\int_{\Hn}U^p,\qquad S_U=\int_{\Hn}U^{p+1},\qquad
 C_0=\frac{(Q-2)S_U}{2QC_2^2},\\
 c_1=C_2^2,\qquad c_2=(Q-2)C_0c_1=\frac{(Q-2)^2}{2Q}S_U .
\end{gathered}
\end{equation}

The interaction sum counts ordered pairs. For the normalization of $c_2$ see Appendix~\ref{app:const}.

By Proposition~\ref{prop:crit}, the limit $(\lambda_0,\xi_0)$ in \eqref{eq:profile} is a critical point of $\Upsilon_m$. Gradients and degrees are taken in ordinary coordinates on $\mathcal X$.

Let $\mathcal O\Subset\mathcal X$ be open and $\mathcal S\subset\mathcal O$ a nonempty compact set of critical points of $\Upsilon_m$. We call $\mathcal S$ \emph{$C^0$-stable} if for every open neighbourhood $\mathcal O'\subset\mathcal O$ of $\mathcal S$ there is a $\delta>0$ with the following property. Every $g\in C^1(\mathcal O)\cap C^0(\overline{\mathcal O})$ satisfying $\|g-\Upsilon_m\|_{C^0(\overline{\mathcal O})}<\delta$ has a critical point in $\mathcal O'$. For instance, if $\min_{\overline{\mathcal O}}\Upsilon_m<\min_{\partial\mathcal O}\Upsilon_m$, the set of minimizers is stable by compactness. The analogous assertion holds for maxima.
\pagebreak[3]

\begin{theorem}\label{thm:ex}
Let $\Omega\subset\Hn$ be a bounded domain and $m\ge1$. In each of the following cases, for all sufficiently small $\eps>0$ there are parameters $x_\eps=(\lambda_\eps,\xi_\eps)\in\mathcal X$ and a positive solution of \eqref{eq:main} of the form
\begin{equation}\label{eq:construction}
\begin{gathered}
 u_\eps=\sum_{i=1}^m PU_{\theta_i,\xi_{i\eps}}+\phi_\eps,\qquad
 \theta_i=\lambda_{i\eps}\eps^{\alpha_0},\\
 \|\phi_\eps\|_{\Ss}\le C\varsigma_\eps,\qquad
 \varsigma_\eps=\big(\eps+\eps^{\frac{Q+2}{2(Q-2)}}\big)|\log\eps|
                 =o(\eps^{1/2}).
\end{gathered}
\end{equation}
\begin{enumerate}[(i)]
\item If $x^*\in\mathcal X$ is an isolated critical point of $\Upsilon_m$ with
$\deg(\nabla\Upsilon_m,B_\rho(x^*),0)\ne0$ for all sufficiently small Euclidean balls about $x^*$, then $x_\eps\to x^*$. This includes every nondegenerate critical point.
\item If $\mathcal S\subset\mathcal O\Subset\mathcal X$ is a $C^0$-stable critical set, then $\operatorname{dist}(x_\eps,\mathcal S)\to0$. Every sequence $\eps_j\to0$ admits a subsequence along which $x_{\eps_j}$ converges to a point of $\mathcal S$.
\end{enumerate}
\end{theorem}

In part~\textup{(ii)}, \eqref{eq:profile} holds along each subsequence on which the parameters converge.

\subsection{The linearized problem and the first \texorpdfstring{$m$}{m} eigenvalues}

For any family satisfying \eqref{eq:profile}, consider the weighted eigenvalue problem
\begin{equation}\label{eq:eig}
 -\Lap v=\mu(p-\eps)u_\eps^{p-1-\eps}v\quad\text{in }\Omega,\qquad v\in\Ss .
\end{equation}
List the eigenvalues $0<\mu_{1\eps}<\mu_{2\eps}\le\cdots$ with multiplicities. Choose eigenfunctions $v_{\ell\eps}$ orthogonal in $L^2(\Omega,u_\eps^{p-1-\eps}\,d\eta)$ with $\|v_{\ell\eps}\|_\infty=1$. For $\theta_i$ as in \eqref{eq:construction}, set
\begin{equation}\label{eq:vtilde}
 \tv_{\ell i\eps}(\zeta)=v_{\ell\eps}(\xi_{i\eps}\circ\delta_{\theta_i}\zeta),
 \qquad \zeta\in\Omega_{i\eps}=\delta_{1/\theta_i}(\xi_{i\eps}^{-1}\circ\Omega).
\end{equation}
Eigenvalue expansions hold for the full family. Eigenfunction limits are taken along a common subsequence, since the basis of a multiple eigenspace may vary. Put
\begin{equation}\label{eq:Lambda}
 \Lambda_i=\lambda_{i0}^{\frac{Q-2}{2}},\quad
 \bL=\diag(\Lambda_i)_{i=1}^m,\quad
 G_{ij}=G(\xi_{i0},\xi_{j0})\ (i\ne j),\quad \tau_i=\tau(\xi_{i0}).
\end{equation}
Away from the limiting centres, write
\[
 \Ostar=\Omega\setminus\{\xi_{10},\ldots,\xi_{m0}\},\qquad
 \bG(\xi)=\big(G(\xi,\xi_{10}),\ldots,G(\xi,\xi_{m0})\big).
\]

Let $\rho^1_1\le\cdots\le\rho^1_m$ be the eigenvalues of the symmetric matrix
\begin{equation}\label{eq:A1}
 (\mathcal A_1)_{ij}=
 \begin{cases}
 -\Lambda_i\Lambda_jG_{ij}& i\ne j,\\
 \Lambda_i^2\tau_i-C_0 & i=j .
 \end{cases}
\end{equation}

\begin{theorem}\label{thm:1}
For $1\le\ell\le m$ we have
\begin{equation}\label{eq:thm1}
 \mu_{\ell\eps}=\frac1p+\left(\frac{1}{p^2}+\frac{C_2^2}{pS_U}\rho^1_\ell\right)\eps+o(\eps).
\end{equation}
There exist constants $c_{\ell i}$ such that
\begin{equation}\label{eq:firstprofiles}
 \tv_{\ell i\eps}\longrightarrow c_{\ell i}U
 \quad\text{in }C^1_\loc(\Hn),\qquad
 \eps^{-1}v_{\ell\eps}\longrightarrow C_2\bG\bL\bc_\ell
 \quad\text{in }C^\infty_\loc(\Ostar).
\end{equation}
The first convergence also holds weakly in $D^{1,2}(\Hn)$ after extension by zero. The column vectors $\bc_\ell=(\Lambda_i c_{\ell i})_{i=1}^m$ form an orthogonal eigenbasis of $\mathcal A_1$, with $\mathcal A_1\bc_\ell=\rho^1_\ell\bc_\ell$. In particular, $\mu_{1\eps}=1/(p-\eps)$ exactly.
\end{theorem}

The scale equations (C1) in \eqref{eq:C12} give zero row sums in \eqref{eq:A1}. Thus for $a\in\R^m$,
\begin{equation}\label{eq:graph}
 a^T\mathcal A_1 a=\frac12\sum_{i\ne j}\Lambda_i\Lambda_jG_{ij}(a_i-a_j)^2 .
\end{equation}
Since $G_{ij}>0$ for $i\ne j$, $\mathcal A_1$ is a weighted graph Laplacian with simple eigenvalue zero. Thus $\bc_1$ is parallel to $(1,\ldots,1)^T$ and $\rho^1_\ell>0$ for $2\le\ell\le m$.

\subsection{The next \texorpdfstring{$(2n+1)m$}{(2n+1)m} eigenvalues and eigenfunctions}

Write $W_a$ and $\tW_a$ for the left- and right-invariant fields in \eqref{eq:fields} and \eqref{eq:right}, respectively. In the order $X_1,\ldots,X_n,Y_1,\ldots,Y_n,T$, the index sets and homogeneous degrees are
\[
 \cI=\{1,\ldots,2n+1\},\qquad \cI_h=\{1,\ldots,2n\},\qquad
 k_a=1\ (a\in\cI_h),\quad k_{2n+1}=2.
\]
A superscript $(s)$ indicates differentiation in the $s$-th variable. Write $\mathbf W_{ba}=(W_bW_a+W_aW_b)/2$. We order $(i,a)$ with the horizontal indices first and use $h,v$ for the horizontal and vertical blocks.

Define the symmetric $m\times m$ matrices
\begin{equation}\label{eq:M}
 (\mathcal M_2)_{ij}=\begin{cases}-G_{ij}&i\ne j,\\ \tau_i&i=j,\end{cases}
 \qquad \mathcal M_1=\mathcal M_2+C_0\bL^{-2}.
\end{equation}
By \eqref{eq:A1} and \eqref{eq:graph}, $\bL\mathcal M_2\bL=\mathcal A_1+C_0 I_m>0$, so both matrices are positive definite. Put
\[
 w_{(j,a)}=\Lambda_j\lambda_{j0}^{k_a},\qquad
 \bw=\diag(w_{(j,a)}),\qquad
 \bG_\bullet(\xi)=\big(W_a^{(2)}G(\xi,\xi_{j0})\big)_{(j,a)} .
\]
Denote the horizontal part of $\bG_\bullet$ by $\bG_h$ and the two diagonal blocks of $\bw$ by $\bw_h,\bw_v$. The mixed derivatives in the scale and centre variables determine the $m\times(2n+1)m$ matrix
\begin{equation}\label{eq:P}
 \wP_{i,(j,a)}=w_{(j,a)}
 \begin{cases}
 W_a^{(2)}G(\xi_{i0},\xi_{j0})& i\ne j,\\
 -\tfrac12 W_a\tau(\xi_{i0}) & i=j.
 \end{cases}
\end{equation}
Let $\wP_h$ consist of the horizontal columns of $\wP$. Define
\begin{equation}\label{eq:C5}
 C_5^h=\int_{\Hn}U^{p-1}(\tW_1U)^2,\qquad
 C_5^v=\int_{\Hn}U^{p-1}(TU)^2=\tfrac14 C_5^h,\qquad
 \mathsf C=\diag(C_5^h I_{2nm},C_5^v I_m).
\end{equation}

\begin{theorem}\label{thm:profiles}
For $m<\ell\le(2n+2)m$ we have $\mu_{\ell\eps}\to1$. There exist $d_{\ell,i,a}\in\R$ such that, with $\bd_\ell=(\Lambda_i d_{\ell,i,a})_{(i,a)}=(\bd^h_\ell,\bd^v_\ell)$,
\begin{align}
 \tv_{\ell i\eps}&\longrightarrow-\sum_{a\in\cI}d_{\ell,i,a}\tW_a U
       &&\text{in }C^1_\loc(\Hn),\label{eq:thm2lim}\\
 \eps^{-\frac{Q-1}{Q-2}}v_{\ell\eps}
 &\longrightarrow C_2\big(\bG \mathcal M_1^{-1}\wP_h+\bG_h\bw_h\big)\bd^h_\ell
       &&\text{in }C^\infty_\loc(\Ostar).\label{eq:thm2far}
\end{align}
The vectors $\bd_\ell$ form a $\mathsf C$-orthogonal basis of $\R^{(2n+1)m}$.
\end{theorem}

The limit in \eqref{eq:thm2far} depends only on $\bd^h_\ell$. To distinguish the horizontal and vertical modes, define the symmetric matrix $\wQ$ by
\begin{equation}\label{eq:Q}
 \frac{\wQ_{(i,b),(j,a)}}{w_{(i,b)}w_{(j,a)}}=
 \begin{cases}
 W_b^{(1)}W_a^{(2)}G(\xi_{i0},\xi_{j0}) & i\ne j,\\[3pt]
 -\tfrac12\mathbf W_{ba}\tau(\xi_{i0})+
 \displaystyle\sum_{k\ne i}\frac{\Lambda_k}{\Lambda_i}\mathbf W_{ba}^{(1)}G(\xi_{i0},\xi_{k0}) & i=j.
 \end{cases}
\end{equation}
As in \cite{CKL}, the matrix for translations is
\begin{equation}\label{eq:A2}
 \Atwo=\wP^T \mathcal M_1^{-1}\wP+\wQ .
\end{equation}
In the decomposition into horizontal and vertical variables we write
\begin{equation}\label{eq:blocks}
 \Atwo=\begin{pmatrix}\mathcal A_{2,hh}&\mathcal A_{2,hv}\\ \mathcal A_{2,vh}&\mathcal A_{2,vv}\end{pmatrix}
 \quad\text{on }\R^{2nm}\times\R^m .
\end{equation}
For the separate translation expansions we assume
\begin{equation*}\tag{N}\label{eq:N}
 \det\mathcal A_{2,hh}\ne0 .
\end{equation*}
Let $\mathcal H$ denote the Hessian of $\Upsilon_m$ at the limiting critical point in the frame $\partial_{\Lambda_i},W_a^{(\xi_i)}$. By Lemma~\ref{lem:hess}, \eqref{eq:N} is equivalent to invertibility of the principal block $\mathcal H_{\{0,h\}}$ in the scale and horizontal variables.

Let $\rho^2_{h,1}\ge\cdots\ge\rho^2_{h,2nm}$ be the eigenvalues of $\mathcal A_{2,hh}$, $k_+=\#\{k:\rho^2_{h,k}>0\}$, and put
\[
 b_h=\frac{C_2^2}{pC_5^h},\qquad b_v=\frac{C_2^2}{pC_5^v}=4b_h .
\]

\begin{theorem}\label{thm:2}
Assume \eqref{eq:N}. For $1\le k\le2nm$ set $\ell=\ell(k)=m+k$ if $k\le k_+$ and $\ell=\ell(k)=2m+k$ if $k>k_+$. Then
\begin{equation}\label{eq:thm2}
 \mu_{\ell\eps}=1-b_h\rho^2_{h,k}\eps^{\frac{Q}{Q-2}}
                      +o\big(\eps^{\frac{Q}{Q-2}}\big).
\end{equation}
In Theorem~\ref{thm:profiles} we have $\bd^v_\ell=0$ for these indices. The vectors $\bd^h_\ell$ form an orthogonal eigenbasis of $\mathcal A_{2,hh}$ with $\mathcal A_{2,hh}\bd^h_\ell=\rho^2_{h,k}\bd^h_\ell$.
\end{theorem}

The vertical modes depend on the Schur complement
\begin{equation}\label{eq:schur}
 \fS=\Atwo/\mathcal A_{2,hh}=\mathcal A_{2,vv}-\mathcal A_{2,vh}\mathcal A_{2,hh}^{-1}\mathcal A_{2,hv}
\end{equation}
with eigenvalues $\rho^2_{v,1}\ge\cdots\ge\rho^2_{v,m}$.

\begin{theorem}\label{thm:3}
Assume \eqref{eq:N}. For $1\le k\le m$ set $\ell=m+k_++k$. Then
\begin{equation}\label{eq:thm3}
 \mu_{\ell\eps}=1-b_v\rho^2_{v,k}\eps^{\frac{Q+2}{Q-2}}
                     +o\big(\eps^{\frac{Q+2}{Q-2}}\big).
\end{equation}
For these indices $\bd^h_\ell=0$ in Theorem~\ref{thm:profiles}, so $\tv_{\ell i\eps}\to-d_{\ell,i,2n+1}TU$. The vectors $\bd^v_\ell$ form an orthogonal eigenbasis of $\fS$ with $\fS\bd^v_\ell=\rho^2_{v,k}\bd^v_\ell$. If $e_\ell=-\mathcal A_{2,hh}^{-1}\mathcal A_{2,hv}\bd^v_\ell$, then for every sufficiently small fixed $r>0$,
\begin{equation}\label{eq:thm3mix}
 \eps^{-\frac{Q}{Q-2}}\left(
 \int_{B(\xi_{i\eps},r)}(\xi_{i\eps}^{-1}\circ\eta)_a
    u_\eps^{p-1-\eps}v_{\ell\eps}\,d\eta\right)_{(i,a),\,a\in\cI_h}
 \longrightarrow\frac{C_2}{p}\bw_h e_\ell ,
\end{equation}
and in $C^\infty_\loc(\Ostar)$,
\begin{equation}\label{eq:thm3far}
 \eps^{-\frac{Q}{Q-2}}v_{\ell\eps}
 \longrightarrow C_2\big(\bG \mathcal M_1^{-1}\wP+\bG_\bullet\bw\big)
               \begin{pmatrix}e_\ell\\ \bd^v_\ell\end{pmatrix}.
\end{equation}
\end{theorem}

Although $\bd^h_\ell=0$ for a vertical mode, the horizontal moments in \eqref{eq:thm3mix} contribute to \eqref{eq:thm3far} through $e_\ell$. Eliminating the horizontal variables in the eigenvalue equation gives the same coefficient and the Schur complement \eqref{eq:schur}. If $\rho^2_{v,k}=0$, the expansion gives only $\mu_{\ell\eps}-1=o(\eps^{(Q+2)/(Q-2)})$.

\subsection{Dilation eigenvalues and the Morse index}

The $m$ dilation modes are determined by
\begin{equation}\label{eq:A13}
 \mathcal A_3=\bL \mathcal M_1\bL=\mathcal A_1+2C_0 I_m,\qquad
 \rho^3_k=\rho^1_k+2C_0>0\quad(1\le k\le m),
\end{equation}
where the $\rho^3_k$ are listed in nondecreasing order. With $\cD$ as in \eqref{eq:dil}, set
\begin{equation}\label{eq:Z0}
 Z_0=\cD U+\tfrac{Q-2}{2}U
 =-\left.\frac{\partial U_{\lambda,0}}{\partial\lambda}\right|_{\lambda=1},
 \qquad C_4=\int_{\Hn}U^{p-1}Z_0^2 ,
\end{equation}
and
\begin{equation}\label{eq:b}
 C_3=\frac{(Q-2)^2}{2(Q+2)}C_2,\qquad
 b_3=\frac{(Q-2)C_2C_3}{2C_4}.
\end{equation}

\begin{theorem}\label{thm:4}
For $1\le k\le m$ and $\ell=(2n+2)m+k$,
\begin{equation}\label{eq:thm4}
 \mu_{\ell\eps}=1+b_3\rho^3_k\eps+o(\eps).
\end{equation}
There are constants $d_{\ell,i,0}$ such that, with $\dscale_\ell=(\Lambda_i d_{\ell,i,0})_i$,
\begin{equation}\label{eq:dilprofiles}
 \tv_{\ell i\eps}\longrightarrow
 d_{\ell,i,0}\left.\frac{\partial U_{\lambda,0}}{\partial\lambda}\right|_{\lambda=1}
 \quad\text{in }C^1_\loc(\Hn),\quad
 \eps^{-1}v_{\ell\eps}\longrightarrow p C_3\bG\bL\dscale_\ell
 \quad\text{in }C^\infty_\loc(\Ostar).
\end{equation}
The vectors $\dscale_\ell$ form an orthogonal eigenbasis of $\mathcal A_3$ and satisfy $\mathcal A_3\dscale_\ell=\rho^3_k\dscale_\ell$. The next eigenvalue satisfies $\liminf_{\eps\to0}\mu_{(2n+3)m+1,\eps}>1$.
\end{theorem}

Let $\ind(u_\eps)$ and $\ind_0(u_\eps)$ count the eigenvalues of \eqref{eq:eig} below one and at most one, respectively, with multiplicity. For a symmetric matrix $B$, $\ind(B)$ and $\ind_0(B)$ count its negative and nonpositive eigenvalues. A solution is nondegenerate if $1$ is not an eigenvalue of \eqref{eq:eig}.

\begin{theorem}\label{thm:index}
Let $u_\eps$ be a family as in \eqref{eq:profile} with limit $x^*=(\lambda_0,\xi_0)\in\mathcal X$. For all sufficiently small $\eps$,
\begin{equation}\label{eq:indexbounds}
 m+\ind(-\Atwo)\le \ind(u_\eps)\le \ind_0(u_\eps)
       \le m+\ind_0(-\Atwo)\le(2n+2)m.
\end{equation}
If $x^*$ is a nondegenerate critical point of $\Upsilon_m$, then $u_\eps$ is nondegenerate and
\begin{equation}\label{eq:morse}
 \ind(u_\eps)=m+\ind(-\Atwo)=m+\ind_{\Upsilon_m}(x^*),
\end{equation}
where $\ind_{\Upsilon_m}$ is the Morse index of the critical point. For every such $x^*$, Theorem~\ref{thm:ex}\textup{(i)} gives a family with this index.
\end{theorem}

Theorem~\ref{thm:index} holds without \eqref{eq:N}. Under \eqref{eq:N}, Lemma~\ref{lem:hess} also gives
\begin{equation}\label{eq:indexblocks}
 \ind(-\Atwo)=\ind(-\mathcal A_{2,hh})+\ind(-\fS).
\end{equation}

For $m=1$ write $\lambda=\lambda_{10}$ and $\xi^0=\xi_{10}$.

\begin{corollary}\label{cor:m1}
Let $m=1$. Then $\xi^0$ is a critical point of $\tau$ and $\lambda^{Q-2}=C_0/\tau(\xi^0)$. Let $\mathbf H=(\mathbf W_{ab}\tau(\xi^0))_{a,b\in\cI}$, $\mathbf H_{hh}$ its horizontal block and $\mathbf h=(\mathbf W_{a,2n+1}\tau(\xi^0))_{a\in\cI_h}$. If $\det\mathbf H\ne0$, then $u_\eps$ is nondegenerate and $\ind(u_\eps)=1+\ind_\tau(\xi^0)$.

If $\det\mathbf H_{hh}\ne0$, the $2n$ horizontal eigenvalues are $1+\frac{b_h}{2}\lambda^{Q}\nu_k\eps^{\frac{Q}{Q-2}}+o(\eps^{\frac{Q}{Q-2}})$, $\nu_k$ the eigenvalues of $\mathbf H_{hh}$, and the vertical one is
\begin{equation}\label{eq:m1v}
\mu=1+\frac{b_v}{2}\lambda^{Q+2}\Big(T^2\tau(\xi^0)-\mathbf h^{T}\mathbf H_{hh}^{-1}\mathbf h\Big)\eps^{\frac{Q+2}{Q-2}}+o\big(\eps^{\frac{Q+2}{Q-2}}\big).
\end{equation}

\end{corollary}

At the centre of a Kor\'anyi ball symmetry gives $\mathbf h=0$. In a ball with a small off-centre hole, $\tau$ has a nondegenerate minimum with $\mathbf h\ne0$ (Proposition~\ref{prop:ex-perforated}). For every $m$, Corollary~\ref{cor:ex-perforated} gives examples with $\fS-\mathcal A_{2,vv}>0$. Proposition~\ref{prop:singular-example} gives a nondegenerate critical point of index one at which \eqref{eq:N} fails.

The lower bound $m$ in \eqref{eq:indexbounds} is attained on the following connected domains.

\begin{corollary}\label{cor:koranyi}
Fix a unit vector $v\in\R^{2n}$, a radius $R>0$ and real numbers $s_1<\cdots<s_m$ with $s_{i+1}-s_i>2R$. Put $p_i=(s_iv,0)$ and
\[
 \Sigma=\{(sv,0):s_1\le s\le s_m\},\qquad
 \Omega_\varpi=\bigcup_{i=1}^m B(p_i,R)\ \cup\
 \{\xi:\operatorname{dist}(\xi,\Sigma)<\varpi\},
\]
where distance is measured in the Kor\'anyi gauge. For each sufficiently small $\varpi>0$ and all sufficiently small $\eps>0$ depending on $\varpi$, there is a nondegenerate solution of \eqref{eq:main} in $\Omega_\varpi$ of the form \eqref{eq:construction} and of Morse index $m$. Its limiting configuration $x_\varpi=(\lambda,\xi^0)$ satisfies $\xi_i^0\to p_i$ and $\lambda_i^{Q-2}\to C_0 R^{Q-2}/\gamma_Q$ as $\varpi\to0$.
\end{corollary}

\medskip
\noindent To compute the Morse index, we use the dilation and translation modes of the bubbles. We correct the corresponding derivatives of $u_\eps$ by Green functions and project them onto the spectral subspace near one. In this basis the second variation has matrix
\[
 \frac{\eps}{2}\mathcal H+o(\eps)
\]
by Proposition~\ref{prop:cluster-form}. Its inertia gives the index bounds in Theorem~\ref{thm:index}.

For the individual eigenvalues we normalize the basis according to the degrees of the derivatives. With $s=\eps^{1/(Q-2)}$, the resulting eigenvalue equation \eqref{eq:pencil} contains the diagonal matrix
\[
 D_s=\diag(I_m,sI_{2nm},s^2I_m).
\]
Elimination of the scale variables gives the matrix $-c_1\Atwo$ in \eqref{eq:first-schur} and eigenvalue shifts of size $O(\eps s^2)$. Under \eqref{eq:N}, elimination of the horizontal variables gives the Schur complement $\fS$ in the expansion at order $\eps s^4$ and determines $e_\ell$ in \eqref{eq:thm3far}.

The localized Pohozaev identity \eqref{eq:cutoff-P} gives both the critical point equations for the limiting configuration and the gradient expansion in Proposition~\ref{prop:ex-energy}.

\medskip
\noindent\textbf{Notation.}
In the proofs we abbreviate $\mu_{\ell\eps},v_{\ell\eps},\tv_{\ell i\eps}$ to $\mu_\ell,v_\ell,\tv_{\ell,i}$ and write $\lambda_i=\lambda_{i0}$, $\xi_i^0=\xi_{i0}$ for the limiting parameters.

For a multi-index $I=(a_1,\ldots,a_l)$ we write $W^I=W_{a_1}\cdots W_{a_l}$ and $\deg I=\sum_j k_{a_j}$. The Folland--Stein spaces $\Gamma^{k+\alpha}$ are recalled in Appendix~\ref{app:decay}. The letters $C,c$ denote positive constants independent of $\eps$.

Unless otherwise specified, we put
\begin{equation}\label{eq:short}
 \nu=\frac{Q-2}{2},\qquad s=\eps^{\alpha_0},\qquad
 r_\eps=p-\eps,\qquad q_\eps=r_\eps+1,\qquad t_\eps=C_2\sqrt{\eps}.
\end{equation}
In particular, $s^\nu=\sqrt\eps$ and $c_1\eps=t_\eps^2$.

\section{Preliminaries}\label{sec:prelim}

\subsection{The Heisenberg group and the linearized bubble equation}

Let $\Hn=\C^n\times\R$ with group law
\begin{equation}\label{eq:law}
(x,y,t)\circ(x',y',t')=\big(x+x',\,y+y',\,t+t'+2(y\cdot x'-x\cdot y')\big),\qquad x,y\in\R^n,\ t\in\R,
\end{equation}
dilations $\delta_s(z,t)=(sz,s^2t)$, and homogeneous dimension $Q=2n+2$. The left-invariant fields
\begin{equation}\label{eq:fields}
X_j=\partial_{x_j}+2y_j\partial_t,\qquad Y_j=\partial_{y_j}-2x_j\partial_t,\qquad T=\partial_t,\qquad [X_j,Y_j]=-4T,
\end{equation}
define $\nH=(X_1,\dots,X_n,Y_1,\dots,Y_n)$ and $\Lap=\sum_{j=1}^n(X_j^2+Y_j^2)$.
We write $B(\xi,r)=\{\eta:|\xi^{-1}\circ\eta|<r\}$ and use Haar measure, which in these coordinates is Lebesgue measure.

We use $D^{1,2}(\Hn)$ for the completion of $C^\infty_c(\Hn)$ in the horizontal energy norm. The sharp Folland--Stein inequality \cite{FS74,JL} reads $S\|w\|_{p+1}^2\le\|\nH w\|_2^2$.
For $a\in\cI$ let $e_a(s)$ have $a$-th coordinate $s$ and all others zero, so that $W_af(\eta)=\frac{d}{ds}|_{s=0}f(\eta\circ e_a(s))$. The corresponding right-invariant field centred at $\xi$ is
\begin{equation}\label{eq:right}
\tW^{\xi}_af(\eta)=\frac{d}{ds}\Big|_{s=0}f\big(\xi\circ e_a(s)\circ\xi^{-1}\circ\eta\big),\qquad \tW_a=\tW_a^{0},
\end{equation}
so that $\tW_j=\partial_{x_j}-2y_j\partial_t$, $\tW_{n+j}=\partial_{y_j}+2x_j\partial_t$, $\tW_{2n+1}=T$, and
\begin{equation}\label{eq:dil}
\cD^{\xi}f(\eta)=\frac{d}{ds}\Big|_{s=1}f\big(\xi\circ\delta_s(\xi^{-1}\circ\eta)\big),\qquad \cD=\cD^0=\sum_{j=1}^n(x_jX_j+y_jY_j)+2tT .
\end{equation}
For $f_\xi(\eta)=f(\xi^{-1}\circ\eta)$ the translation and dilation identities are
\begin{equation}\label{eq:frames}
\begin{gathered}
 \tW^\xi_af_\xi=(\tW_af)_\xi=-W_a^{(\xi)}f_\xi,\qquad
 \cD^\xi f_\xi=(\cD f)_\xi,\qquad
 \tW_a(f\circ\delta_s)=s^{k_a}(\tW_af)\circ\delta_s,\\
 [\Lap,\tW_a^\xi]=0,\qquad [\Lap,\cD^\xi]=2\Lap,\qquad
 \operatorname{div}\tW_a^\xi=0,\qquad \operatorname{div}\cD^\xi=Q .
\end{gathered}
\end{equation}
In particular, $W_a^{(\xi)}\Gamma_\xi=-\tW_a^\xi\Gamma_\xi$ off the pole. At the centre, $\tW^\xi_a(\xi)=W_a(\xi)$ and $\cD^\xi(\xi)=0$.

Let $Z_0$ be as in \eqref{eq:Z0} and put $Z_a=\tW_aU$ for $a\in\cI$. The bubble $U=U_{1,0}$ in \eqref{eq:bubble} is invariant under $(z,t)\mapsto(Az,t)$, $A\in U(n)$, and $\iota(x,y,t)=(x,-y,-t)$. By these symmetries,
\begin{equation}\label{eq:mode-gram}
 \left(\int_{\Hn}U^{p-1}Z_aZ_b\right)_{a,b=0}^{2n+1}
      =\diag(C_4,C_5^h I_{2n},C_5^v).
\end{equation}
Proposition~\ref{prop:constants} gives the values of these constants.
The following lemma is due to Loiudice \cite{Loi}.
\begin{lemma}\label{lem:spec}
The problem $-\Lap\phi=\omega\,pU^{p-1}\phi$, $\phi\in D^{1,2}(\Hn)$, has discrete spectrum $\omega_1<\omega_2\le\cdots$ with $\omega_1=\frac1p$, eigenspace $\R U$, and $\omega_2=\cdots=\omega_{2n+3}=1<\omega_{2n+4}$, the eigenspace of $\omega=1$ being $\operatorname{span}\{Z_0,Z_1,\dots,Z_{2n+1}\}$.
\end{lemma}

\subsection{The Green function and the Dirichlet projection}\label{sec:green}

Write $S^1(\Omega)=\{w\in L^2(\Omega):\nH w\in L^2(\Omega)\}$. We use the compact embedding $\Ss\hookrightarrow L^2(\Omega)$ \cite{FS74,GN} and the Sobolev truncation properties \cite{FSSC,GN}. In particular, $\nH w^+=\mathbf 1_{\{w>0\}}\nH w$ and $w^+\in\Ss$ whenever $w\in S^1(\Omega)$ and $w\le z$ a.e.\ for some $z\in\Ss$. The weak maximum principle gives $w\le0$ if also $-\Lap w\le0$.

We take $G$ to be the kernel of the Dirichlet inverse of $-\Lap$ on $\Ss$. For $f\in L^\infty(\Omega)$ the solution of $-\Lap w=f$ in $\Ss$ is $w=\int_\Omega G(\cdot,\eta)f(\eta)\,d\eta$. For fixed $\eta\in\Omega$ and any $\chi\in C_c^\infty(\Omega)$ equal to one near $\eta$, the variational boundary condition takes the form
\begin{equation}\label{eq:green-cut}
 \begin{gathered}
 G(\cdot,\eta)-\chi\Gamma_\eta=-z_\eta,\qquad
 H(\cdot,\eta)=(1-\chi)\Gamma_\eta+z_\eta,\\
 -\Lap z_\eta=\Lap((1-\chi)\Gamma_\eta),\qquad z_\eta\in\Ss .
 \end{gathered}
\end{equation}
For $\eta\in\operatorname{int}\{\chi=1\}$ the source varies smoothly in $C_c^\infty(\Omega)$, hence $z_\eta$ varies smoothly in $\Ss$.

The Green function is symmetric and smooth off the diagonal, with $0<G(\xi,\eta)\le\Gamma_\eta(\xi)$ \cite{BLU}. The regular part $H$ is smooth on $\Omega\times\Omega$, harmonic in each variable and positive, so $\tau>0$ in $\Omega$ \cite{Bony,Ho}.

For $K\Subset\Omega$, $\xi\in K$ and $0<\theta\le1$, the projection satisfies
\begin{equation}\label{eq:PU}
0\le PU_{\theta,\xi}\le U_{\theta,\xi},\qquad \big\|PU_{\theta,\xi}-U_{\theta,\xi}+C_2\theta^{\frac{Q-2}{2}}H(\cdot,\xi)\big\|_{L^\infty(\Omega)}\le C_K\theta^{\frac{Q+2}{2}}.
\end{equation}
In fact $U_{\theta,\xi}-PU_{\theta,\xi}-C_2\theta^\nu H(\cdot,\xi)$ is harmonic and, by \eqref{eq:green-cut}, agrees modulo $\Ss$ with
$(1-\chi)(U_{\theta,\xi}-C_2\theta^\nu\Gamma_\xi)$.
Choose $0\le\chi\le1$ equal to one on a ball of fixed radius about $\xi$ and supported in $\Omega$. In the coordinates $(z,t)=\xi^{-1}\circ\eta$, formula \eqref{eq:bubble} reads
\[
 U_{\theta,\xi}(\eta)
 =c_0\theta^\nu\big((|z|^2+\theta^2)^2+t^2\big)^{-n/2}.
\]
On the support of $1-\chi$, the quantity $|z|^4+t^2$ is bounded away from zero. Replacing $\theta^2$ by zero inside the parentheses therefore costs at most $C_K\theta^{\nu+2}$ in $U_{\theta,\xi}$. The resulting expression is $C_2\theta^\nu\Gamma_\xi$ since $C_2\gamma_Q=c_0$ by Proposition~\ref{prop:constants}. Applying the weak maximum principle to both signs of the harmonic difference proves \eqref{eq:PU}.

\subsection{The reduced energy and its Hessian}\label{sec:alg}

For $(\lambda,\xi)\in\mathcal X$, evaluate \eqref{eq:Lambda}, \eqref{eq:A1} and \eqref{eq:M} at $\lambda_i,\xi_i$ in place of $\lambda_{i0},\xi_{i0}$. Put
\begin{equation}\label{eq:gi}
\fg_i=-\Lambda_iH(\cdot,\xi_i)+\sum_{k\ne i}\Lambda_kG(\cdot,\xi_k),\qquad \cU=\sum_{k=1}^m\Lambda_kG(\cdot,\xi_k)=\Lambda_i\Gamma_{\xi_i}+\fg_i .
\end{equation}
$\fg_i$ is $\Lap$-harmonic in $\Omega\setminus\{\xi_k\}_{k\ne i}$. Differentiating $\tau(\xi)=H(\xi,\xi)$ along $W_a$ and using the symmetry of $H$ gives
\begin{equation}\label{eq:tauder}
W_a^{(1)}H(\xi,\xi)=\tfrac12W_a\tau(\xi),\qquad \big(W_bW_a\big)^{(1)}H(\xi,\xi)+W_b^{(1)}W_a^{(2)}H(\xi,\xi)=\tfrac12W_bW_a\tau(\xi).
\end{equation}

In the variables $\Lambda=(\Lambda_1,\dots,\Lambda_m)^T$ the energy is
$\Upsilon_m=c_1\Lambda^T\mathcal M_2\Lambda-\frac{2c_2}{Q-2}\sum_i\log\Lambda_i$.
Differentiation using \eqref{eq:tauder} gives
\begin{equation}\label{eq:reduced-grad}
 \partial_{\Lambda_i}\Upsilon_m=-2c_1\left(\fg_i(\xi_i)+\frac{C_0}{\Lambda_i}\right),
 \qquad W_a^{(\xi_i)}\Upsilon_m=-2c_1\Lambda_iW_a\fg_i(\xi_i).
\end{equation}
The critical point equations for $1\le i\le m$ and $a\in\cI$ are
\begin{equation}\label{eq:C12}
\text{(C1)}\quad \Lambda_i\fg_i(\xi_i)=-C_0,\qquad\qquad \text{(C2)}\quad W_a\fg_i(\xi_i)=0 .
\end{equation}
Since $(\mathcal M_2\Lambda)_i=-\fg_i(\xi_i)$, (C1) gives $\Lambda_i(\mathcal M_2\Lambda)_i=C_0$. By \eqref{eq:graph} and \eqref{eq:M},
$\bL\mathcal M_2\bL=\mathcal A_1+C_0 I_m\ge C_0 I_m$ and
$\bL\mathcal M_1\bL=\mathcal A_3\ge2C_0 I_m$.

For the Hessian we use the unweighted matrices
\[
 \cP=\wP\bw^{-1},\qquad
 \cQ=\bw^{-1}\wQ\bw^{-1},\qquad
 \cA=\bw^{-1}\Atwo\bw^{-1}=\cP^T\mathcal M_1^{-1}\cP+\cQ .
\]

\begin{lemma}\label{lem:hess}
At a critical point of $\Upsilon_m$ use the frame $\partial_{\Lambda_i},W_a^{(\xi_i)}$ in the order of scale, horizontal and vertical variables. In this frame the Hessian is
\begin{equation}\label{eq:hess}
\mathcal H=2c_1\begin{pmatrix}\mathcal M_1&-\cP\bL_\bullet\\-\bL_\bullet\cP^T&-\bL_\bullet\cQ\bL_\bullet\end{pmatrix},\qquad \bL_\bullet=\diag(\Lambda_i)_{(i,a)},
\end{equation}
and is congruent to the ordinary coordinate Hessian. Its Schur complement with respect to the scale variables is
\[
 \mathcal H/\mathcal H_{00}=-2c_1\bL_\bullet\cA\bL_\bullet .
\]
Consequently the inertia of $\mathcal H$ is that of $\diag(I_m,-\Atwo)$, and \eqref{eq:N} is equivalent to invertibility of $\mathcal H_{\{0,h\}}$.
\end{lemma}

\begin{proof}
At a critical point the derivatives of the frame multiply first derivatives of $\Upsilon_m$ and hence contribute zero. In \eqref{eq:reduced-grad} the scale derivatives give $2c_1\mathcal M_1$. For $j\ne i$ the mixed derivative $W_a^{(\xi_j)}\partial_{\Lambda_i}\Upsilon_m$ is $-2c_1\Lambda_j W_a^{(2)}G(\xi_i,\xi_j)$. For $j=i$ it is
\[
 2c_1\left(\tfrac12\Lambda_i W_a\tau(\xi_i)-W_a\fg_i(\xi_i)\right)
 =c_1\Lambda_i W_a\tau(\xi_i)
\]
by (C2).

For the centre derivatives, keep the scales fixed. The terms in $\Upsilon_m/c_1$ that depend on $\xi_i$ are
\[
 \Lambda_i^2\tau(\xi_i)-2\Lambda_i\sum_{k\ne i}\Lambda_kG(\xi_i,\xi_k).
\]
The factor two comes from the two orders of each pair. Differentiating once in each of two distinct centres gives
\[
 \mathcal H_{(i,b),(j,a)}
 =-2c_1\Lambda_i\Lambda_j W_b^{(1)}W_a^{(2)}G(\xi_i,\xi_j)
 \qquad (i\ne j).
\]
For two derivatives at the same centre we symmetrize, since the commutator acts on a function whose differential vanishes at the critical point. This yields
\[
 \mathcal H_{(i,b),(i,a)}
 =c_1\Lambda_i^2\mathbf W_{ba}\tau(\xi_i)
 -2c_1\Lambda_i\sum_{k\ne i}\Lambda_k
           \mathbf W_{ba}^{(1)}G(\xi_i,\xi_k).
\]
These entries give the lower right block of \eqref{eq:hess} by \eqref{eq:Q}.

To compute the inertia, let $a$ be a scale variation, $b$ a centre variation and $y=\bL_\bullet b$. Completing the square gives
\[
 \frac{1}{2c_1}\binom{a}{b}^{\!T}\mathcal H\binom{a}{b}
 =(a-\mathcal M_1^{-1}\cP y)^T\mathcal M_1
      (a-\mathcal M_1^{-1}\cP y)-y^T\cA y .
\]
The change of variables is invertible, $\mathcal M_1>0$ and
$y^T\cA y=(\bw^{-1}y)^T\Atwo(\bw^{-1}y)$. This proves the inertia assertion and, on restricting $b$ to horizontal directions, the equivalence with \eqref{eq:N}. Under \eqref{eq:N}, Haynsworth's inertia formula \cite{Hay} applied to $-\Atwo$ gives \eqref{eq:indexblocks}.
\end{proof}

\subsection{Green fluxes and the localized Pohozaev identity}\label{sec:bil}\label{sec:truebil}

For a bounded open set $D$ with Lipschitz boundary, outer unit normal $\mathbf n$, and functions $f,g\in C^2$ near $\partial D$, set
\begin{equation}\label{eq:Bform}
\cB_D(f,g)=\int_{\partial D}\big(g\,\partial^H_{\mathbf n} f-f\,\partial^H_{\mathbf n} g\big)\,d\sigma,\qquad \partial^H_{\mathbf n} f=\sum_{a\in\cI_h}\langle W_a,\mathbf n\rangle\,W_af,
\end{equation}
where $d\sigma$ is Euclidean surface measure. Since $\Lap=\operatorname{div}(\mathbf A\nabla)$ with $\mathbf A=\sum_{a\in\cI_h}W_a\otimes W_a$, Green's identity gives $\int_D(g\Lap f-f\Lap g)=\cB_D(f,g)$ for $f,g\in C^2(\overline D)$.
Fix disjoint balls $D_i\Subset\Omega$ about the centres, and write $\cB_i=\cB_{D_i}$. We keep $\partial D_i$ fixed when differentiating with respect to $(\lambda,\xi)$. Set
\begin{equation}\label{eq:Y}
 Y_{i0}=\cD^{\xi_i}+\nu,\qquad Y_{ia}=\tW_a^{\xi_i},\qquad
 G_i=G(\cdot,\xi_i),\quad G_i^a=W_a^{(2)}G(\cdot,\xi_i).
\end{equation}
Choose $\chi_i\in C_c^\infty(\Omega)$ equal to one near $\overline D_i$, with pairwise disjoint supports in slightly larger balls. Write $A=-\Lap$.

Let $f,g$ be harmonic on a neighbourhood of $\operatorname{supp}\chi_i$ except possibly at $\xi_i$. Green's identity on the annulus outside $D_i$ gives
\begin{equation}\label{eq:commflux}
 \cB_i(f,g)=\int_\Omega [A,\chi_i]f\,g,\qquad
 [A,\chi_i]f=-(\Lap\chi_i)f-2\nH\chi_i\cdot\nH f .
\end{equation}
For $h$ harmonic near $\overline D_i$, the identity $-\Lap\Gamma_{\xi_i}=\delta_{\xi_i}$ and the pole derivative in \eqref{eq:frames} give
\begin{equation}\label{eq:res1}
 \cB_i(\Gamma_{\xi_i},h)=-h(\xi_i),\qquad
 \cB_i(\tW_a^{\xi_i}\Gamma_{\xi_i},h)=W_a h(\xi_i).
\end{equation}
For $Y=Y_{ib}$, $b\in\{0\}\cup\cI$, we also have
\begin{equation}\label{eq:transport}
 \cB_i(Yf,g)+\cB_i(f,Yg)=0 .
\end{equation}
To see this, let $\Phi_t$ be the flow of $\tW_b^{\xi_i}$ for a translation, or the dilation of ratio $e^t$ about $\xi_i$ for $b=0$. Set $\kappa=0$ in the first case and $\kappa=1$ in the second, and put $P_t f=e^{\kappa\nu t} f\circ\Phi_t$. Then $P'_0 f=Yf$. Since $A P_t=e^{2\kappa t}P_t A$, a change of variables gives
\[
 \int_\Omega [A,\chi_i]P_t f\,P_t g
 =e^{\kappa(2+2\nu-Q)t}\int_\Omega[A,\chi_i\circ\Phi_t^{-1}]f\,g .
\]
For small $t$ the supports of the commutators stay away from the pole. The exponential is one, and the difference $\psi=\chi_i\circ\Phi_t^{-1}-\chi_i$ is supported where both functions are harmonic. Thus
$\int [A,\psi]f\,g=\int\psi(fAg-gAf)=0$.
Differentiating the left side at $t=0$ gives \eqref{eq:transport} by \eqref{eq:commflux}.

For an index $I=(i,b)$ let $V_{i0}=\partial_{\Lambda_i}$ and $V_{ia}=W_a^{(\xi_i)}$ act on the parameters. Put
\begin{equation}\label{eq:FS}
 \begin{array}{lll}
 F_{i0}=-Y_{i0}\cU/(\nu\Lambda_i), &\quad S_{i0}=G_i,\\[2pt]
 F_{ia}=-Y_{ia}\cU,                 &\quad S_{ia}=\Lambda_i G_i^a .
 \end{array}
 \qquad S_I=V_I\cU .
\end{equation}
The singular parts of $F_I$ and $S_I$ at $\xi_i$ coincide by \eqref{eq:frames} and $\cD^{\xi_i}\Gamma_{\xi_i}=-2\nu\Gamma_{\xi_i}$.

\begin{lemma}\label{lem:master}
At any configuration one has
\begin{equation}\label{eq:simple-flux}
 \begin{aligned}
 \cB_i(Y_{i0}\cU,\cU)&=2\nu\Lambda_i\fg_i(\xi_i),\\
 \cB_i(Y_{ia}\cU,\cU)&=2\Lambda_i W_a\fg_i(\xi_i).
 \end{aligned}
\end{equation}
At a critical point, for $I=(i,b)$ and any $J$,
\begin{equation}\label{eq:fluxH}
             2c_1\cB_i(F_I,S_J)=\mathcal H_{IJ}.
\end{equation}
\end{lemma}

\begin{proof}
Write $\Gamma_i=\Gamma_{\xi_i}$ and $Y=Y_{ib}$. In the expansion of $\cB_i(Y\cU,\cU)$ the two regular terms pair to zero by harmonicity. For the purely singular term, put $k_0=0$. The degrees of $Y\Gamma_i$ and $\Gamma_i$ are $2-Q-k_b$ and $2-Q$, respectively. Using a cutoff dilated to radius $l$ in \eqref{eq:commflux} therefore multiplies the flux by $l^{2-Q-k_b}$. The flux is independent of $l$ by Green's identity, so it vanishes. For the cross terms, \eqref{eq:transport} and antisymmetry give
\[
 \cB_i(Y\cU,\cU)
 =\Lambda_i\big(\cB_i(Y\Gamma_i,\fg_i)+\cB_i(Y\fg_i,\Gamma_i)\big)
 =2\Lambda_i\cB_i(Y\Gamma_i,\fg_i).
\]
Now $Y_{i0}\Gamma_i=-\nu\Gamma_i$, and \eqref{eq:res1} gives both formulas in \eqref{eq:simple-flux}.

When we differentiate $\cB_i(Y_{ib}\cU,\cU)$ along $V_J$, the two terms involving $S_J$ agree by \eqref{eq:transport}. The field $Y_{ib}$ depends only on $\xi_i$, and differentiation of its flow gives
\[
 W_a^{(\xi_i)}\cD^{\xi_i}=-k_a\tW_a^{\xi_i},\qquad
 W_a^{(\xi_i)}\tW_b^{\xi_i}=\widetilde{[W_a,W_b]}^{\,\xi_i}
 \quad (a,b\in\cI),
\]
where the second field is zero or $\pm4T$. In all cases $\cB_i((V_J Y_{ib})\cU,\cU)=0$ by (C2) and \eqref{eq:simple-flux}. Hence at a critical configuration
\[
 V_J\cB_i(Y_{ib}\cU,\cU)=2\cB_i(Y_{ib}\cU,S_J).
\]
By \eqref{eq:reduced-grad} the right sides of \eqref{eq:simple-flux} equal
$-\nu\Lambda_i V_{i0}\Upsilon_m/c_1-2\nu C_0$ and $-V_{ia}\Upsilon_m/c_1$, respectively. Differentiation and \eqref{eq:FS} prove \eqref{eq:fluxH}.
\end{proof}

For the localized Pohozaev identity, let $Y=X+\kappa\nu$, where $(X,\kappa)$ is $(\cD^\xi,1)$ or $(\tW_a^\xi,0)$. For $\chi\in C_c^\infty(\Omega)$ set
\[
 \mathcal F_\chi(Y,u)=\int_\Omega
 \left[(\nH\chi\cdot\nH u)Yu-\tfrac12(X\chi)|\nH u|^2\right].
\]
If $u\in\Gamma^{2+\alpha}_\loc(\Omega)$ satisfies $Au=u_+^{r_\eps}+h$ with $h$ smooth in $\Omega$, then
\begin{equation}\label{eq:cutoff-P}
 \int_\Omega\chi hYu=\mathcal F_\chi(Y,u)
 +\frac1{q_\eps}\int_\Omega(X\chi)u_+^{q_\eps}
 +\kappa\left(\frac Q{q_\eps}-\nu\right)\int_\Omega\chi u_+^{q_\eps}.
\end{equation}
We give the calculation because the surviving dilation term controls the scale equation. For smooth $u$, integration by parts gives
\[
 \int_\Omega\chi(Au)Yu
 =\int_\Omega(\nH\chi\cdot\nH u)Yu
   +\int_\Omega\chi\,\nH u\cdot\nH(Yu).
\]
For horizontal $a$, $[W_a,X]=\kappa W_a$. Consequently
\[
 \nH u\cdot\nH(Yu)
 =\tfrac12 X(|\nH u|^2)+\kappa(1+\nu)|\nH u|^2 .
\]
Since $\operatorname{div}X=\kappa Q$ and $1+\nu=Q/2$, the terms containing $\chi|\nH u|^2$ cancel after integration. We have proved $\int\chi(Au)Yu=\mathcal F_\chi(Y,u)$.

For $u\in\Gamma^{2+\alpha}_\loc$ we first smooth both sides of $Au=f$ by averaging left translates on a neighbourhood of $\operatorname{supp}\chi$. This commutes with the left-invariant fields. The smoothed functions and their horizontal derivatives of degree at most two converge uniformly there. Since $T=-[X_1,Y_1]/4$, this also gives uniform convergence of $Yu$ and justifies passage to the limit in the identity above.
Finally, using $X(u_+^{q_\eps})=q_\eps u_+^{r_\eps}Xu$, we find
\[
 \int_\Omega\chi u_+^{r_\eps}Yu
 =-\frac1{q_\eps}\int_\Omega(X\chi)u_+^{q_\eps}
  +\kappa\left(\nu-\frac Q{q_\eps}\right)\int_\Omega\chi u_+^{q_\eps}.
\]
Subtracting this from $\int\chi(Au)Yu$ gives \eqref{eq:cutoff-P}.

If $f$ is harmonic where the cutoff varies, then
\begin{equation}\label{eq:Fflux}
 2\mathcal F_\chi(Y,f)=\int_\Omega[A,\chi](Yf)\,f .
\end{equation}
Indeed, integrating the commutator by parts gives
\[
 \int_\Omega [A,\chi](Yf)\,f
 =\int_\Omega \nH\chi\cdot\big((Yf)\nH f-f\nH(Yf)\big).
\]
Put $B=\nH\chi\cdot\nH f$. Using $X\nH\chi=\nH(X\chi)-\kappa\nH\chi$ we obtain
\[
 \nH\chi\cdot\nH(Yf)=XB-\nH(X\chi)\cdot\nH f+\kappa(\nu+2)B .
\]
Integrating $-fXB$ by parts and using $Q-\nu-2=\nu$ reduces the preceding integral to
$2\int B\,Yf+\int f\nH(X\chi)\cdot\nH f$.
The last term equals $-\int(X\chi)|\nH f|^2$ by harmonicity on the support of $X\chi$. This proves \eqref{eq:Fflux}. In particular \eqref{eq:commflux} identifies $2\mathcal F_{\chi_i}(Y,\cU)$ with $\cB_i(Y\cU,\cU)$.

\section{Decay and spectral localization}\label{sec:localize}
\subsection{A common decay estimate for solutions and eigenfunctions}\label{sec:u}

Fix a family \eqref{eq:profile}. Write $u=u_\eps$, $V=u^{r_\eps-1}$ and $\theta=\max_i\theta_i$. Take $r>0$ small enough that the balls $B(\xi_i^0,10r)$ are disjoint and compactly contained in $\Omega$. Define
\[
 B_i=B(\xi_{i\eps},r),\quad \varrho_i(\eta)=|\xi_{i\eps}^{-1}\circ\eta|,\quad
 d=\min_i\varrho_i,\quad D=1+d/s .
\]
By \eqref{eq:profile}, $\theta_i\asymp\theta\asymp s$ uniformly in $i$.

Let $U_j=U_{\theta_j,\xi_{j\eps}}$, $\sigma_\eps=\frac{2}{p-1-\eps}$, and define
\begin{equation}\label{eq:utilde}
\tu_i(\zeta)=\theta_i^{\sigma_\eps}u_\eps(\xi_{i\eps}\circ\delta_{\theta_i}\zeta),\qquad -\Lap\tu_i=\tu_i^{p-\eps}\ \text{ in }\Omega_{i\eps},\qquad \tu_i\in S^1_0(\Omega_{i\eps}).
\end{equation}
Since $\sigma_\eps-\nu=O(\eps)$ and $\theta_i\asymp\eps^{\alpha_0}$, we have $\theta_i^{\pm(\sigma_\eps-\nu)}=1+O(\eps|\log\eps|)$.

\begin{lemma}\label{lem:uloc}
Let $T_iw=\theta_i^\nu w(\xi_{i\eps}\circ\delta_{\theta_i}\,\cdot)$, after extension by zero. This is an isometry for both the energy and $L^{p+1}$ norms. We have
\begin{enumerate}[(i)]
\item $T_i u=U+\sum_{j\ne i} T_iPU_j+o(1)$ in $D^{1,2}(\Hn)$,
\item $\|u\|_\infty\le Cs^{-\nu}$,
\item $\tu_i\to U$ in $C^\infty_\loc(\Hn)$.
\end{enumerate}
\end{lemma}

\begin{proof}
The isometries follow by scaling. Orthogonality of the Dirichlet projection, \eqref{eq:PU} and the uniform bound for $H(\cdot,\xi_{i\eps})$ from the maximum principle give
\[
 \|PU_i-U_i\|_{D^{1,2}(\Hn)}^2
 =\int_{\Hn\setminus\Omega}U_i^{p+1}+\int_\Omega U_i^p(U_i-PU_i)
 \le C(\theta^Q+\theta^{2\nu}).
\]
Thus (i) follows from \eqref{eq:profile}. Since the scales are comparable, $0\le T_iPU_j\le T_iU_j\le C$. On each ball of radius $2l$, $0<l\le1$, the $L^{p+1}$ norm of $\tu_i$ is therefore bounded by $Cl^\nu+o(1)$ uniformly in the centre. Fixing $l$ small and applying Lemma~\ref{lem:epsreg} in $\Omega_{i\eps}$ proves (ii).

For $j\ne i$, $T_iPU_j\to0$ locally uniformly. Hence $\tu_i\to U$ in $L^{p+1}_\loc$ and, by the uniform bound and Lemma~\ref{lem:interior}, locally uniformly. Since $U>0$, the derivatives of $x^{p-\eps}$ are uniformly bounded on compact subintervals of $(0,\infty)$. Iteration of the interior estimates gives (iii).
\end{proof}

For fixed $\eps$, $V$ is bounded, so the compact embedding $\Ss\hookrightarrow L^2(\Omega)$ gives a discrete spectrum in \eqref{eq:eig}. The eigenfunctions are bounded by Remark~\ref{rem:local-source} and smooth in $\Omega$. Since $u>0$ is an eigenfunction, the strong maximum principle \cite{Bony} and the Rayleigh quotient give $\mu_1=1/r_\eps$ with eigenspace $\R u$.

\begin{proposition}\label{prop:uU}
If $v$ solves \eqref{eq:eig} with $\mu\le2$ and $\|v\|_\infty=1$, then
\begin{equation}\label{eq:common}
                 s^\nu u+|v|\le C D^{2-Q}\quad\text{in }\Omega.
\end{equation}
In particular $u\le C\sum_i U_i$.
\end{proposition}
\begin{proof}
By \eqref{eq:profile} and the Sobolev inequality,
\begin{equation}\label{eq:tail}
 \lim_{L\to\infty}\limsup_{\eps\to0}
 \left(\|u\|_{L^{p+1}(d>Ls)}+\|V\|_{L^{Q/2}(d>Ls)}\right)=0 .
\end{equation}
Here $PU_j\le U_j$ and $(r_\eps-1)Q/2\le p+1$. We have $s^2 V\le C$ by Lemma~\ref{lem:uloc}. Given $\delta>0$, for $R$ large and $\eps$ small,
\begin{equation}\label{eq:tailV}
              s^2V\le\delta D^{-2}\qquad\text{on }\{D>R\}.
\end{equation}
For $\eta$ in this set, put $d_0=d(\eta)$ and $l=\min\{d_0/4,1\}$. The triangle inequality gives $d\ge d_0/2$ on $B(\eta,2l)$, and $d_0/l$ is uniformly bounded since $\Omega$ is bounded. Lemma~\ref{lem:epsreg} therefore gives
\[
 d_0^\nu u(\eta)\le C\|u\|_{L^{p+1}(\{d\ge d_0/2\})}
 \le C\|u\|_{L^{p+1}(\{d>(R-1)s/2\})}.
\]
The smallness condition in the lemma and the smallness of the right side both follow from \eqref{eq:tail}. Now
\[
 s^2D(\eta)^2 V(\eta)
 =(1+s/d_0)^2 d_0^{\nu\eps}\big(d_0^\nu u(\eta)\big)^{r_\eps-1}.
\]
The first two factors are bounded for $R\ge2$, and $r_\eps-1$ stays bounded away from zero. This proves \eqref{eq:tailV}.

Let $\mathbb G=A^{-1}$ be the Green operator on $\Omega$. To apply Lemma~\ref{lem:pot}, put $D_i'(\eta)=1+\varrho_i(\eta)/s$ and $\zeta_i=\delta_{1/s}(\xi_{i\eps}^{-1}\circ\eta)$. For $a>2$, $a\ne Q$, set $b=\min\{a-2,Q-2\}$. Changing variables in the Green integral and using $G\le\Gamma$, we obtain
\[
 \mathbb G\big(s^{-2}(D_i')^{-a}\big)(\eta)
 \le\gamma_Q\int_{\Hn}|\omega^{-1}\circ\zeta_i|^{2-Q}
                          (1+|\omega|)^{-a}\,d\omega
 \le C_a (D_i'(\eta))^{-b}.
\]
Here the kernel, the source and the volume element contribute $s^{2-Q}$, $s^{-2}$ and $s^Q$, respectively. Since $D^{-a}=\max_i (D_i')^{-a}$, summing gives
\[
 \mathbb G(s^{-2}D^{-a})\le C_aD^{-\min\{a-2,Q-2\}} .
\]
For $f=s^\nu u$ or $f=|v|$ we have $f\le C$ and $f\le C\mathbb G(Vf)$. Choose $Q/p<\beta<Q-2$ and put $M_f=\|D^\beta f\|_\infty$, finite for each $\eps$. Splitting at $D=R$ gives
\[
 s^2Vf\le C_R D^{-Q-2}+\delta M_f D^{-\beta-2},\qquad
 M_f\le C_R+C_\beta\delta M_f .
\]
Taking $C_\beta\delta<1/2$ gives $f\le CD^{-\beta}$ for both functions. Fix $Q<a_*<\beta p$. For small $\eps$,
\[
 s^2 V f=s^{\nu\eps}(s^\nu u)^{r_\eps-1} f\le C D^{-\beta r_\eps}\le CD^{-a_*}.
\]
A second application of the potential estimate gives \eqref{eq:common}. The last assertion follows by comparing $D^{2-Q}$ to $\max_i s^\nu U_i$.
\end{proof}

\subsection{The limiting configuration}

\begin{corollary}\label{cor:far}
For $B_i$ as above,
\begin{equation}\label{eq:ufar}
 \int_{B_i}u^{r_\eps}=t_\eps(\Lambda_i+o(1)),\qquad
 \frac{u}{t_\eps}\longrightarrow\cU\quad\text{in }C^\infty_\loc(\Ostar),
\end{equation}
where \eqref{eq:gi} is evaluated at $(\lambda,\xi^0)$. If $\chi_i$ is as in Section~\ref{sec:bil} at this configuration, then $\int\chi_i u^{q_\eps}\to S_U$.
\end{corollary}

\begin{proof}
In the rescaled ball $B(0,r/\theta_i)$, $\tu_i\le C(1+|\zeta|)^{2-Q}$ by \eqref{eq:common}. As $(1+r/\theta_i)^{(Q-2)\eps}$ is bounded, $\tu_i^{r_\eps}\le C(1+|\zeta|)^{-Q-2}$. The factors from rescaling the two integrals are
\[
 \theta_i^{Q-\sigma_\eps r_\eps}=\sqrt\eps(\Lambda_i+o(1)),\qquad
 \theta_i^{Q-\sigma_\eps q_\eps}=1+o(1).
\]
Dominated convergence and Lemma~\ref{lem:uloc} give the two limits for any sufficiently small fixed $r$.

To prove the exterior limit fix $K\Subset\Ostar$ and choose $r$ so that the balls stay a positive distance from $K$. Set $d\mu_\eps=t_\eps^{-1}u^{r_\eps}\,d\eta$. For each $0<\delta<r$, the mass computation at both radii gives
\[
 \mu_\eps(B_i)\to\Lambda_i,\qquad
 \mu_\eps\big(B_i\setminus B(\xi_{i\eps},\delta)\big)\to0 .
\]
By uniform continuity of $G$ on the separated sets, first letting $\eps\to0$ and then $\delta\downarrow0$ gives
\[
 \sup_{\xi\in K}\left|\int_{B_i}G(\xi,\eta)\,d\mu_\eps(\eta)
                  -\Lambda_i G(\xi,\xi_i^0)\right|\longrightarrow0 .
\]
On $\Omega\setminus\bigcup_i B_i$ the density is $O(\eps^{(r_\eps-1)/2})$ by \eqref{eq:common}. Since $\sup_{\xi\in K}\int_\Omega G(\xi,\eta)\,d\eta<\infty$, this region contributes $o(1)$ even when $\xi$ lies in it. The Green representation gives $u/t_\eps\to\cU$ uniformly on $K$. Since $\cU>0$, the equation
$A(u/t_\eps)=t_\eps^{r_\eps-1}(u/t_\eps)^{r_\eps}$ and iteration of Lemma~\ref{lem:interior} give \eqref{eq:ufar}.
\end{proof}

\begin{proposition}\label{prop:crit}
The limiting parameters in \eqref{eq:profile} form a critical point of $\Upsilon_m$.
\end{proposition}
\begin{proof}
Apply \eqref{eq:cutoff-P} with $h=0$ and fields centred at $\xi_i^0$. The term containing $(X\chi_i)u^{q_\eps}$ is $o(\eps)$ by \eqref{eq:ufar}, and $Q/q_\eps-\nu=\nu\eps/q_\eps$. Dividing by $\eps$ and using \eqref{eq:ufar} and \eqref{eq:Fflux}, we obtain
\[
 0=\tfrac{c_1}2\cB_i(Y\cU,\cU)+\frac{\kappa\nu}{p+1}S_U .
\]
Taking first $\kappa=1$ and then $\kappa=0$, we obtain from \eqref{eq:simple-flux}
\[
 c_1\nu\Lambda_i\fg_i(\xi_i^0)+\frac{\nu S_U}{p+1}=0,
 \qquad c_1\Lambda_i W_a\fg_i(\xi_i^0)=0 .
\]
These are (C1) and (C2) since $S_U/((p+1)c_1)=C_0$ and $\Lambda_i>0$.
\end{proof}

\subsection{Two fixed spectral intervals}\label{sec:windows}

\begin{lemma}\label{lem:limits}
Suppose $\mu\to\bar\mu$ with $\mu\le2$. Along a subsequence the functions $\tv_i$ of \eqref{eq:vtilde} converge in $C^1_\loc$ and weakly in $D^{1,2}(\Hn)$ after zero extension to functions $v_i^*$ satisfying
\[
 -\Lap v_i^*=\bar\mu pU^{p-1}v_i^*,\qquad (v_1^*,\ldots,v_m^*)\ne0 .
\]
For any two such normalized eigenfunctions, possibly equal, we have along a common subsequence
\begin{equation}\label{eq:orth-limit}
 \eps^{-1}\int_\Omega Vvw\longrightarrow
 \sum_i\Lambda_i^2\int_{\Hn}U^{p-1}v_i^*w_i^* .
\end{equation}
\end{lemma}

\begin{proof}
In rescaled variables the coefficient is $\mu r_\eps\tu_i^{r_\eps-1}$, so Lemmas~\ref{lem:uloc} and~\ref{lem:interior} and $\|v\|_\infty=1$ give interior compactness. By \eqref{eq:common}, any point where $|v|>1/2$ lies within $Cs$ of a centre. Hence at least one limit is nonzero.

The exact change of variables in \eqref{eq:orth-limit} is
\[
 \frac1\eps\int_{B_i}Vvw
 =\frac{\theta_i^{Q-2}}{\eps}
   \int_{B(0,r/\theta_i)}\tu_i^{r_\eps-1}\tv_i\widetilde w_i .
\]
Here $\theta_i^{Q-2}/\eps\to\Lambda_i^2$. By \eqref{eq:common} the integrand is bounded by $C(1+|\zeta|)^{-(Q-2)(r_\eps+1)}$, hence by $C'(1+|\zeta|)^{-2Q}$ on this ball since $\eps|\log\theta_i|\to0$. Outside the balls $|v|+|w|=O(\eps)$ and $V=o(1)$. Dominated convergence proves \eqref{eq:orth-limit}.

Finally, testing \eqref{eq:eig} with $v$ gives
\[
 \|\tv_i\|_{D^{1,2}(\Hn)}^2
 =\theta_i^{2-Q}\|v\|_{\Ss}^2
 =\theta_i^{2-Q}\mu r_\eps\int_\Omega Vv^2=O(1).
\]
The weak limit of the zero extensions agrees with the local limit, as required.
\end{proof}

Choose $0<\gamma<1$ so that the only single-bubble eigenvalues in $[0,1+2\gamma]$ are $1/p$ and $1$. Fix disjoint open intervals $I_1,I_2$ about these numbers with disjoint closures in $(0,1+\gamma)$. Let $E_j$ be the sum of eigenspaces of \eqref{eq:eig} in $I_j$ and $\Pi_j$ its Dirichlet orthogonal projection.
\begin{proposition}\label{prop:upper}
For small $\eps$, all eigenvalues at most $1+\gamma$ lie in $I_1\cup I_2$, and
\[
                  \dim E_1\le m,\qquad \dim E_2\le(2n+2)m .
\]
For $a_1=1$, $a_2=r_\eps$, set $L_j=I-a_j A^{-1} V$ on $\Ss$, where $V$ acts by multiplication. Then
\begin{equation}\label{eq:cluster-gap}
             \|(I-\Pi_j)f\|_{\Ss}\le C\|L_j f\|_{\Ss},\qquad j=1,2.
\end{equation}
\end{proposition}
\begin{proof}
By Lemmas~\ref{lem:limits} and~\ref{lem:spec}, every limit of eigenvalues at most $1+\gamma$ belongs to $\{1/p,1\}$. If the first dimension bound failed, we could choose $m+1$ orthogonal eigenfunctions in $I_1$ along a sequence $\eps\to0$. By \eqref{eq:orth-limit} their limiting tuples would be nonzero and mutually orthogonal in $(\R U)^m$, which has dimension $m$. The same argument for $I_2$ uses the $m$ copies of $\operatorname{span}\{Z_0,\ldots,Z_{2n+1}\}$.

Let $e_\ell$ be a Dirichlet orthonormal eigenbasis. Since $A^{-1}Ve_\ell=(\mu_\ell r_\eps)^{-1}e_\ell$, writing $f=\sum_\ell f_\ell e_\ell$ gives
\[
 \|L_j f\|_{\Ss}^2
 =\sum_\ell \left|1-\frac{a_j}{\mu_\ell r_\eps}\right|^2|f_\ell|^2
 \ge c\sum_{\mu_\ell\notin I_j}|f_\ell|^2
 =c\|(I-\Pi_j)f\|_{\Ss}^2 .
\]
Indeed $a_j/r_\eps$ stays in a compact subinterval of $I_j$, so the lower bound is uniform.
\end{proof}

\section{Projected modes and the Morse index}\label{sec:projection}

The dimension bounds in Proposition~\ref{prop:upper} are attained by projecting suitable modifications of $u$ and its symmetry derivatives onto $E_1$ and $E_2$, respectively.

The Dirichlet inner product and norm are denoted by $\langle\ ,\ \rangle$ and $\|\cdot\|$. Write
\[
 \mathfrak q_j(f,g)=\langle L_j f,g\rangle
 =\langle f,g\rangle-a_j\int_\Omega Vfg .
\]
For $j=1$ let $I=i$, and for $j=2$ let $I=(i,b)$ with $b\in\{0\}\cup\cI$. Define $J_I,F_I,S_I$ by
\begin{equation}\label{eq:columns}
\renewcommand{\arraystretch}{1.32}
\begin{array}{@{}cccc@{}}
(j,I)&J_I&F_I&S_I\\ \hline
(1,i)&u&\cU&\Lambda_iG_i\\
(2,i0)&-(\cD^{\xi_{i\eps}}+\sigma_\eps)u/(\nu\Lambda_i)
 &-Y_{i0}\cU/(\nu\Lambda_i)&G_i\\
(2,ia)&-\tW_a^{\xi_{i\eps}}u&-Y_{ia}\cU&\Lambda_iG_i^a
\end{array}
\end{equation}
For $j=2$ the functions $F_I,S_I$ are those of \eqref{eq:FS} at the limiting configuration. By \eqref{eq:frames}, \eqref{eq:ufar} and $\sigma_\eps(r_\eps-1)=2$,
\[
       A J_I=a_j VJ_I\quad\text{in }\Omega,\qquad
       J_I/t_\eps\to F_I\quad\text{in } C^\infty_\loc(\Ostar).
\]
With the cutoffs of Section~\ref{sec:bil}, set
\begin{equation}\label{eq:glue}
 R_I=S_I-\chi_iF_I,\qquad
 \psi_I=\chi_i J_I+t_\eps R_I,\qquad
 \Psi_I=\Pi_j\psi_I .
\end{equation}
The singular parts of $S_I$ and $\chi_iF_I$ at $\xi_i^0$ cancel. To see that $R_I\in\Ss$, observe that $G_i-\chi_i\Gamma_{\xi_i^0}$ solves a Dirichlet problem with smooth source supported where $\chi_i$ varies. The source depends smoothly on the pole, so the pole derivatives also belong to $\Ss$. The remaining terms are smooth and compactly supported.

\begin{lemma}\label{lem:project}
For each of the two intervals, with $I,J$ in the same group of columns and $i$ the centre of $I$, one has
\begin{align}
 \|L_j\psi_I\|+\|\Psi_I-\psi_I\|&=o(t_\eps),\label{eq:cluster-projection}\\
 \mathfrak q_j(\Psi_I,\Psi_J)&=t_\eps^2\cB_i(F_I,S_J)+o(t_\eps^2),\label{eq:pair}\\
 \Psi_I/t_\eps&\longrightarrow S_I
            \quad\text{in }L^{p+1}_\loc(\Ostar).\label{eq:outside}
\end{align}
\end{lemma}

\begin{proof}
Near $\xi_i^0$ the singular parts of $S_I$ and $F_I$ cancel, so $R_I$ is harmonic there. Away from the pole we differentiate the cutoff directly. Thus $A R_I=-[A,\chi_i]F_I$ throughout $\Omega$. Since $A J_I=a_jVJ_I$ on the support of $\chi_i$, we have
\[
 \begin{aligned}
 A L_j\psi_I
 &=(A-a_jV)(\chi_iJ_I+t_\eps R_I)\\
 &=[A,\chi_i](J_I-t_\eps F_I)-t_\eps a_j V R_I .
 \end{aligned}
\]
The commutator is $o(t_\eps)$ uniformly on its fixed annular support. For the last term, let $q'=2Q/(Q+2)$ and take $g\in C_c^\infty(\Ostar)$. H\"older's inequality gives
\[
 \|V R_I\|_{q'}\le \|V\|_{Q/2}\|R_I-g\|_{p+1}
       +\|V\|_{L^\infty(\operatorname{supp}g)}\|g\|_{q'} .
\]
The norm $\|V\|_{Q/2}$ is bounded by \eqref{eq:profile}, and for fixed $g$ the last term tends to zero by \eqref{eq:ufar}. Approximating $R_I$ in $L^{p+1}$ gives $\|V R_I\|_{q'}=o(1)$. By Sobolev duality,
$\|L_j\psi_I\|\le S^{-1/2}\|A L_j\psi_I\|_{q'}=o(t_\eps)$.
This proves \eqref{eq:cluster-projection} by \eqref{eq:cluster-gap}, and \eqref{eq:outside} follows from \eqref{eq:glue}.

The unscaled translation columns need not be bounded in energy. To estimate the effect of the projection, set $e_I=(I-\Pi_j)\psi_I$. Since $L_j$ preserves $E_j$ and $E_j^\perp$, both cross terms vanish. In particular,
\[
 \mathfrak q_j(\psi_I,\psi_J)-\mathfrak q_j(\Psi_I,\Psi_J)
 =\mathfrak q_j(e_I,e_J)=\langle L_j\psi_I,e_J\rangle=o(t_\eps^2).
\]
Expanding only the first argument and using self-adjointness for the correction term, we obtain
\[
 \mathfrak q_j(\psi_I,\psi_J)
 =\int_\Omega [A,\chi_i]J_I\,\psi_J
    +t_\eps\langle R_I,L_j\psi_J\rangle .
\]
The last term is $o(t_\eps^2)$ by \eqref{eq:cluster-projection}.
On the support of the commutator $J_I/t_\eps\to F_I$ in $C^1$ and $\psi_J/t_\eps\to S_J$ uniformly. Formula \eqref{eq:commflux} gives \eqref{eq:pair}.
\end{proof}

To compute the quadratic forms, let $\Psi^{(1)}$ and $\Psi$ be the maps with columns $\Psi_I$ in $E_1$ and $E_2$, respectively. We take adjoints with respect to the Dirichlet inner product and write $[T]_V=(\int_\Omega VT_I T_J)_{I,J}$ for the weighted Gram matrix of the columns of $T$. Put
\begin{equation}\label{eq:BD}
 B=\diag\big(\nu\bL,(\lambda_i^{k_a})_{(i,a)}\big),\qquad
 D_s=\diag(I_m,sI_{2nm},s^2I_m),\qquad T_\eps=\Psi B D_s .
\end{equation}
Here $\lambda_i$ are the limiting widths. We order the blocks as in Lemma~\ref{lem:hess}.

\begin{proposition}\label{prop:cluster-form}
The columns of $\Psi^{(1)}$ and $\Psi$ form bases of $E_1$ and $E_2$. The unscaled quadratic forms satisfy
\begin{align}
 (\Psi^{(1)})^*L_1\Psi^{(1)}&=\eps c_1\mathcal A_1+o(\eps),\label{eq:first-form}\\
 \Psi^*L_2\Psi&=\tfrac{\eps}{2}\mathcal H+o(\eps).\label{eq:cluster-form}
\end{align}
The weighted Gram matrices satisfy
\begin{equation}\label{eq:gram-proj}
 [\Psi^{(1)}]_V\longrightarrow S_U I_m,\qquad
 [T_\eps]_V\longrightarrow \diag(C_4 I_m,\mathsf C).
\end{equation}
All matrix limits are in operator norm.
\end{proposition}

\begin{proof}
By \eqref{eq:res1}, $\cB_i(\cU,\Lambda_lG_l)=-\Lambda_i\Lambda_lG_{il}$ for $i\ne l$. Each row sums to $\cB_i(\cU,\cU)=0$, so the flux matrix equals $\mathcal A_1$ by \eqref{eq:graph}. This proves \eqref{eq:first-form} by \eqref{eq:pair}. For $E_2$, Proposition~\ref{prop:crit} allows us to apply \eqref{eq:fluxH} in \eqref{eq:pair}, giving \eqref{eq:cluster-form}.

For a column $f$ of $\Psi^{(1)}$ or $T_\eps$ with centre $i$, apply the isometry $T_l$ from Lemma~\ref{lem:uloc}. Locally in $L^{p+1}(\Hn)$,
\begin{equation}\label{eq:local-cols}
 T_l f\longrightarrow
 \begin{cases}
  \delta_{li}U & \text{for a column of }\Psi^{(1)},\\
  -\delta_{li} Z_b & \text{for column }(i,b)\text{ of }T_\eps .
 \end{cases}
\end{equation}
Since $B D_s$ is bounded and $R_I\in\Ss$ is fixed, the projection error and $t_\eps R_I$ tend to zero in energy after rescaling by \eqref{eq:cluster-projection}. For $l\ne i$ the cutoff term vanishes on each fixed rescaled ball for small $\eps$. At $l=i$, the first group gives $T_i u=\theta_i^{\nu-\sigma_\eps}\tu_i$. For the second group the two types of columns give, on the same ball,
\[
 \begin{aligned}
 T_i(\nu\Lambda_i J_{i0})
   &=-\theta_i^{\nu-\sigma_\eps}(\cD+\sigma_\eps)\tu_i,\\
 T_i((s\lambda_i)^{k_a}J_{ia})
   &=-\theta_i^{\nu-\sigma_\eps}(s\lambda_i/\theta_i)^{k_a}\tW_a\tu_i .
 \end{aligned}
\]
Both scalar factors tend to one. Thus \eqref{eq:local-cols} follows from Lemma~\ref{lem:uloc}.

For fixed $L$ let $F_L=\bigcup_l B(\xi_{l\eps},L\theta_l)$. For columns $f,g$ in the same group, the change of variables gives
\[
 \int_{F_L} Vfg=\sum_l\int_{B(0,L)}
      \tu_l^{r_\eps-1}(T_l f)(T_l g).
\]
Indeed the Jacobian contributes $\theta_l^Q$, the potential $\theta_l^{-2}$ and the two columns $\theta_l^{-2\nu}$. The integral therefore has a limit by \eqref{eq:local-cols}.

To control the complement, put $\eta_{L,\eps}=S^{-1}\|V\|_{L^{Q/2}(\Omega\setminus F_L)}$. By H\"older's inequality and \eqref{eq:first-form}--\eqref{eq:cluster-form},
\[
 \int_{\Omega\setminus F_L}Vf^2\le\eta_{L,\eps}\|f\|^2,\qquad
 (1-a_j\eta_{L,\eps})\|f\|^2\le a_j\int_{F_L}Vf^2+C\eps .
\]
Here $BD_s$ is bounded, so the form estimate also holds for columns of $T_\eps$. First fix $L$ large enough that $a_j\eta_{L,\eps}\le 1/2$ for small $\eps$, using \eqref{eq:tail} and $\theta_l\asymp s$. This gives a uniform bound for $\|f\|$. We may now take the upper limit in $\eps$ in the first inequality and then let $L\to\infty$. The mixed tails vanish by Cauchy--Schwarz, and \eqref{eq:mode-gram} gives \eqref{eq:gram-proj}. Both limiting matrices are positive definite. Thus the columns are independent, and Proposition~\ref{prop:upper} shows that they span the respective spectral subspaces.
\end{proof}

\begin{proof}[Proof of Theorem~\ref{thm:index}]
By Proposition~\ref{prop:cluster-form} and Lemma~\ref{lem:limits}, $m$ eigenvalues tend to $1/p$ and $(2n+2)m$ tend to one. All others exceed $1+\gamma$ by Proposition~\ref{prop:upper}. On a $\mu$-eigenspace, $\mathfrak q_2(v,v)=(1-\mu^{-1})\|v\|^2$. Thus $E_1$ contributes precisely $m$ negative directions, while $(E_1\oplus E_2)^\perp$ contributes none.

Let $N_-$ and $N_+$ be the negative and positive spectral subspaces of $\mathcal H$. By \eqref{eq:cluster-form}, uniformly for $|a|=1$,
\[
 2\eps^{-1}\mathfrak q_2(\Psi a,\Psi a)=a^T\mathcal H a+o(1).
\]
The quadratic form on the right is bounded away from zero on each nonempty unit sphere in $N_\pm$. Hence $\mathfrak q_2$ is negative definite on $\Psi N_-$ and positive definite on $\Psi N_+$. As $\Psi$ is an isomorphism onto $E_2$, a nonpositive subspace in $E_2$ has dimension at most $\dim E_2-\dim N_+=\ind_0(\mathcal H)$. This gives
\[
 m+\ind(\mathcal H)\le\ind(u_\eps)\le\ind_0(u_\eps)
 \le m+\ind_0(\mathcal H).
\]
Lemma~\ref{lem:hess} gives \eqref{eq:indexbounds}. If $\mathcal H$ is invertible, the bounds coincide, proving nondegeneracy and \eqref{eq:morse}. The local degree is then $\pm1$, so Theorem~\ref{thm:ex}\textup{(i)} gives the asserted family.
\end{proof}

\begin{remark}\label{rem:inverse}
If $\mathcal H$ is invertible, then $\|L_2^{-1}\|\le C\eps^{-1}s^{-4}$ on $\Ss$. In fact, $\|T_\eps\|\le C$ gives $\|\Psi\|\le Cs^{-2}$. On $E_2$ use
$(L_2|_{E_2})^{-1}=\Psi(\Psi^*L_2\Psi)^{-1}\Psi^*$
and \eqref{eq:cluster-form}, and on $E_2^\perp$ use \eqref{eq:cluster-gap}. If \eqref{eq:N} also holds, Theorem~\ref{thm:3} gives the matching lower bound.
\end{remark}

\section{Eigenvalue expansions and exterior limits}\label{sec:split}

\subsection{Eigenfunction coordinates and the first \texorpdfstring{$m$}{m} eigenvalues}

In the bases of Proposition~\ref{prop:cluster-form}, write the normalized eigenfunctions as
\[
 v=\sqrt\eps\,\Psi^{(1)}c_\eps\quad(\mu\in I_1),\qquad
 v=\sqrt\eps\, T_\eps x^{\eps}\quad(\mu\in I_2).
\]
Here $x^{\eps}=(x_0,x_h,x_v)$, with all three components depending on $\eps$. For two eigenfunctions $v,w$ in the same interval let $y_v,y_w$ denote their coordinate vectors and let $T$ denote $\Psi^{(1)}$ or $T_\eps$, as appropriate. Then
\[
 y_v^T[T]_V y_w=\eps^{-1}\int_\Omega Vvw .
\]
For $w=v$ the right side has a positive finite limit along any subsequence on which the local profiles converge, by Lemma~\ref{lem:limits}. The positive definite limits in \eqref{eq:gram-proj} therefore bound the coordinate norms above and away from zero. Passing to a common subsequence and using the same identity for distinct basis vectors gives mutually orthogonal limits in the limiting Gram inner product. Their number equals the dimension by Proposition~\ref{prop:cluster-form}, so they form a basis.

By \eqref{eq:local-cols} and $\sqrt\eps/\theta_i^\nu\to1/\Lambda_i$, the limits of $\tv_i$ are
\begin{equation}\label{eq:coords}
 \frac{c_i}{\Lambda_i}U\quad(c_\eps\to c),\qquad
 -\frac1{\Lambda_i}\sum_{b\in\{0\}\cup\cI} d_{ib}Z_b
 \quad(x^{\eps}\to d).
\end{equation}
The convergence in $L^{p+1}_\loc$ extends to $C^1_\loc$ by Lemma~\ref{lem:limits}.

If $\mu\in I_2$ and $B D_s x^{\eps}/s^k\to a$, then
\begin{equation}\label{eq:far-basis}
 \frac{v}{\eps s^k}\longrightarrow C_2\sum_I a_I S_I
       \quad\text{in }C^\infty_\loc(\Ostar).
\end{equation}
Indeed, the exact identity
\[
 \frac{v}{\eps s^k}=C_2\sum_I
   \left(\frac{BD_s x^{\eps}}{s^k}\right)_I\frac{\Psi_I}{t_\eps}
\]
allows us to apply \eqref{eq:outside} term by term in $L^{p+1}_\loc(\Ostar)$. For $\mu\in I_1$ the same calculation holds with $k=0$, $c_\eps$ in place of $BD_s x^{\eps}$ and $S_I$ from the first row of \eqref{eq:columns}. The quotient on the left of \eqref{eq:far-basis} solves \eqref{eq:eig} with $\mu r_\eps V\to0$ in $C^\infty_\loc(\Ostar)$ by \eqref{eq:ufar}. Remark~\ref{rem:local-source} and Lemma~\ref{lem:interior} then give convergence in $C^\infty_\loc(\Ostar)$.

\begin{proof}[Proof of Theorem~\ref{thm:1}]
For $\mu\in I_1$, testing $\mathfrak q_1(v,g)=(\mu r_\eps-1)\int Vvg$ against the columns of $\Psi^{(1)}$ gives
\[
 (c_1\mathcal A_1+o(1))c_\eps
 =\frac{\mu r_\eps-1}{\eps}\,(S_U I_m+o(1))c_\eps .
\]
Multiplying by $c_\eps^T$ and dividing by $|c_\eps|^2$ shows that the quotients $(\mu r_\eps-1)/\eps$ are bounded. Any limit $a$ satisfies $c_1\mathcal A_1 c=a S_U c$ with $c\ne0$. The limiting vectors form an orthogonal basis, so each eigenvalue occurs with its full multiplicity. Since every subsequence gives the same ordered list, for the full family
\[
 \mu_{\ell\eps}
 =\frac{1+\eps c_1\rho^1_\ell/S_U+o(\eps)}{p-\eps}
 =\frac1p+\eps\left(\frac1{p^2}+\frac{c_1\rho^1_\ell}{pS_U}\right)+o(\eps).
\]
By \eqref{eq:coords}, $c=\bc_\ell$, and \eqref{eq:far-basis} yields the exterior limit in \eqref{eq:firstprofiles}. Weak convergence follows from Lemma~\ref{lem:limits}. The positive eigenfunction $u$ gives $\mu_1=1/r_\eps$.
\end{proof}

\subsection{Eigenvalues and eigenfunctions near one}

Set
\[
 K_\eps=\eps^{-1}B^T\Psi^*L_2\Psi B,\qquad
 M_\eps=r_\eps[T_\eps]_V,\qquad z=\frac{\mu-1}{\eps}.
\]
Testing $\mathfrak q_2(v,g)=(\mu-1)r_\eps\int Vvg$ against the columns of $T_\eps$ gives
\begin{equation}\label{eq:pencil}
                       D_s K_\eps D_s x^{\eps}=z M_\eps x^{\eps} .
\end{equation}
By Proposition~\ref{prop:cluster-form} and \eqref{eq:hess},
\begin{equation}\label{eq:Klimit}
 \begin{aligned}
 K_\eps\to K&=\tfrac12 B^T\mathcal H B
 =c_1\begin{pmatrix}
 \nu^2\mathcal A_3&-\nu\bL\wP\\
 -\nu\wP^T\bL&-\wQ
 \end{pmatrix},\\
 M_\eps\to M&=p\diag(C_4 I_m,C_5^h I_{2nm},C_5^v I_m).
 \end{aligned}
\end{equation}
In particular, the vertical diagonal block of $D_s K_\eps D_s$ is $s^4 K_{vv}+o(s^4)$.

\begin{lemma}\label{lem:graded}
Give the three blocks $0,h,v$ the respective degrees $0,1,2$. Let $x^{\eps}\to d\ne0$ in \eqref{eq:pencil}. Then $z=O(1)$ and, along any subsequence where $z$ has a limit,
\begin{equation}\label{eq:zero-step}
 \diag(K_{00},0,0)d=(\lim z)Md .
\end{equation}
For $k=1,2$ denote by $P$ the blocks of degree less than $k$, and by $R$ the remaining blocks. Assume $d_P=0$ and $K_{PP}$ invertible. Use the degree $k$ as a block index. Then $z=O(s^{2k})$ and
\begin{align}
 D_{s,P}x_P/s^k&\longrightarrow-K_{PP}^{-1}K_{Pk}d_k,\label{eq:smaller}\\
 \diag\big((K/K_{PP})_{kk},0_{>k}\big)d_R
       &=(\lim z/s^{2k})M_{RR}d_R ,\label{eq:step}
\end{align}
where the last formula holds on convergent subsequences and the empty block is omitted for $k=2$.
\end{lemma}

\begin{proof}
Since $K_\eps$ and $M_\eps^{-1}$ are bounded, \eqref{eq:pencil} gives $z=O(1)$ and hence \eqref{eq:zero-step}. For $k=1,2$, set $y=D_{s,P}x_P$. Multiplying the $P$ rows by $D_{s,P}^{-1}$ yields
\[
 (K_\eps)_{PP}y+(K_\eps)_{PR}D_{s,R}x_R
             =zD_{s,P}^{-1}(M_\eps x^{\eps})_P .
\]
The inverse of $(K_\eps)_{PP}$ is bounded, $\|D_{s,P}^{-1}\|=s^{1-k}$, and $\|D_{s,R}\|=s^k$. In the remaining rows $(M_\eps x^{\eps})_R\to M_{RR}d_R\ne0$. Consequently
\[
 |y|\le C(s^k+|z|s^{1-k}),\qquad
 |z|\le Cs^k(|y|+s^k).
\]
Substitution gives $|z|\le Cs^{2k}+Cs|z|$, hence $z=O(s^{2k})$. After division by $s^k$ the right side of the $P$ equation is $O(s)$, while $D_{s,R}x_R/s^k\to(d_k,0_{>k})$. This proves \eqref{eq:smaller}. In the $R$ rows divide by $s^{2k}$ and use \eqref{eq:smaller}. Since $D_{s,R}/s^k$ tends to the projection onto block $k$, the limit is \eqref{eq:step}.
\end{proof}

We first apply Lemma~\ref{lem:graded} to the dilation modes.

\begin{proof}[Proof of Theorem~\ref{thm:4}]
Let $\zeta$ be a subsequential limit of $z=(\mu-1)/\eps$. Writing \eqref{eq:zero-step} in components gives
\[
 c_1\nu^2\mathcal A_3d_0=\zeta pC_4d_0,\qquad
 \zeta pC_5^h d_h=0,\qquad \zeta pC_5^v d_v=0.
\]
By \eqref{eq:graph} and \eqref{eq:A13}, $\mathcal A_3$ is positive definite. Thus $\zeta=0$ forces $d_0=0$, whereas $\zeta\ne0$ forces $d_h=d_v=0$ and $\zeta>0$. Since the limiting vectors form an $M$-orthogonal basis, exactly $m$ lie in the scale subspace. Their ordered limits are
\[
 \zeta_k=\frac{c_1\nu^2}{pC_4}\rho_k^3=b_3\rho_k^3,\qquad 1\le k\le m .
\]
All remaining limits are zero. The positive limits therefore correspond to the last $m$ eigenvalues in $I_2$, and their values are independent of the chosen subsequence. This proves \eqref{eq:thm4} with multiplicities.

For these $m$ eigenvalues, $d_h=d_v=0$ and $d_0=\dscale_\ell$ by \eqref{eq:coords}. Formula \eqref{eq:far-basis} with $k=0$ gives the limit $C_2\nu\bG\bL\dscale_\ell=pC_3\bG\bL\dscale_\ell$ in \eqref{eq:dilprofiles}. The spectral gap follows from Propositions~\ref{prop:upper} and~\ref{prop:cluster-form}.
\end{proof}

\begin{proof}[Proof of Theorem~\ref{thm:profiles}]
For the remaining eigenfunctions in $I_2$, \eqref{eq:zero-step} gives $d_0=0$. Thus the vectors $\bd_\ell=(d_h,d_v)$ form a $\mathsf C$-orthogonal basis, and \eqref{eq:coords} gives \eqref{eq:thm2lim}. For $k=1$ in Lemma~\ref{lem:graded}, the eliminated block is $K_{00}=c_1\nu^2\bL\mathcal M_1\bL$. Writing $R=\{h,v\}$, we have
\[
 -K_{00}^{-1}K_{0R}=\nu^{-1}\bL^{-1}\mathcal M_1^{-1}\wP,
 \qquad K_{R0}K_{00}^{-1}K_{0R}=c_1\wP^T\mathcal M_1^{-1}\wP .
\]
Only the horizontal columns contribute to \eqref{eq:smaller} at this scale. Since $K_{RR}=-c_1\wQ$, we obtain
\begin{equation}\label{eq:first-schur}
 \nu\bL x_0/s\longrightarrow\mathcal M_1^{-1}\wP_h d_h,\qquad
 K/K_{00}=-c_1\Atwo .
\end{equation}
Formula \eqref{eq:thm2far} follows from the first limit and \eqref{eq:far-basis} with $k=1$, since $\eps s=\eps^{(Q-1)/(Q-2)}$.
\end{proof}

At the horizontal scale, \eqref{eq:step} becomes
\begin{equation}\label{eq:heq}
 -c_1\mathcal A_{2,hh}d_h=\ell_h pC_5^h d_h,\qquad
 0=\ell_h pC_5^v d_v,\qquad \ell_h=\lim\frac{\mu-1}{\eps s^2}.
\end{equation}
Since the limiting vectors form a $\mathsf C$-orthogonal basis, the $(2n+1)m$ ordered quotients in \eqref{eq:heq} converge to the eigenvalues of $-b_h\mathcal A_{2,hh}$ and $m$ additional zeros, counted with multiplicity. The zero eigenspace is $\ker\mathcal A_{2,hh}\times\R^m$.

\begin{proof}[Proof of Theorem~\ref{thm:2}]
Under \eqref{eq:N}, the $2nm$ vectors corresponding to nonzero limits in \eqref{eq:heq} satisfy $d_v=0$. Their horizontal components form an orthogonal eigenbasis of $\mathcal A_{2,hh}$. The $k_+$ negative limits precede the $m$ zeros, which in turn precede the positive limits. This gives the indexing in \eqref{eq:thm2}, with $\eps s^2=\eps^{Q/(Q-2)}$.
\end{proof}

\begin{proof}[Proof of Theorem~\ref{thm:3}]
Under \eqref{eq:N}, the $m$ vectors corresponding to zero limits in \eqref{eq:heq} satisfy $d_0=d_h=0$. For $P=\{0,h\}$, $K_{PP}$ is invertible by \eqref{eq:Klimit} and Lemma~\ref{lem:hess}. For $k=2$, Lemma~\ref{lem:graded} gives $z=O(s^4)$ and the limits
\[
 \alpha=\lim\frac{\nu\bL x_0}{s^2},\qquad e=\lim\frac{x_h}{s}.
\]
Write $\wP=(\wP_h,\wP_v)$ and split $\wQ$ into the same blocks as $\Atwo$. Using \eqref{eq:Klimit} in \eqref{eq:smaller}, the scale and horizontal rows become
\[
 \mathcal M_1\alpha=\wP_h e+\wP_v d_v,\qquad
 \wP_h^T\alpha+\wQ_{hh}e+\wQ_{hv}d_v=0 .
\]
Substituting the first equation into the second gives
$\mathcal A_{2,hh}e+\mathcal A_{2,hv}d_v=0$. Hence
\begin{equation}\label{eq:mixcoeff}
 \frac{x_h}{s}\to e_\ell=-\mathcal A_{2,hh}^{-1}\mathcal A_{2,hv}d_v,\qquad
 \frac{\nu\bL x_0}{s^2}\to\mathcal M_1^{-1}\wP
                   \binom{e_\ell}{d_v}.
\end{equation}
The remaining row of \eqref{eq:step} now reads
\begin{align*}
 \left(\lim\frac{\mu-1}{\eps s^4}\right)p C_5^v d_v
 &=-c_1\big(\wP_v^T\alpha+\wQ_{vh}e_\ell+\wQ_{vv}d_v\big)\\
 &=-c_1\big(\mathcal A_{2,vh}e_\ell+\mathcal A_{2,vv}d_v\big)
 =-c_1\fS d_v .
\end{align*}
Thus $K/K_{PP}=-c_1\fS$. The $m$ vectors $d_v$ form an orthogonal basis. Since $\eps s^4=\eps^{(Q+2)/(Q-2)}$, ordering the limiting eigenvalues proves \eqref{eq:thm3} even when $\fS$ is singular.

Although $x_h\to0$, the horizontal coefficient in the exterior expansion is $s x_h/s^2\to e_\ell$. Thus it enters at the same order as the vertical coefficient $s^2 x_v/s^2\to d_v$. Substitution in \eqref{eq:far-basis} with $k=2$ gives \eqref{eq:thm3far}, since $S_{ia}=\Lambda_iG_i^a$.

For $a\in\cI_h$ put $l_a(\eta)=(\xi_{i\eps}^{-1}\circ\eta)_a$. Since $\Lap l_a=0$, Green's identity gives
\[
 \frac{\mu r_\eps}{\eps s^2}\int_{B_i} l_a Vv
 =\cB_{B_i}\left(l_a,\frac{v}{\eps s^2}\right)
 \longrightarrow C_2(\bw_h e_\ell)_{(i,a)} .
\]
The spheres $\partial B_i$ converge by left translation to $\partial B(\xi_i^0,r)$ and lie in a fixed compact subset of $\Ostar$, so \eqref{eq:thm3far} applies to the flux. The limiting coordinate vanishes at $\xi_i^0$, with horizontal derivatives $\delta_{ab}$ and vertical derivative zero. By \eqref{eq:res1} and antisymmetry only $G_i^a$ contributes, with positive sign. Since $\mu r_\eps\to p$, we obtain \eqref{eq:thm3mix}.
\end{proof}

\begin{proof}[Proof of Corollary~\ref{cor:m1}]
For $m=1$, (C1) and (C2) give $\lambda^{Q-2}\tau(\xi^0)=C_0$ and $W_a\tau(\xi^0)=0$ for all $a\in\cI$. Thus $\wP=0$ and $\Atwo=-\frac12\bw\mathbf H\bw$. Since $\mathbf H$ is congruent to the coordinate Hessian of $\tau$ at $\xi^0$, Theorem~\ref{thm:index} gives the index and nondegeneracy assertions. If $\mathbf H_{hh}$ is nonsingular, \eqref{eq:N} holds and
\[
 \mathcal A_{2,hh}=-\tfrac12\lambda^Q\mathbf H_{hh},\qquad
 \fS=-\tfrac12\lambda^{Q+2}\big(T^2\tau(\xi^0)-\mathbf h^T\mathbf H_{hh}^{-1}\mathbf h\big).
\]
The expansions follow from Theorems~\ref{thm:2} and~\ref{thm:3}.
\end{proof}

\section{Construction of multi-bubble solutions}\label{sec:exist}

To compute the gradient of the reduced energy, we differentiate the orthogonality conditions and apply \eqref{eq:cutoff-P}.

\subsection{The approximate kernel and the error}

Let $x=(\lambda,\xi)$ vary in a relatively compact open subset of $\mathcal X$. All estimates are uniform in $x$. With the notation of \eqref{eq:short}, write
\[
 r=r_\eps,\quad q=q_\eps,\quad
 \theta_i=\lambda_i s,\quad
 \theta=\max_i\theta_i,\quad
 U_i=U_{\theta_i,\xi_i},\quad \mathsf V=\sum_i PU_i .
\]
Choose $\rho>0$ so that the balls $B(\xi_i,4\rho)\Subset\Omega$ are pairwise disjoint and set $B_i=B(\xi_i,2\rho)$. Let $\|\cdot\|_*$ denote the $L^{2Q/(Q+2)}(\Omega)$ norm. The Dirichlet inverse $i^*$ of $-\Lap$ satisfies $\|i^*f\|\le S^{-1/2}\|f\|_*$.

Set $\cI_0=\{0\}\cup\cI$, $k_0=0$, $C^{(0)}=C_4$, $C^{(a)}=C_5^h$ for $a\in\cI_h$ and $C^{(2n+1)}=C_5^v$. The parameter derivatives corresponding to the fields $Y_{ib}$ in \eqref{eq:Y} are
\[
 \partial_{i0}=\lambda_i\partial_{\lambda_i},\qquad
 \partial_{ia}=W_a^{(\xi_i)}\quad(a\in\cI).
\]
For $b\in\cI_0$ put $Z_{ib}=Y_{ib}U_i$, $PZ_{ib}=i^*(pU_i^{p-1}Z_{ib})$ and
\begin{equation}\label{ex:Z}
 \mathsf H_{ib}=p\theta_i^{k_b}U_i^{p-1}Z_{ib},\qquad
 \mathsf Z_{ib}=i^*\mathsf H_{ib}=\theta_i^{k_b}PZ_{ib}.
\end{equation}
We write $\mathsf E=\operatorname{span}\{\mathsf Z_{ib}\}$ and denote the orthogonal projections onto $\mathsf E$ and $\mathsf E^\perp$ by $\Pi$ and $\Pi^\perp$.

By \eqref{eq:frames}, $\partial_{ib}U_i=-Z_{ib}$ and $\partial_{ib}\mathsf V=-PZ_{ib}$. With $Z_b$ as in \eqref{eq:mode-gram}, we have
\begin{equation}\label{ex:Zscale}
\begin{aligned}
 Z_{ib}(\xi_i\circ\delta_{\theta_i}\zeta)&=\theta_i^{-\nu-k_b} Z_b(\zeta),\\
 \mathsf H_{ib}(\xi_i\circ\delta_{\theta_i}\zeta)&=\theta_i^{-\nu-2}(pU^{p-1}Z_b)(\zeta).
\end{aligned}
\end{equation}
The normalization in \eqref{ex:Z} gives all the sources the same homogeneity. Differentiating \eqref{ex:Zscale} and denoting the formal adjoint in Haar measure by $Y_{ib}^*$, we obtain
\begin{equation}\label{ex:adjoint}
 \partial_{ib}\mathsf H_{ic}=Y_{ib}^*\mathsf H_{ic},\qquad
 Y_{i0}^*=-\cD^{\xi_i}-(\nu+2),\qquad Y_{ia}^*=-\tW_a^{\xi_i}.
\end{equation}

\begin{lemma}\label{lem:ex-approx}
For the above parameters, the following estimates hold as $\eps\to0$.
\begin{align}
 \|U_i-PU_i\|_\infty+\|Z_{ib}-PZ_{ib}\|_\infty
   &\le C\sqrt\eps ,\label{ex:proj}\\
 \left\|\mathsf V^r-\sum_i U_i^p\right\|_*&\le C\varsigma_\eps ,\label{ex:err}\\
 \langle\mathsf Z_{ib},\mathsf Z_{jc}\rangle
   &=p C^{(b)}\delta_{ij}\delta_{bc}+o(1),\label{ex:gram}\\
 \|r\mathsf V^{r-1}\mathsf Z_{ib}-\mathsf H_{ib}\|_*&=o(1).\label{ex:approx-kernel}
\end{align}
\end{lemma}

\begin{proof}
By \eqref{eq:bubble}, $|Z_b(\zeta)|\le C(1+|\zeta|)^{2-Q-k_b}$. Thus $U_i$ and $Z_{ib}$ are $O(\theta^\nu)$ outside $B(\xi_i,\rho)$. As in \eqref{eq:PU}, the weak maximum principle applied to the harmonic differences gives \eqref{ex:proj}. By \eqref{ex:Zscale},
\begin{equation}\label{ex:source}
 \|\mathsf H_{ic}\|_*\le C,\qquad
 \|\mathsf H_{ic}\|_1\le C\sqrt\eps,\qquad
 \|Y_{ib}^*\mathsf H_{ic}\|_*\le C\theta_i^{-k_b}.
\end{equation}
Both $pU^{p-1}Z_c$ and its derivatives under $\cD$ or $\tW_a$ are $O((1+|\zeta|)^{-Q-2-k_c})$. Outside $B(\xi_i,\rho)$, $\mathsf H_{ic}$ and its spatial derivatives of any fixed order are $O(\theta^{\nu+2})$.

For \eqref{ex:err}, the bound $\mathsf V\le C\eps^{-1/2}$ and the mean value theorem give
\[
 |\mathsf V^r-\mathsf V^p|\le C\eps(1+|\log\eps|\mathsf V^p),\qquad \|\mathsf V^p\|_*\le C .
\]
On $B_i$, $\mathsf V=U_i+O(\sqrt\eps)$, so $|\mathsf V^p-\sum_jU_j^p|\le C(\sqrt\eps\,U_i^{p-1}+\eps^{p/2})$. Outside the balls the latter difference is $O(\eps^{p/2})$. To see how the dimension enters, put $d=2Q/(Q+2)$. Since $Q/d-2=\nu$ and $U^{p-1}\le C(1+|\zeta|)^{-4}$, polar integration after rescaling gives
\[
 \|U_i^{p-1}\|_{L^d(B_i)}
 \le C\theta_i^\nu
 \left(1+\int_1^{2\rho/\theta_i}l^{Q-1-4d}\,dl\right)^{1/d}.
\]
Here $Q-4d=Q(Q-6)/(Q+2)$. Thus the integral stays bounded for $Q=4$, grows logarithmically for $Q=6$, and is $O(\theta_i^{4d-Q})$ for $Q\ge8$. In the last case $\nu+4-Q/d=2$. Consequently
\[
 \left\|\mathsf V^p-\sum_j U_j^p\right\|_*
 \le C\eps^{p/2}+C\sqrt\eps
 \begin{cases}
 \theta^\nu,&Q=4,\\
 \theta^2|\log\theta|^{2/3},&Q=6,\\
 \theta^2,&Q\ge8 .
 \end{cases}
\]
Since $\sqrt\eps\,\theta^2\asymp\eps^{p/2}$, combining this with the estimate for $\mathsf V^r-\mathsf V^p$ proves \eqref{ex:err}.

For fixed $R$, rescaling in $B(\xi_j,R\theta_j)$ gives
\[
 (\theta_j^\nu\mathsf V,\ \theta_j^\nu\mathsf Z_{ib},\ \theta_j^2 r\mathsf V^{r-1})
      (\xi_j\circ\delta_{\theta_j}\zeta)
 \longrightarrow (U,\ \delta_{ij}Z_b,\ pU^{p-1})
\]
uniformly for $|\zeta|\le R$, since $\theta_j^{\nu\eps}\to1$. On the complement $F_R$ of the union of these balls, $\mathsf V\le\sum_j U_j$ and $(r-1)Q/2\le p+1$. Hence \eqref{ex:Zscale} and the integrability of $U^{p+1}$ give
\begin{equation}\label{ex:tail}
 \lim_{R\to\infty}\limsup_{\eps\to0}
 \big(\|\mathsf V^{r-1}\|_{L^{Q/2}(F_R)}
       +\|\mathsf H_{ib}\|_{L^{2Q/(Q+2)}(F_R)}\big)=0 .
\end{equation}
Since $\|\mathsf Z_{ib}\|_{p+1}\le C$ by \eqref{ex:source}, H\"older's inequality and \eqref{ex:tail} allow passage to the limit in $\langle\mathsf Z_{ib},\mathsf Z_{jc}\rangle=\int_\Omega\mathsf H_{ib}\mathsf Z_{jc}$ and in the norm in \eqref{ex:approx-kernel}. The limits follow from \eqref{eq:mode-gram} and \eqref{ex:Zscale}, respectively.
\end{proof}

\subsection{The auxiliary equation}

\begin{proposition}\label{prop:ex-linear}
For all sufficiently small $\eps$ the operator
\[
 \mathcal L_\eps\phi=\Pi^\perp[\phi-i^*(r\mathsf V^{r-1}\phi)]
       \quad\text{on }\mathsf E^\perp
\]
is invertible and $\|\mathcal L_\eps^{-1}\|\le C$.
\end{proposition}

\begin{proof}
For fixed $\eps$, $\mathsf V$ is bounded and $\Ss\hookrightarrow L^2(\Omega)$ is compact. Hence $\mathcal L_\eps$ is Fredholm of index zero. If the uniform lower bound fails, there exist $\phi\in\mathsf E^\perp$ with $\|\phi\|=1$ and $\mathcal L_\eps\phi\to0$ along a sequence $\eps\to0$. By self-adjointness of $L=I-i^*(r\mathsf V^{r-1}\,\cdot\,)$ and \eqref{ex:approx-kernel},
\[
 \langle L\phi,\mathsf Z_{ib}\rangle=\langle\phi,L\mathsf Z_{ib}\rangle=o(1).
\]
Thus $\Pi L\phi\to0$ by \eqref{ex:gram}, and $L\phi\to0$ in $\Ss$.

For each $i$, after extension by zero and passage to a subsequence, $\phi_i^\sharp(\zeta)=\theta_i^\nu\phi(\xi_i\circ\delta_{\theta_i}\zeta)$ converges weakly in $D^{1,2}(\Hn)$ and strongly in $L^2_\loc$ to some $\psi_i$. Given $w\in C_c^\infty(\Hn)$, put
\[
 w_{i,\eps}(\eta)=\theta_i^{-\nu}w\big(\delta_{1/\theta_i}(\xi_i^{-1}\circ\eta)\big).
\]
For small $\eps$ this function is supported in $B_i$ and $\|w_{i,\eps}\|=\|w\|_{D^{1,2}(\Hn)}$. Writing $\mathsf V_i^\sharp(\zeta)=\theta_i^\nu\mathsf V(\xi_i\circ\delta_{\theta_i}\zeta)$, we obtain
\[
 o(1)=\langle L\phi,w_{i,\eps}\rangle
 =\int_{\Hn}\nH\phi_i^\sharp\cdot\nH w
 -r\theta_i^{\nu\eps}\int_{\Hn}(\mathsf V_i^\sharp)^{r-1}\phi_i^\sharp w .
\]
The coefficient $r\theta_i^{\nu\eps}(\mathsf V_i^\sharp)^{r-1}$ converges locally uniformly to $pU^{p-1}$. Hence $-\Lap\psi_i=pU^{p-1}\psi_i$. On the other hand, by \eqref{ex:Zscale} and the zero extension,
\[
 0=\langle\phi,\mathsf Z_{ib}\rangle
   =p\int_{\Hn}U^{p-1}Z_b\phi_i^\sharp
   \longrightarrow p\int_{\Hn}U^{p-1}Z_b\psi_i .
\]
Indeed $U^{p-1}Z_b\in L^{2Q/(Q+2)}(\Hn)$, so this integral defines a continuous linear functional on $D^{1,2}(\Hn)$. Lemma~\ref{lem:spec} now gives $\psi_i=0$ for every $i$.

To return to the original energy, split the integral into the rescaled balls and their complement $F_R$ from \eqref{ex:tail}. For fixed $R$,
\[
 \int_\Omega\mathsf V^{r-1}\phi^2
 \le C_R\sum_i\int_{B(0,R)}|\phi_i^\sharp|^2
   +S^{-1}\|\mathsf V^{r-1}\|_{L^{Q/2}(F_R)}\|\phi\|^2 .
\]
The first term tends to zero by local $L^2$ convergence. Taking the upper limit as $\eps\to0$ and then letting $R\to\infty$ gives $\int_\Omega\mathsf V^{r-1}\phi^2=o(1)$. This contradicts
$\langle L\phi,\phi\rangle=1-r\int_\Omega\mathsf V^{r-1}\phi^2=o(1)$.
\end{proof}

\begin{proposition}\label{prop:ex-nonlinear}
For all sufficiently small $\eps$ there is a unique correction $\phi\in\mathsf E^\perp$ in a ball of radius $C\varsigma_\eps$ and a unique vector $\beta=(\beta_{ib})$ such that
\begin{equation}\label{ex:aux}
 u=\mathsf V+\phi,\qquad u-i^*(u_+^r)=\sum_{i,b}\beta_{ib}\mathsf Z_{ib}.
\end{equation}
The pair $(\phi,\beta)$ depends $C^1$ on the parameters and satisfies
\begin{equation}\label{ex:aux-eq}
 \|\phi\|+|\beta|\le C\varsigma_\eps,\qquad
 -\Lap u=u_+^r+h,\qquad h=\sum_{i,b}\beta_{ib}\mathsf H_{ib}.
\end{equation}
\end{proposition}

\begin{proof}
Set $f(t)=t_+^r$, $R=\mathsf V^r-\sum_i U_i^p$ and $N(\phi)=f(\mathsf V+\phi)-f(\mathsf V)-f'(\mathsf V)\phi$. The projected equation reads
\[
 \phi=\mathcal L_\eps^{-1}\Pi^\perp i^*\big(R+N(\phi)\big).
\]
For $\|\phi\|\le1$ and $\sigma=\min\{r-1,1\}$, H\"older's inequality gives
\[
 \|f'(\mathsf V+\phi)-f'(\mathsf V)\|_{Q/2}\le C\|\phi\|^\sigma .
\]
This follows from the $(r-1)$-H\"older continuity of $t_+^{r-1}$ for $r\le2$ and the bound $C(\mathsf V+|\phi|)^{r-2}|\phi|$ for the difference when $r>2$, since $\|\mathsf V\|_{p+1}\le C$. For $\|\phi_1\|,\|\phi_2\|\le\delta\le1$, integrate the derivative of $N$ along the segment joining $\phi_1$ and $\phi_2$. The preceding bound and the Sobolev inequality give
\[
 \|N(\phi_1)-N(\phi_2)\|_*\le C\delta^\sigma\|\phi_1-\phi_2\|.
\]
Denote the right side of the projected equation by $\mathcal T_\eps(\phi)$. By \eqref{ex:err} and Proposition~\ref{prop:ex-linear},
\[
 \|\mathcal T_\eps(0)\|\le C_*\varsigma_\eps,\qquad
 \|\mathcal T_\eps(\phi_1)-\mathcal T_\eps(\phi_2)\|
 \le C_*\delta^\sigma\|\phi_1-\phi_2\|.
\]
Choose $\delta=2C_*\varsigma_\eps$. Since $\sigma$ stays bounded away from zero, $C_*\delta^\sigma\le1/2$ for small $\eps$. Thus $\mathcal T_\eps$ maps the closed ball of radius $\delta$ in $\mathsf E^\perp$ into itself and has a unique fixed point there. At this point
\[
 u-i^*(u_+^r)=\phi-i^*\big(r\mathsf V^{r-1}\phi+R+N(\phi)\big)
\]
belongs to $\mathsf E$ and has norm $O(\varsigma_\eps)$. The uniform positive definiteness of the Gram matrix in \eqref{ex:gram} gives the unique coefficients in \eqref{ex:aux} and $|\beta|\le C\varsigma_\eps$.

For fixed $\eps$, \eqref{ex:Z} gives smooth dependence of $\mathsf Z_{ib}$ on $x$, and the preceding estimate shows that $u\mapsto f(u)$ is $C^1$ from $\Ss$ to $L^{2Q/(Q+2)}$. To handle the dependence of $\mathsf E^\perp$ on $x$, impose orthogonality as part of the equation in the fixed space $\Ss\times\R^{(2n+2)m}$. The derivative in $(\phi,\beta)$ maps $(w,b)$ to
\[
 \left(w-i^*(f'(u)w)-\sum_{i,c}b_{ic}\mathsf Z_{ic},\
               \big(\langle w,\mathsf Z_{ic}\rangle\big)_{i,c}\right).
\]
For arbitrary prescribed data, the second component determines $\Pi w$ by \eqref{ex:gram}. In the $\Pi^\perp$ projection of the first component, the operator on $\Pi^\perp w$ differs from $\mathcal L_\eps$ by at most $C\|\phi\|^\sigma$ in operator norm. It is invertible by Proposition~\ref{prop:ex-linear}. The remaining $\Pi$ projection then determines $b$ uniquely. The implicit function theorem gives the asserted $C^1$ dependence.
\end{proof}

\subsection{The derivative of the reduced energy}

Let
\[
 I_\eps(w)=\frac12\int_\Omega|\nH w|^2-\frac1q\int_\Omega w_+^q,
 \qquad J_\eps(x)=I_\eps(\mathsf V+\phi).
\]
Choose $\chi_i\in C^\infty_c(B_i)$ by translating a fixed cutoff so that $\chi_i=1$ on $B(\xi_i,\rho)$.

\begin{lemma}\label{lem:ex-C1}
The critical points of $J_\eps$ are precisely the parameters for which $\beta=0$. The parameter derivatives satisfy
\begin{equation}\label{ex:cancel}
 \partial_{ib}J_\eps=-\int_\Omega\chi_i h Y_{ib}u+o(\eps)\qquad(b\in\cI_0).
\end{equation}
\end{lemma}

\begin{proof}
For fixed $\eps$, Remark~\ref{rem:local-source} applied to $|u|+\|h\|_\infty^{1/r}$ on sufficiently small interior balls gives $u\in L^\infty_\loc$. By Lemma~\ref{lem:interior}, $u\in\Gamma^{2+\alpha}_\loc$ for some $\alpha>0$.

Write $Y=Y_{ib}$. The derivative of $\phi$ need not be orthogonal to the approximate kernel, since the kernel varies with the parameters. Differentiating $\int_\Omega\phi\,\mathsf H_{jc}=0$ and using \eqref{ex:adjoint}, we find
\[
 \int_\Omega\mathsf H_{jc}\partial_{ib}\phi
 =-\delta_{ij}\int_\Omega\phi\,Y^*\mathsf H_{ic}.
\]
Thus the chain rule, $I_\eps'(u)[w]=\int_\Omega h w$ and $\partial_{ib}\mathsf V=-PZ_{ib}$ give
\begin{equation}\label{ex:derivative}
 \partial_{ib}J_\eps
 =-\int_\Omega h PZ_{ib}-\sum_c\beta_{ic}\int_\Omega\phi\,Y^*\mathsf H_{ic}.
\end{equation}
The factors $\theta_i^{k_b}$ compensate for the different sizes of the parameter derivatives. Define
\[
 \mathsf G_{ib,jc}=\langle\mathsf Z_{ib},\mathsf Z_{jc}\rangle,\qquad
 E_{ib,jc}=\delta_{ij}\theta_i^{k_b}\int_\Omega\phi\,Y_{ib}^*\mathsf H_{ic}.
\]
Since $\theta_i^{k_b}PZ_{ib}=\mathsf Z_{ib}$, \eqref{ex:derivative} becomes
\[
 \big(\theta_i^{k_b}\partial_{ib}J_\eps\big)_{ib}=-(\mathsf G+E)\beta .
\]
By \eqref{ex:source},
$|E_{ib,jc}|\le C\theta_i^{k_b}\|\phi\|_{p+1}\|Y_{ib}^*\mathsf H_{ic}\|_*\le C\|\phi\|=o(1)$.
Hence $\mathsf G+E$ is invertible by \eqref{ex:gram}. The fields $\partial_{ib}$ form a frame, so $\nabla J_\eps=0$ if and only if $\beta=0$.

Adding $\int_\Omega\chi_i hYu$ to \eqref{ex:derivative} and integrating $Y\phi$ by parts gives
\begin{equation}\label{ex:local-error}
 \int_\Omega h(\chi_i Y\mathsf V-PZ_{ib})
  +\int_\Omega\phi\left[Y^*(\chi_i h)-\sum_c\beta_{ic}Y^*\mathsf H_{ic}\right].
\end{equation}
On $B_i$, interior estimates for the harmonic projection errors and the explicit bounds for the other bubbles give $Y(\mathsf V-U_i)=O(\sqrt\eps)$. Since $YU_i=Z_{ib}=O(\sqrt\eps)$ off $B(\xi_i,\rho)$, \eqref{ex:proj} gives $\chi_i Y\mathsf V-PZ_{ib}=O(\sqrt\eps)$ throughout $\Omega$. By \eqref{ex:source}, $\|h\|_1\le C\sqrt\eps\,|\beta|$, so the first integral in \eqref{ex:local-error} is $O(\eps|\beta|)$.

In the second integral it is important to perform the cancellation before estimating the derivatives. In fact,
\[
 \begin{aligned}
 Y^*(\chi_i h)-\sum_c\beta_{ic}Y^*\mathsf H_{ic}
 &=\sum_c\beta_{ic}Y^*((\chi_i-1)\mathsf H_{ic})\\
 &\quad+\sum_{j\ne i}\sum_c\beta_{jc}Y^*(\chi_i\mathsf H_{jc}).
 \end{aligned}
\]
The first sum vanishes on $B(\xi_i,\rho)$, while the second is supported in $B_i$, away from every $\xi_j$ with $j\ne i$. Thus every differentiated source is evaluated away from its own centre. The bounds following \eqref{ex:source} give
\[
 \left|\partial_{ib}J_\eps+\int_\Omega\chi_i hY_{ib}u\right|
 \le C\eps|\beta|+C\theta^{\nu+2}|\beta|\|\phi\|_1=o(\eps),
\]
where we used \eqref{ex:aux-eq} and $\varsigma_\eps^2=o(\eps)$. This proves \eqref{ex:cancel} also for the vertical derivative, for which the direct bound in \eqref{ex:source} would cost a factor $\theta_i^{-2}$.
\end{proof}

\begin{proposition}\label{prop:ex-energy}
On compact subsets of $\mathcal X$ we have
\begin{equation}\label{ex:C1-energy}
 J_\eps=\mathcal E_\eps+\frac{\eps}{2}\Upsilon_m+o(\eps)
 \qquad\text{in }C^1,
\end{equation}
where
\[
 \mathcal E_\eps=m\left[\left(\frac12-\frac1q\right)S_U
 +\frac{\eps}{p+1}\int_{\Hn}U^{p+1}\log U
 -\frac{\eps\log\eps}{2(p+1)}S_U\right].
\]
\end{proposition}

\begin{proof}
\emph{Gradient.}
Evaluate $\cU$ and $\fg_i$ in \eqref{eq:gi} at $x$. On compact annuli in $\Omega$ away from the centres, \eqref{eq:PU}, \eqref{eq:bubble} and $\|\phi\|=o(\sqrt\eps)$ give
\[
 u/t_\eps-\cU=o(1)\quad\text{in }L^{p+1}.
\]
Let $K\Subset K'$ be two such annuli and put $M=\|h\|_{L^\infty(K')}$. Since $\theta^\nu\asymp t_\eps$, $M\le C\theta^{\nu+2}|\beta|$ and $\nu+2=\nu p$, we have
\[
 \frac{M^{1/r}}{t_\eps}\le C\theta^{\nu\eps/r}|\beta|^{1/r}=o(1).
\]
In particular $\||u|+M^{1/r}\|_{L^{p+1}(K')}=O(t_\eps)$. Covering $K$ by finitely many balls whose doubles lie in $K'$ and applying Remark~\ref{rem:local-source} gives $\|u\|_{L^\infty(K)}\le Ct_\eps$. The equation
\[
 -\Lap(u/t_\eps)=t_\eps^{r-1}(u/t_\eps)_+^r+h/t_\eps
\]
and Lemma~\ref{lem:interior} give local uniform $\Gamma^{2+\alpha}$ bounds, since $h/t_\eps$ tends to zero with its derivatives. Compactness in $C^1$ and the $L^{p+1}$ limit give $u/t_\eps-\cU=o(1)$ in $C^1$ on smaller annuli.

From $\|u-U_i\|_{L^{p+1}(B_i)}=o(1)$ and $\theta_i^{\nu\eps}\to1$ we have $\int_\Omega\chi_i u_+^q=S_U+o(1)$. The term in \eqref{eq:cutoff-P} containing $(X\chi_i)u_+^q$ is $O(\eps^{q/2})=o(\eps)$. Using \eqref{eq:Fflux} and \eqref{eq:commflux} for the quadratic terms, we obtain
\[
 \int_\Omega\chi_i hY_{ib}u
 =\frac{\eps c_1}{2}\cB_i(Y_{ib}\cU,\cU)
    +\delta_{b0}\frac{\nu\eps}{q}S_U+o(\eps).
\]
By \eqref{eq:simple-flux}, \eqref{ex:cancel} and $S_U/(p+1)=c_1C_0$,
\begin{align*}
 \partial_{i0}J_\eps&=-\eps\nu c_1(\Lambda_i\fg_i(\xi_i)+C_0)+o(\eps),\\
 \partial_{ia}J_\eps&=-\eps c_1\Lambda_i W_a\fg_i(\xi_i)+o(\eps)\qquad(a\in\cI).
\end{align*}
The formulas in \eqref{eq:reduced-grad} identify these derivatives with those of $\eps\Upsilon_m/2$ up to $o(\eps)$. The change of frame to coordinate derivatives is uniformly bounded on compact subsets of $\mathcal X$.

\emph{Energy level.}
Since $I_\eps'(\mathsf V)[\phi]=-\int_\Omega R\phi$ with $R=\mathsf V^r-\sum_i U_i^p$, the first variation is bounded by $C\varsigma_\eps\|\phi\|$ by \eqref{ex:err}. Along the segment from $\mathsf V$ to $u$, the $L^{Q/2}$ norm of $r(\mathsf V+t\phi)_+^{r-1}$ is uniformly bounded. Taylor's formula and \eqref{ex:aux-eq} therefore give
\[
 |J_\eps-I_\eps(\mathsf V)|
 \le C\big(\varsigma_\eps\|\phi\|+\|\phi\|^2\big)=o(\eps).
\]
On $B_i$ the functions $w_i=\mathsf V-U_i$ satisfy
\[
 w_i=C_2\sqrt\eps\,\fg_i+O(\theta^{\nu+2}),\qquad
 \int_{B_i} U_i^a w_i
   =\eps c_1\Lambda_i\fg_i(\xi_i)+o(\eps)
   \quad(a=p,r).
\]
The first estimate follows from \eqref{eq:PU} and \eqref{eq:bubble}. For the second, put $\eta_i(\zeta)=\xi_i\circ\delta_{\theta_i}\zeta$. Since $Q-\nu a=\nu+\nu(p-a)$, we obtain
\[
 \int_{B_i}U_i^a w_i
 =C_2\sqrt\eps\,\theta_i^{\nu+\nu(p-a)}
 \left(\int_{B(0,2\rho/\theta_i)}
 U^a(\zeta)\fg_i(\eta_i(\zeta))\,d\zeta+O(\theta^2)\right).
\]
For $a=p,r$ we have $\theta_i^{\nu(p-a)}=1+o(1)$. On every fixed ball, $\fg_i(\eta_i(\zeta))-\fg_i(\xi_i)=o(1)$ uniformly in the parameters. The integrands are bounded by $C(1+|\zeta|)^{-Q-1}$, so the integral equals $C_2\fg_i(\xi_i)+o(1)$. Now use $\theta_i^\nu=\sqrt\eps\,\Lambda_i$.

It follows that, with $D=c_1\sum_i\Lambda_i\fg_i(\xi_i)$,
\begin{align*}
 \int_\Omega|\nH\mathsf V|^2&=\sum_i\int_\Omega U_i^p\mathsf V
     =m S_U+\eps D+o(\eps),\\
 \int_\Omega\mathsf V^q
   &=\sum_i\theta_i^{\nu\eps}\int_{\Hn}U^q+q\eps D+o(\eps).
\end{align*}
For the first identity, $\int_\Omega\mathsf V=O(\sqrt\eps)$ and $U_i^p=O(\theta^{\nu+2})$ off $B_i$. The integrals of $U_i^{p+1}$ and $U_i^q$ over $\Hn\setminus B_i$ are $O(\eps^{q/2})$. For the second identity, the integrated Taylor remainder for $(U_i+w_i)^q$ on $B_i$ is bounded by $C\eps\int_{B_i}U_i^{q-2}+C\eps^{q/2}=o(\eps)$, since $U_i$ is bounded in $L^{p+1}$ and tends to zero in measure uniformly in $x$. Outside the balls $\mathsf V=O(\sqrt\eps)$. Expanding the two factors in the sum gives
\[
 \theta_i^{\nu\eps}
 =1+\eps\big(\nu\log\lambda_i+\tfrac12\log\eps\big)+o(\eps),
 \qquad
 \int_{\Hn}U^q=S_U-\eps\int_{\Hn}U^{p+1}\log U+o(\eps).
\]
The interaction term contributes $\eps D/2$ to the Dirichlet part of the energy and $-\eps D$ to the nonlinear part. Hence
\[
 J_\eps-\mathcal E_\eps
 =-\frac{\eps}{2}D
  -\frac{\eps\nu S_U}{p+1}\sum_i\log\lambda_i+o(\eps)
 =\frac{\eps}{2}\Upsilon_m+o(\eps),
\]
because $\Upsilon_m=-D-c_2\sum_i\log\lambda_i$ and $c_2=2\nu S_U/(p+1)$. Together with the gradient expansion this proves \eqref{ex:C1-energy}.
\end{proof}

\begin{proof}[Proof of Theorem~\ref{thm:ex}]
By Proposition~\ref{prop:ex-energy}, $g_\eps=2(J_\eps-\mathcal E_\eps)/\eps$ converges to $\Upsilon_m$ in $C^1$ on compact subsets of $\mathcal X$. In case~\textup{(i)}, take a ball $B$ about $x^*$ with $\overline B\subset\mathcal X$ containing no other critical point and with nonzero degree. Put $\delta=\min_{\partial B}|\nabla\Upsilon_m|>0$. For small $\eps$ and $0\le t\le1$,
\[
 \big|(1-t)\nabla\Upsilon_m+t\nabla g_\eps\big|
 \ge \delta-\|\nabla g_\eps-\nabla\Upsilon_m\|_{C^0(\partial B)}
 \ge\delta/2 \qquad\text{on }\partial B .
\]
Homotopy invariance gives $\deg(\nabla g_\eps,B,0)=\deg(\nabla\Upsilon_m,B,0)\ne0$. Thus $g_\eps$ has a critical point $x_\eps$ in $B$. Every accumulation point in $\overline B$ is a critical point of $\Upsilon_m$ by uniform convergence of the gradients, so $x_\eps\to x^*$.

In case~\textup{(ii)}, fix a compact neighbourhood $K\subset\mathcal O$ of $\mathcal S$. By uniform convergence on $\overline{\mathcal O}$ and stability, $g_\eps$ has a critical point in the interior of $K$ for small $\eps$. Among its critical points in $K$, choose $x_\eps$ nearest to $\mathcal S$. Stability in every smaller neighbourhood gives $\operatorname{dist}(x_\eps,\mathcal S)\to0$, and the subsequence assertion follows by compactness.

In either case Lemma~\ref{lem:ex-C1} gives $\beta=0$, so $-\Lap u=u_+^r$. Since $\int_\Omega\chi_i u_+^q\to S_U>0$, the function $f=\min\{u_+^r,1\}$ is nonzero. Put $v=i^*f$. Since $-\Lap(v-u)=f-u_+^r\le0$, testing with $(v-u)^+$ gives
\[
 \|(v-u)^+\|^2=\int_\Omega(f-u_+^r)(v-u)^+\le0 .
\]
Consequently $u\ge v>0$ by positivity of the Green function. Estimate \eqref{ex:aux-eq} proves \eqref{eq:construction}.
\end{proof}

\begin{remark}
For $m=1$, set $s=\log\lambda-\frac{1}{Q-2}\log(C_0/\tau(\xi))$. Up to an additive constant, $\Upsilon_1$ is the sum of $\frac{c_2}{Q-2}\log\tau(\xi)$ and a function of $s$ with a strict nondegenerate minimum at zero. The local degree of $\nabla\Upsilon_1$ thus equals that of $\nabla\tau$ at the centre. Theorem~\ref{thm:ex}\textup{(i)} applies at every isolated zero of $\nabla\tau$ of nonzero local degree.
\end{remark}

\section{Geometric applications}\label{sec:examples}

\subsection{Domains joined by thin horizontal tubes}

\begin{proposition}\label{prop:dumbbell}
Let $D_1,\dots,D_m\subset\Hn$ be bounded domains with pairwise disjoint closures and $\Omega_0=\bigcup_iD_i$. Assume that for every $i$ the Robin function $\tau_{D_i}$ of $D_i$ has a critical point $\xi_i^*$ such that $\mathbf H_i=\big(\mathbf W_{ab}\tau_{D_i}(\xi_i^*)\big)_{a,b\in\cI}$ is nonsingular. Let $\Sigma$ be a finite union of horizontal segments $\{\sigma\circ(sv,0):0\le s\le\ell\}$, $\sigma\in\Hn$, $v\in\mathbb R^{2n}$, $|v|=1$, and let $\Omega_\varpi$, $0<\varpi<1$, be bounded domains with
\[
\Omega_0\subset\Omega_\varpi\subset\Omega_0\cup\{\xi:\operatorname{dist}(\xi,\Sigma)<\varpi\},\qquad\operatorname{dist}(\xi,\Sigma)=\inf_{\eta\in\Sigma}|\eta^{-1}\circ\xi| .
\]
Put $\lambda_i^*=(C_0/\tau_{D_i}(\xi_i^*))^{1/(Q-2)}$. There is $\varpi_0>0$ such that for $0<\varpi<\varpi_0$ the reduced energy $\Upsilon_m$ of $\Omega_\varpi$ has a nondegenerate critical point $x_\varpi$, with $x_\varpi\to(\lambda^*,\xi^*)$ as $\varpi\to0$, and
\[
\operatorname{ind}_{\Upsilon_m}(x_\varpi)=\sum_{i=1}^m\operatorname{ind}(\mathbf H_i).
\]
Consequently, for every sufficiently small fixed $\varpi$, Theorems~\ref{thm:ex}\textup{(i)} and~\ref{thm:index} give nondegenerate $m$-bubble solutions in $\Omega_\varpi$ with $\ind(u_\eps)=m+\sum_i\ind(\mathbf H_i)$ for all sufficiently small $\eps$. If each $(\mathbf H_i)_{hh}$ is nonsingular, then \eqref{eq:N} holds at $x_\varpi$.
\end{proposition}

\begin{lemma}\label{lem:ex-green}
In the setting of Proposition~\ref{prop:dumbbell}, let $G_\varpi$, $H_\varpi$ be the Green function of $\Omega_\varpi$ and its regular part, and define on $\Omega_0\times\Omega_0$
\begin{gather*}
G_0=G_{D_i}\ \text{on }D_i\times D_i,\qquad G_0=0\ \text{on }D_i\times D_j\ (i\ne j),\\
H_0(\xi,\eta)=\Gamma(\eta^{-1}\circ\xi)-G_0(\xi,\eta).
\end{gather*}
For every compact $K\subset\Omega_0$ there is $C_K$ such that $0\le G_\varpi-G_0\le C_K\varpi^{Q-3}$ on $K\times K$ off the diagonal, and $H_\varpi\to H_0$ in $C^k(K\times K)$ for every $k$.
\end{lemma}

\begin{proof}

Let $d_K=\operatorname{dist}(K,\Hn\setminus\Omega_0)>0$ and $E_\varpi=\overline{\Omega_\varpi\setminus\Omega_0}$. The gauge distance between two points of a unit-speed horizontal segment equals the distance between their parameters. By the triangle inequality \cite{Cy}, a $\varpi$-net on the segments thus yields a cover of $E_\varpi$ by balls $B(z_k,3\varpi)$ with $N\le C(\varpi^{-1}+1)$. Retain only centres within $2\varpi$ of $\Hn\setminus\Omega_0$. The balls still cover $E_\varpi$, and $\operatorname{dist}(z_k,K)\ge d_K-2\varpi$. Set
\[
\psi_\varpi=\min\Big\{2,\sum_{k=1}^N(3\varpi)^{Q-2}|z_k^{-1}\circ\cdot|^{2-Q}\Big\}.
\]
Write $P$ for the sum in this definition. Away from the poles, $P$ is harmonic. For a smooth concave approximation $\Phi$ of $t\mapsto\min\{2,t\}$ that is constant for $t\ge3$, we have
\[
 -\Lap\Phi(P)=-\Phi''(P)|\nH P|^2\ge0 .
\]
The composition is constant near each pole. Passing to the limit gives the weak supersolution inequality for $\psi_\varpi$. On $O_\varpi=\bigcup_k B(z_k,3\varpi)$ at least one summand is at least one. On $K$ the distance to each pole is at least $d_K/2$ for small $\varpi$, so
\[
 \psi_\varpi\ge1\quad\text{on }O_\varpi,\qquad
 \sup_K\psi_\varpi\le N(6\varpi/d_K)^{Q-2}\le C_K\varpi^{Q-3}.
\]

Fix $\eta\in K$ and $\chi\in C_c^\infty(B(\eta,d_K/4))$ equal to one near $\eta$. By \eqref{eq:green-cut},
\[
 A=G_\varpi(\cdot,\eta)-\chi\Gamma_\eta\in S^1_0(\Omega_\varpi),
 \qquad B=G_0(\cdot,\eta)-\chi\Gamma_\eta\in S^1_0(\Omega_0).
\]
On $O_\varpi\cap\Omega_\varpi$ one has $\chi=0$ and $A\le\Gamma_\eta\le M_K=\gamma_Q(d_K/2)^{2-Q}$. Thus $(A-M_K\psi_\varpi)^+$ belongs to $S^1_0(\Omega_\varpi)$ by the truncation property in Section~\ref{sec:green} and vanishes on this neighbourhood of $E_\varpi$. Multiplying its smooth approximants by a cutoff vanishing near $E_\varpi$ and equal to one outside $O_\varpi$ gives
\[
 (A-M_K\psi_\varpi)^+\in S^1_0(\Omega_0).
\]
Also $(-A)^+\in S^1_0(\Omega_0)$ since $A\ge0$ off $\operatorname{supp}\chi$.

In $\Omega_0$ the difference $A-B$ is harmonic, including at $\eta$. The subharmonic functions $B-A$ and $A-B-M_K\psi_\varpi$ are bounded above by $B+(-A)^+$ and $(A-M_K\psi_\varpi)^+-B$, respectively. Both upper bounds belong to $S^1_0(\Omega_0)$. For either subharmonic function $w$, the truncation property gives $w^+\in S^1_0(\Omega_0)$. Testing with $w^+$ yields $\int_{\Omega_0}|\nH w^+|^2\le0$, hence $w\le0$. We conclude that
\[
 0\le G_\varpi-G_0\le M_K\psi_\varpi\le C_K\varpi^{Q-3}
 \quad\text{on }K\times K\text{ off the diagonal}.
\]
Apply this estimate on a slightly larger compact subset of $\Omega_0$. Since $H_\varpi-H_0$ is harmonic in each variable across the diagonal, Lemma~\ref{lem:interior}(b) applied successively in the two variables yields
$\|H_\varpi-H_0\|_{C^k(K\times K)}\le C_{k,K}\varpi^{Q-3}$.
\end{proof}

\begin{proof}[Proof of Proposition~\ref{prop:dumbbell}]
By Lemma~\ref{lem:ex-green}, $\Upsilon_m^{\Omega_\varpi}$ converges in $C^2$ near $x^*=(\lambda^*,\xi^*)$ to
\[
\Upsilon_m^0(\lambda,\xi)=\sum_{i=1}^m\Upsilon_1^{D_i}(\lambda_i,\xi_i),\qquad\Upsilon_1^{D_i}(\lambda,\eta)=c_1\tau_{D_i}(\eta)\lambda^{Q-2}-c_2\log\lambda .
\]
The one-bubble equations in Corollary~\ref{cor:m1} give $\nabla\Upsilon_m^0(x^*)=0$. In the frame $\partial_{\lambda_i}, W_a^{(\xi_i)}$ the Hessian at $x^*$ is the direct sum over $i$ of
\[
 \diag\big((Q-2)c_2(\lambda_i^*)^{-2},
             c_1(\lambda_i^*)^{Q-2}\mathbf H_i\big).
\]
Hence the critical point is nondegenerate with index $\sum_i\ind(\mathbf H_i)$. To see why it persists, use ordinary coordinates and set
\[
 A_*=D^2\Upsilon_m^0(x^*),\qquad
 T_\varpi(x)=x-A_*^{-1}\nabla\Upsilon_m^{\Omega_\varpi}(x).
\]
Since $DT_0(x^*)=0$, we may first choose a small closed ball about $x^*$ and then take $\varpi$ small so that $\sup\|DT_\varpi\|\le1/2$ on the ball. By the derivative bounds in the proof of Lemma~\ref{lem:ex-green}, $|T_\varpi(x^*)-x^*|\le C\varpi^{Q-3}$. Once this is less than half the radius, $T_\varpi$ maps the ball into itself and its fixed point satisfies
\[
 |x_\varpi-x^*|\le 2|T_\varpi(x^*)-x^*|\le C\varpi^{Q-3}.
\]
The Hessian at $x_\varpi$ converges to $A_*$, whose eigenvalues are bounded away from zero. The index is therefore unchanged. Theorems~\ref{thm:ex}\textup{(i)} and~\ref{thm:index} give the asserted solutions.

At $x^*$, all derivatives of $G_0$ between distinct components vanish and $\nabla\tau_{D_i}(\xi_i^*)=0$. Thus $\cP^0=0$ and $\cA^0=-\tfrac12\bigoplus_i\mathbf H_i$ after grouping variables by centre. Since $\mathcal M_1^0>0$, Lemma~\ref{lem:ex-green} gives $\cA(x_\varpi)\to\cA^0$. Invertibility of all $(\mathbf H_i)_{hh}$ implies \eqref{eq:N} for small $\varpi$.
\end{proof}

\subsection{Mixed derivatives of the regular part and the Robin function of a ball}

\begin{lemma}\label{lem:ex-mixed}
Let $D\subset\Hn$ be a bounded domain with Green function $G_D$ and regular part $H_D$, and let $\xi\in D$. The matrix
\[
\mathfrak M_D(\xi)=\big(W^{(1)}_aW^{(2)}_bH_D(\xi,\xi)\big)_{a,b\in\cI}
\]
is symmetric and positive definite.
\end{lemma}

\begin{proof}
Symmetry follows from that of $H_D$. By left invariance take $\xi=0$. For $v\in\R^{2n+1}\setminus\{0\}$ let $\Gamma_v=\sum_bv_b\tW_b\Gamma$ and $h_v=\sum_bv_bW^{(2)}_bH_D(\cdot,0)$. Fix $\chi\in C^\infty_c(D)$ equal to one near zero. Differentiating \eqref{eq:green-cut} in the pole and using \eqref{eq:frames}, we obtain
\[
h_v=-(1-\chi)\Gamma_v+z_v,\qquad z_v\in S^1_0(D),\qquad -\Lap z_v=k:=-\Lap\big((1-\chi)\Gamma_v\big)\in C^\infty_c(D).
\]
Put $g=(1-\chi)\Gamma_v$ and take a smooth $D'\Subset D$ containing $\operatorname{supp}\chi$. If $h$ is harmonic in $D$, then $g=\Gamma_v$ near $\partial D'$ and $g$ vanishes near the pole. Green's identity and \eqref{eq:res1} give
\[
 -\int_D hk=\cB_{D'}(g,h)
 =\cB_{D'}(\Gamma_v,h)=\sum_a v_a W_a h(0).
\]
Here the last flux can be evaluated on any sufficiently small ball about zero.

Extend $z_v$ by zero. Since $g=O(|\zeta|^{1-Q})$ and $\nH g=O(|\zeta|^{-Q})$ at infinity, $g\in D^{1,2}(\Hn)$. Subtracting the weak equations for $g$ and $z_v$ gives
\[
 \int_{\Hn}\nH(g-z_v)\cdot\nH w=0\qquad (w\in S^1_0(D)).
\]
Take $h=h_v=z_v-g$ in the flux identity. Since $k$ is supported in $D$, we may test the whole-space equation for $g$ with $g-z_v$. Using the preceding orthogonality with $w=z_v$, we obtain
\[
 v^T\mathfrak M_D(0)v=\int_D(g-z_v)k
 =\int_{\Hn}\nH g\cdot\nH(g-z_v)
 =\|g-z_v\|^2_{D^{1,2}(\Hn)}.
\]
If this norm were zero, we would have $\Gamma_v=0$ outside $\overline D$. Evaluating $\sum_b v_b\tW_b\Gamma$ at $(z,0)$ for large $|z|$ forces all horizontal components of $v$ to vanish. Evaluation at $(0,t)$ for large $|t|$ then gives $v_{2n+1}=0$, a contradiction.
\end{proof}

\begin{proof}[Proof of Corollary~\ref{cor:koranyi}]
By left invariance consider $D=B(0,R)$. Since $\Gamma=\gamma_QR^{2-Q}$ on $\partial D$, the function $\gamma_QR^{2-Q}-(1-\chi)\Gamma$ is Lipschitz and vanishes on $\partial D$, hence belongs to $S^1_0(D)$. Uniqueness in \eqref{eq:green-cut} gives $H_D(\cdot,0)=\gamma_QR^{2-Q}$. By \eqref{eq:tauder}, $\nabla\tau_D(0)=0$ and
\[
\mathbf H=\big(\mathbf W_{ab}\tau_D(0)\big)_{a,b\in\cI}=2\,\mathfrak M_D(0),
\]
which is positive definite by Lemma~\ref{lem:ex-mixed}. The balls in Corollary~\ref{cor:koranyi} have disjoint closures since $|p_i^{-1}\circ p_j|=|s_i-s_j|>2R$ for $i\ne j$. Proposition~\ref{prop:dumbbell} gives the conclusion with $\tau_{D_i}(p_i)=\gamma_QR^{2-Q}$.
\end{proof}

\begin{remark}
Suppose there are open sets $U_i\Subset D_i$ such that $\min_{\overline{U_i}}\tau_{D_i}<\min_{\partial U_i}\tau_{D_i}$. Since
\[
 \min_{\lambda>0}\Upsilon^{D_i}_1(\lambda,\eta)
 =\frac{c_2}{Q-2}\big(1-\log C_0+\log\tau_{D_i}(\eta)\big),
\]
the minimum of $\Upsilon^0_m$ on $\overline{\mathcal O}$ is strictly below its boundary minimum for $\mathcal O=(a,b)^m\times\prod_i U_i$ and suitable $0<a<b$. This inequality persists for $\Upsilon_m^{\Omega_\varpi}$ by Lemma~\ref{lem:ex-green}. Theorem~\ref{thm:ex}\textup{(ii)} gives solutions with parameters approaching the set of minimizers. Along each subsequence with limit $x^*$, Theorem~\ref{thm:index} and Lemma~\ref{lem:hess} give
\[
 m\le\ind(u_\eps)\le\ind_0(u_\eps)
 \le m+\dim\ker D^2\Upsilon_m^{\Omega_\varpi}(x^*).
\]
\end{remark}

\subsection{A nonzero horizontal--vertical coupling}

For the balls in Corollary~\ref{cor:koranyi}, symmetry gives $\mathcal A_{2,hv}=0$ in the limit $\varpi\to0$. We study the change in this block when a small ball is removed from each component. For $q\in D$ and small $s>0$ put $D_{q,s}=D\setminus\overline{B(q,s)}$ and $c_s=s^{Q-2}/\gamma_Q$, so that $c_s\Gamma_q=1$ on $\partial B(q,s)$.

\begin{lemma}\label{lem:ex-hole}
Let $D\subset\Hn$ be a bounded domain, $q\in D$, and $K\subset D\setminus\{q\}$ compact. There are $C_K,s_K>0$ such that for $0<s<s_K$, $\xi,\eta\in K$, $\xi\ne\eta$,
\[
\big|G_{D_{q,s}}(\xi,\eta)-G_D(\xi,\eta)+c_sG_D(\xi,q)G_D(q,\eta)\big|\le C_Ks^{Q-1},
\]
and $\|H_{D_{q,s}}-H_D-c_sG_D(\cdot,q)G_D(q,\cdot)\|_{C^k(K\times K)}\le C_{k,K}s^{Q-1}$ for every $k$.
\end{lemma}

\begin{proof}
Fix $K\subset\operatorname{int}K'\subset K'\Subset D\setminus\{q\}$ and $D_s=D_{q,s}$. For $\eta\in K'$ let $\chi_\eta$ be a smooth cutoff equal to one near $\eta$ with support in a ball of fixed small radius about $\eta$ disjoint from the hole and compactly contained in $D$. By \eqref{eq:green-cut},
\[
 A_s=G_{D_s}(\cdot,\eta)-\chi_\eta\Gamma_\eta\in S^1_0(D_s),
 \qquad A=G_D(\cdot,\eta)-\chi_\eta\Gamma_\eta\in S^1_0(D).
\]
Set
\[
F=G_D(\cdot,\eta)-c_sG_D(q,\eta)G_D(\cdot,q),\qquad d=G_{D_s}(\cdot,\eta)-F,\qquad P=Mc_ss\,G_D(\cdot,q),
\]
with $M$ fixed below. The functions $d\pm P$ are harmonic in $D_s$ and lie in $S^1(D_s)$.

For $\xi\in\partial B(q,s)$ the identity $c_s\Gamma_q(\xi)=1$ gives
\[
 \begin{aligned}
 F(\xi)&=G_D(\xi,\eta)-G_D(q,\eta)
       +c_sG_D(q,\eta)H_D(\xi,q),\\
 P(\xi)&=Ms\big(1-c_sH_D(\xi,q)\big).
 \end{aligned}
\]
Writing $\xi=q\circ\delta_s\zeta$ with $|\zeta|=1$ shows that the Euclidean displacement from $q$ is $O(s)$. The poles $\eta\in K'$ stay away from $q$, so the first difference in $F$ is $O(s)$ uniformly in $\eta$. Since $c_s=O(s^{Q-2})$, we have $|F|\le Cs$ and $P\ge Ms/2$ on the sphere for small $s$. Taking $M>2C$ gives $|F|<P$ in a neighbourhood of the inner boundary. Write
\[
 B_\pm=\pm d-P\mp A_s
       =\mp A+\big(\pm c_sG_D(q,\eta)-Mc_ss\big)G_D(\cdot,q).
\]
Near the hole $B_\pm=\mp F-P<0$. Choose $0\le\zeta\le1$ vanishing near the closed hole and equal to one outside this neighbourhood. Then
\[
 B_\pm^+=(\zeta B_\pm)^+,\qquad
 \zeta A,\ \zeta G_D(\cdot,q)\in S^1_0(D_s).
\]
Indeed, multiplication by $\zeta$ sends smooth compactly supported approximants in $D$ to admissible approximants in $D_s$. For the Green function first subtract the singular term in \eqref{eq:green-cut}, choosing its cutoff inside the region where $\zeta=0$. This proves $B_\pm^+\in S^1_0(D_s)$. Since $\pm d-P\le\pm A_s+B_\pm^+$, the weak maximum principle gives $|d|\le P\le C_{K'}s^{Q-1}$ on $K'$. The difference of regular parts in the statement equals $-d$ and is harmonic in each variable across the diagonal. Lemma~\ref{lem:interior}(b) gives the $C^k$ bound on $K\times K$.
\end{proof}

Let $B=B(0,1)$, $\alpha=\partial_{x_1}^2\tau_B(0)$ and $\beta=T^2\tau_B(0)$. By $U(n)$-invariance and the proof of Corollary~\ref{cor:koranyi}, the Hessian at zero is $\mathbf H_0=\diag(\alpha I_{2n},\beta)$ with $\alpha,\beta>0$. For $0<r<\frac12$ put $q_r=(re_1,0,0)$, $\phi_r=G_B(\cdot,q_r)^2$ and
\[
N_r=\partial_{y_1}\partial_t\phi_r(0)+\frac{2\beta}{\alpha}\partial_{x_1}\phi_r(0).
\]

\begin{proposition}\label{prop:ex-perforated}
$N_r=-4n\gamma_Q^2r^{-4n-3}\big(1+O(r^2)\big)$ as $r\to0$. Fix $r_0>0$ with $N_r\ne0$ for $0<r\le r_0$. For $0<r\le r_0$ there is $s_0>0$ such that for $0<s<s_0$ the Robin function of $B_{r,s}=B_{q_r,s}$ has a nondegenerate critical point $\xi_s=(x_se_1,0,0)$ with $\xi_s\to0$ as $s\to0$, its Hessian $\mathbf H_s$ is positive definite, and
\[
\mathbf h_s=\big(\mathbf W_{a,2n+1}\tau_{B_{r,s}}(\xi_s)\big)_{a\in\cI_h}=h_s\,e_{n+1},\qquad h_s=c_s\big(N_r+O(s)\big)\ne0 .
\]
Consequently, for $m=1$ and $\Omega=B_{r,s}$, Theorem~\ref{thm:index} gives a family with $\xi^0=\xi_s$ and $\ind(u_\eps)=1$, and
\[
\fS-\mathcal A_{2,vv}=\tfrac12\lambda^{Q+2}\,\mathbf h_s^T(\mathbf H_s)_{hh}^{-1}\mathbf h_s=\tfrac12\lambda^{Q+2}\big(\alpha^{-1}+o(1)\big)h_s^2>0 ,
\]
so that the vertical eigenvalue \eqref{eq:m1v} differs from $1+\frac{b_v}2\lambda^{Q+2}T^2\tau(\xi^0)\eps^{\frac{Q+2}{Q-2}}$ at leading order.
\end{proposition}

\begin{proof}
The invariance of $\tau_B$ under $U(n)$ and $\iota$ implies that it depends only on $|z|$ and $|t|$. In particular $\partial_{y_1}\partial_t\tau_B(xe_1,0,0)=0$ for all $|x|<1$.

Fix $r$ and set $K=\overline{B(0,r/4)}$. On the diagonal, Lemma~\ref{lem:ex-hole} gives $\tau_s:=\tau_{B_{r,s}}=\tau_B+c_s\phi_r+O_{C^4(K)}(s^{Q-1})$. The contraction argument in the proof of Proposition~\ref{prop:dumbbell} gives a unique critical point $\xi_s$ near zero and $\mathbf H_s\to\mathbf H_0$. In ordinary coordinates the critical point equation becomes
\[
 0=\mathbf H_0\xi_s+c_s\nabla\phi_r(0)
   +O\big(|\xi_s|^2+c_s|\xi_s|+s^{Q-1}\big).
\]
Since $\xi_s\to0$, the terms containing $|\xi_s|$ in the remainder can be absorbed after multiplication by $\mathbf H_0^{-1}$. This first gives $|\xi_s|=O(c_s)$ and then
\[
\xi_s=-c_s\mathbf H_0^{-1}\nabla\phi_r(0)+O(c_s^2+s^{Q-1}).
\]
The stabilizer of $e_1$ in $U(n)$ and the reflection $\iota$ preserve $B_{r,s}$, so they fix $\xi_s$ by uniqueness. Thus $\xi_s=(x_se_1,0,0)$ with $x_s=-c_s\partial_{x_1}\phi_r(0)/\alpha+O(c_ss)$. At this point $\iota$ fixes each $X_j$ and reverses $T$, so the $X_j,T$ entries vanish. For $j\ge2$, the unitary reflection $z_j\mapsto-z_j$ reverses $Y_j$ and fixes $T$. Only the $Y_1,T$ entry $h_s$ can remain.

At $\xi_s$, $Y_1T=\partial_{y_1}\partial_t-2x_s\partial_t^2$. Since $\partial_t^2\tau_B(\xi_s)=\beta+O(|x_s|)$ and $c_s^2=O(c_ss)$, we obtain
\[
h_s=c_s\partial_{y_1}\partial_t\phi_r(0)-2\beta x_s+O(c_ss)=c_s\big(N_r+O(s)\big).
\]

To compute $N_r$, write $G_B(\cdot,q_r)=\Gamma_{q_r}-H_B(\cdot,q_r)$. The regular part is bounded in $C^2(K)$ uniformly for $r\le1/4$. Differentiation of
\[
 \Gamma_{q_r}^2=\gamma_Q^2\big((|x-re_1|^2+|y|^2)^2+(t+2ry_1)^2\big)^{-n}
\]
gives
\[
\partial_{x_1}\big(\Gamma_{q_r}^2\big)(0)=4n\gamma_Q^2r^{-4n-1},\qquad\partial_{y_1}\partial_t\big(\Gamma_{q_r}^2\big)(0)=-4n\gamma_Q^2r^{-4n-3},
\]
whereas the terms involving $H_B$ contribute $O(r^{-2n-3})$ to $N_r$ by homogeneity of $\Gamma$. This gives the stated expansion since $n\ge1$. The assertions about the solution and the vertical eigenvalue now follow from Theorem~\ref{thm:ex}\textup{(i)}, Corollary~\ref{cor:m1} and $(\mathbf H_s)_{hh}\to\alpha I_{2n}$.
\end{proof}

\begin{corollary}\label{cor:ex-perforated}
Let $0<r\le r_0$ and $0<s<s_0$ be as in Proposition~\ref{prop:ex-perforated}, $v\in\R^{2n}$ a unit vector orthogonal to $e_1$, $\ell_1<\dots<\ell_m$ with $\ell_{i+1}-\ell_i>2$, $p_i=(\ell_iv,0)$, $D_i=p_i\circ B_{r,s}$, $\Sigma=\{(\ell v,0):\ell_1\le\ell\le\ell_m\}$, and $\Omega_\varpi=\bigcup_iD_i\cup\{\xi:\operatorname{dist}(\xi,\Sigma)<\varpi\}$. For $\varpi$ small, Theorem~\ref{thm:index} applies in $\Omega_\varpi$ and gives nondegenerate $m$-bubble solutions with $\ind(u_\eps)=m$, and $\fS-\mathcal A_{2,vv}$ is positive definite at the limit configuration.
\end{corollary}

\begin{proof}
Left translation gives the critical point $p_i\circ\xi_s$ of $\tau_{D_i}$ with Hessian $\mathbf H_s>0$. Since $v\perp e_1$, the distance from each hole centre to $\Sigma$ is at least $r>s$. Proposition~\ref{prop:dumbbell} gives the solutions of index $m$. As $\varpi\to0$, $\cA$ converges, in the order of the centres, to $\cA^0=-\tfrac12\bigoplus_{i=1}^m\mathbf H_s$. Hence $\cA^0_{hh}<0$ and
\[
\cA^0/\cA^0_{hh}-\cA^0_{vv}=-\cA^0_{vh}(\cA^0_{hh})^{-1}\cA^0_{hv}=\tfrac12\,\mathbf h_s^T(\mathbf H_s)_{hh}^{-1}\mathbf h_s\,I_m>0 .
\]
By continuity $\cA/\cA_{hh}-\cA_{vv}>0$ for $\varpi$ small, and $\fS-\mathcal A_{2,vv}=\bw_v(\cA/\cA_{hh}-\cA_{vv})\bw_v$.
\end{proof}

\begin{remark}
For fixed $r$ the correction $\fS-\mathcal A_{2,vv}$ in a single perforated ball is of order $c_s^2$ as $s\to0$. In both examples $-\Atwo>0$, so the vertical shift retains its sign.
\end{remark}

\subsection{A nondegenerate saddle with a singular horizontal block}\label{sec:singular-example}

At a critical point the scale block $2c_1\mathcal M_1$ is positive definite. Solve the scale equations locally for $\lambda=\lambda(\xi)$ and set $\widehat\Upsilon_m(\xi)=\Upsilon_m(\lambda(\xi),\xi)$. By Lemma~\ref{lem:hess},
\[
 D_H^2\widehat\Upsilon_m=-2c_1 L_h\mathcal A_{2,hh}L_h,\qquad
 L_h=\diag(\lambda_i^{-1}I_{2n})_{i=1}^m ,
\]
where $D_H^2$ denotes the restriction of the Hessian to the horizontal directions at the centres. At a nondegenerate local minimum $-\Atwo>0$, so \eqref{eq:N} holds. If $\mathcal A_{2,hv}=0$, invertibility of $\Atwo$ also implies \eqref{eq:N}. At a saddle the mixed derivatives may couple a horizontal null direction to a vertical direction.

\begin{proposition}\label{prop:singular-example}
For every $n\ge1$ and $m\ge1$ there is a bounded connected domain $\Omega\subset\Hn$ for which $\Upsilon_m$ has a nondegenerate critical point $x^*$ of Morse index one with
\[
 \dim\ker\mathcal A_{2,hh}(x^*)=1 .
\]
For every sufficiently small $\eps$ there is a nondegenerate positive $m$-bubble solution concentrating at this configuration with $\ind(u_\eps)=m+1$.
\end{proposition}

\begin{proof}
\emph{Rescaling the perforated ball.}
For $m=1$, the proof of Corollary~\ref{cor:m1} gives $\Atwo=-\tfrac12\bw\mathbf H(\tau)\bw$, where $\mathbf H$ denotes the Hessian in the frame $(X_1,\ldots,X_n,Y_1,\ldots,Y_n,T)$ at a critical point. Thus it suffices to construct a critical point of $\tau$ of index one with $\dim\ker\mathbf H_{hh}(\tau)=1$.

In the unit ball $B$ let the centre $q_r=\delta_r e$ and the radius $s$ of the hole vary together. For $e=(e_1,0,0)$ set
\[
 I=[1/3,2/3],\qquad
 k(a)=\frac{\alpha a(1+a)^{4n+1}}{4n},\qquad
 s=s(r,a)=\left(\frac{k(a)}{\gamma_Q}\right)^{1/(2n)}r^{2+1/n}
 \quad (a\in I),
\]
where $\alpha=\partial_{x_1}^2\tau_B(0)>0$ as above. For small $r$ put $D_{r,a}=B\setminus\overline{B(q_r,s)}$. With $Z=(x,y,t)$ and $z=x+iy$, define
\[
 F_{r,a}(Z)=\frac{\tau_{D_{r,a}}(\delta_r Z)-\tau_B(0)}{r^2},
 \qquad
 f(Z)=(|x-e_1|^2+|y|^2)^2+(t+2y_1)^2 .
\]
Uniformly for $a\in I$ we have
\begin{equation}\label{eq:singular-profile}
 F_{r,a}\longrightarrow F_a=\frac{\alpha}{2}|z|^2+k(a)f^{-n}
 \quad\text{in } C^2_{\loc}(\Hn\setminus\{e\})\quad\text{as }r\to0 .
\end{equation}

Let $R=1/r$, $\rho=s/r$ and $B_R=B(0,R)$. The dilated domain is $B_R\setminus\overline{B(e,\rho)}$. By homogeneity, the kernels of $B_R$ satisfy
\[
 H_R(Z,W)=r^{2n}H_B(\delta_r Z,\delta_r W),\qquad
 G_R(Z,e)=\gamma_Q f(Z)^{-n/2}-H_R(Z,e).
\]
In particular $H_R\to0$ in $C^k$ on fixed compact sets for every $k$. For $K\Subset\Hn\setminus\{e\}$ the Green function of the dilated domain satisfies
\begin{equation}\label{eq:singular-hole}
 G_{R,\rho}(Z,W)=G_R(Z,W)
 -\frac{\rho^{2n}}{\gamma_Q}G_R(Z,e)G_R(e,W)
 +O_{C^2(K\times K)}(\rho^{2n+1}),
\end{equation}
where the difference extends across the diagonal. For $W$ in a slightly larger compact set away from $e$, the preceding formulas bound $H_R(\cdot,e)$ and $G_R(\cdot,W)$ in $C^1$ near $e$ independently of $R$. Hence the comparison with $C\rho^{2n+1}G_R(\cdot,e)$ in Lemma~\ref{lem:ex-hole} and the interior estimates in both variables give \eqref{eq:singular-hole} uniformly in $R$.

Taking the regular parts on the diagonal and scaling back, we obtain
\[
 F_{r,a}(Z)=\frac{\tau_B(\delta_r Z)-\tau_B(0)}{r^2}
 +\frac{\rho^{2n}}{\gamma_Qr^{2n+2}}G_R(Z,e)^2
 +O_{C^2(K)}\left(\frac{\rho^{2n+1}}{r^{2n+2}}\right).
\]
Taylor's formula gives the limit $\alpha|z|^2/2$ for the first term. Since $\rho^{2n}=k(a)r^{2n+2}/\gamma_Q$, the second tends to $k(a)f^{-n}$ and the remainder is $O_{C^2(K)}(\rho)$. This proves \eqref{eq:singular-profile}.

\emph{The limiting saddle.}
Put $Z_a=(-ae_1,0,0)$ and $d=1+a$. The restriction of $F_a$ to the first coordinate axis is
\[
 F_a(ue_1,0,0)=\tfrac{\alpha}{2}u^2+k(a)(1-u)^{-4n}\qquad (u<1).
\]
Its derivative at $u=-a$ is $-\alpha a+4nk(a)d^{-4n-1}=0$. All other first derivatives vanish there. At $Z_a$ we have $Y_1=\partial_{y_1}+2a\partial_t$. In the frame $(X_1,(X_j,Y_j)_{j=2}^n,Y_1,T)$ the Hessian is block diagonal, with blocks
\begin{equation}\label{eq:singular-block}
 \alpha\left(1+\frac{(4n+1)a}{d}\right),\qquad
 \frac{\alpha}{d} I_{2n-2},\qquad
 \alpha\begin{pmatrix}
 (1-2a)/d&-a/d^2\\
 -a/d^2&-a/(2d^3)
 \end{pmatrix}.
\end{equation}
The middle block is absent for $n=1$. For the first entry, differentiating the restriction to the axis twice gives
\[
 \alpha+4n(4n+1)k(a)d^{-4n-2}
 =\alpha\left(1+\frac{(4n+1)a}{d}\right).
\]
For any coordinate $w=x_j,y_j$ with $j\ge2$, we have $f_w(Z_a)=0$ and $f_{ww}(Z_a)=4d^2$. Thus
\[
 (F_a)_{ww}(Z_a)=\alpha-4nk(a)d^{-4n-2}=\frac{\alpha}{d}.
\]
All mixed derivatives involving these transverse coordinates vanish since $f$ depends on them only through the sum of their squares. The mixed derivatives of $x_1$ with $y_1,t$ vanish because $f_{y_1}$ and $f_t$ vanish along the first coordinate axis.

Since $dF_a(Z_a)=0$, the last block can be computed on the affine plane given by $Y_1(Z_a)$ and $T$. On this plane
\[
 f\big(Z_a+uY_1(Z_a)+vT\big)=(d^2+u^2)^2+(2du+v)^2 .
\]
At $(u,v)=(0,0)$ the first derivatives vanish and $f_{uu}=12d^2$, $f_{uv}=4d$, $f_{vv}=2$. As $f(Z_a)=d^4$, the Hessian on this plane is
\[
 \begin{pmatrix}\alpha&0\\0&0\end{pmatrix}
 -nk(a)d^{-4n-4}\begin{pmatrix}12d^2&4d\\4d&2\end{pmatrix},
\]
which gives the last block in \eqref{eq:singular-block}. Its determinant is $-\alpha^2a/(2d^4)<0$ throughout $I$. The horizontal entry changes sign at $a=1/2$, where the block equals
\[
 \alpha\begin{pmatrix}0&-2/9\\-2/9&-2/27\end{pmatrix}.
\]

\emph{A zero of the horizontal determinant.}
For a fixed bounded domain $D$ let $G_b$ denote the Green function of $D\setminus\overline{B(q,b)}$. Choose $B(q,L)\Subset D$ disjoint from a compact set of poles. For $0<b<b'<L/2$ and any pole $\eta$ in this set, comparison in the annulus $b<\ell=|q^{-1}\circ\xi|<L$ gives
\[
 0\le G_b(\xi,\eta)\le C\big(1-(b/\ell)^{2n}\big).
\]
The right-hand side vanishes on the inner sphere and dominates $\Gamma_\eta$ near the outer sphere for large $C$. The positive part of the difference is an admissible test function by the zero Dirichlet condition near the inner sphere and a cutoff near the outer sphere. By domain monotonicity and comparison on $D\setminus\overline{B(q,b')}$,
\[
 0\le G_b-G_{b'}\le C\big(1-(b/b')^{2n}\big).
\]
For the upper bound, add a positive constant to the right-hand side to obtain a strict inequality near the inner sphere, apply the cutoff argument of Lemma~\ref{lem:ex-hole} and let the constant decrease to zero. Since the poles cancel, interior estimates give continuity of the regular parts in $C^2$ on smaller compact sets, including the diagonal.

Let $L_a=D^2F_a(Z_a)$ in ordinary coordinates. By \eqref{eq:singular-profile}, \eqref{eq:singular-block} and compactness of $I$, the maps $Z\mapsto Z-L_a^{-1}\nabla F_{r,a}(Z)$ are contractions of small closed Euclidean balls about $Z_a$ into themselves for small $r$. The radii and contraction constants can be chosen independently of $a$. Their fixed points $Z_{r,a}$ depend continuously on $a$ and satisfy $\sup_{a\in I}|Z_{r,a}-Z_a|\to0$.

At $\xi_{r,a}=\delta_r Z_{r,a}$ the Hessians satisfy
\[
 \mathbf H(F_{r,a})(Z_{r,a})=
 \operatorname{diag}(I_{2n},r)\,\mathbf H(\tau_{D_{r,a}})(\xi_{r,a})\,
 \operatorname{diag}(I_{2n},r).
\]
Thus the full Hessian is invertible with index one throughout the branch. The horizontal determinant has opposite signs at the endpoints of $I$, while $2n-1$ horizontal eigenvalues remain positive. Hence the horizontal kernel has dimension one at some $a_r\in I$. Since the limiting determinant vanishes only at $1/2$, $a_r\to1/2$. The scale is given by $\lambda^{Q-2}=C_0/\tau_{D_{r,a_r}}(\xi_{r,a_r})$.

\emph{Several bubbles.}
Fix $r$ small. For $m\ge2$ join $D_{r,a}$ to the unit balls centred at $(0,3(j-1)e_1,0)$, $2\le j\le m$, by the $\varpi$-neighbourhood of the horizontal segment from $0$ to the last centre. The horizontal projections of the segment and $q_r$ are at distance $r$. Thus for $\varpi<r/3$ the tube is disjoint from the hole for every $a\in I$, since $s=o(r)$ uniformly.

Write $x_0(a)$ for the critical configuration on the disjoint union, obtained from $\xi_{r,a}$, the other ball centres and their critical scales. This continuous branch has index one, since the scale directions are positive and only the first component contributes a negative direction. At $x_0(a)$ the horizontal block of $\Atwo$ is
\[
 B_0(a)=-\tfrac12\bigoplus_{i=1}^m\lambda_i^Q\mathbf H_{i,hh}.
\]
The last $m-1$ blocks are negative definite, and the first has $2n-1$ eigenvalues uniformly bounded above by a negative constant. Thus $\det B_0(1/3)\det B_0(2/3)<0$ by the sign change in the first component.

For fixed $r$ the centres stay a uniformly positive distance from the boundaries and the joining segment is fixed. Lemma~\ref{lem:ex-green} gives $C^2$ convergence of the reduced energies near the branch uniformly in $a$. For fixed $\varpi$ the outer domain is independent of $a$, so the preceding comparison in the radius gives continuous dependence on $a$. The contraction estimate in the proof of Proposition~\ref{prop:dumbbell} applies uniformly because the inverse Hessians along $x_0(a)$ are bounded on $I$. We obtain a continuous branch $x_\varpi(a)$ of nondegenerate critical points of index one. Writing $B_\varpi(a)$ for the corresponding horizontal block of $\Atwo$, we have
\[
 \sup_{a\in I}|x_\varpi(a)-x_0(a)|\longrightarrow0,\qquad
 \sup_{a\in I}\|B_\varpi(a)-B_0(a)\|\longrightarrow0 .
\]
The second limit follows from the Green function estimates and the uniform invertibility of $\mathcal M_1$ along the limiting branch. Hence the endpoint signs persist and $2nm-1$ eigenvalues stay strictly negative. By continuity $\det B_\varpi$ vanishes somewhere in $I$, and at any such point the kernel has dimension exactly one.

For every $m$ the critical point has local degree $-1$. Theorems~\ref{thm:ex}\textup{(i)} and~\ref{thm:index} give the nondegenerate solutions of index $m+1$.
\end{proof}

\begin{corollary}\label{cor:singular-nonchar}
For $m=1$ the domain in Proposition~\ref{prop:singular-example} can be chosen with a smooth boundary having no characteristic points.
\end{corollary}

\begin{proof}
For $b>0$ small put
\[
 \mathcal T_b=\{(z,t):  R=|z|>0,\quad P_b(R,t)=R^4+t^2+b/R^2<1\}.
\]
The function $P_b$ is strictly convex in $(R,t)$ and its minimum is less than one. On its unit level,
\[
 |\nH P_b|^2=(\partial_R P_b)^2+4R^2(\partial_tP_b)^2>0 .
\]
The boundary is connected since the level curve in the $(R,t)$-plane and the angular fibre $S^{2n-1}$ are connected. Fix $r$ as above. For small $b$ the domains
\[
 D_{b,a}'=\mathcal T_b\setminus\big(q_r\circ\delta_{s(r,a)}\overline{\mathcal T_b}\big)
\]
have two smooth noncharacteristic boundary components. Since $s<r/3$, the inner obstacle is compactly contained in $\mathcal T_b$ uniformly in $a$. Its exterior collar is connected, so removing the obstacle preserves path connectedness. For fixed small $r$, the points $\xi_{r,a}$ stay a positive distance from $z=0$ since $Z_{r,a}=(-ae_1,0,0)+o(1)$ uniformly in $a$.

To pass to the limit in the Green functions we verify two facts about the Dirichlet spaces. Weak limits must satisfy the limiting boundary condition, and each test function in the limiting space must admit strongly convergent approximants in the varying spaces. We identify all these spaces with subspaces of $S^1_0(B)$ by zero extension.

Let $b_j\downarrow0$ and $a_j\to a$ in $I$. Any weak limit $v$ of functions in $S^1_0(D_{b_j,a_j}')$ vanishes a.e.\ in $B(q_r,s(r,a))$, since compact subsets of the hole off the translated vertical axis eventually lie inside the obstacles. Let $\chi$ be a smooth cutoff supported in $B$ and equal to one near the closed hole. Write
\[
 D_\lambda(\xi)=q_r\circ\delta_\lambda(q_r^{-1}\circ\xi).
\]
For $\lambda>1$ close to one, $(\chi v)\circ D_{1/\lambda}$ is supported inside $B$ and vanishes in $B(q_r,\lambda s(r,a))$. Smoothing this function away from the hole and letting $\lambda\downarrow1$ gives approximants to $\chi v$ in the energy norm. The complementary part already vanishes near the hole. Thus $v\in S^1_0(D_{r,a})$.

Conversely, for $\varphi\in C_c^\infty(D_{r,a})$ choose a smooth radial cutoff $\chi_\eta$ increasing from zero to one on $\eta^2<|z|<\eta$, with derivative bounded by $C/(|z|\,|\log\eta|)$. Since it is independent of $t$, polar integration in $z$ gives
\[
 \int_B|\nH\chi_\eta|^2
 \le\frac{C}{|\log\eta|^2}\int_{\eta^2}^{\eta}R^{2n-3}\,dR
 \le\frac{C}{|\log\eta|}.
\]
The logarithmic cutoff handles the borderline case $n=1$. By the product rule, $\chi_\eta\varphi\to\varphi$ in energy as $\eta\downarrow0$. For fixed $\eta$ this product is admissible for all large $j$, since its support stays away from the vertical axis and the closed limiting hole.

For $b_j=b>0$ the same two approximation properties hold with limit domain $D_{b,a}'$. Compactly supported tests are eventually admissible. To identify weak limits, localize near the obstacle by a fixed cutoff supported inside $\mathcal T_b$ and equal to one near all the nearby obstacles. Write $v_j$ for this localized part and $\lambda_j=s(r,a_j)/s(r,a)$. The map $D_{\lambda_j}$ takes the limiting obstacle onto the $j$-th obstacle. Applying it to localized smooth approximants gives $v_j\circ D_{\lambda_j}\in S^1_0(D_{b,a}')$ for large $j$. The complementary part avoids all the obstacles. In the whole-space Dirichlet inner product,
\[
 \langle v_j\circ D_{\lambda_j},w\rangle
 =\lambda_j^{2-Q}\langle v_j,w\circ D_{1/\lambda_j}\rangle .
\]
For fixed $w\in D^{1,2}(\Hn)$, smooth approximation gives $w\circ D_{1/\lambda_j}\to w$ strongly in energy. Thus the composition preserves the weak limit of $v_j$.

Write $D_j$ and $D_*$ for the varying and limiting domains in either case. Fix a pole $\eta$ in a common interior neighbourhood of the branch and choose $\chi=1$ near $\eta$ with support in this neighbourhood. By \eqref{eq:green-cut},
\[
 w_j=G_{D_j}(\cdot,\eta)-\chi\Gamma_\eta\in S^1_0(D_j),
 \qquad -\Lap w_j=f_\eta:=-\Lap((1-\chi)\Gamma_\eta).
\]
The source is fixed and smooth with compact support. Testing with $w_j$ and using the Sobolev inequality bounds $\|w_j\|$ uniformly. Any weak limit $w$ belongs to $S^1_0(D_*)$ by the first approximation property. For any $\phi\in S^1_0(D_*)$, the second property and density give $\phi_j\in S^1_0(D_j)$ converging strongly to $\phi$ in energy. Hence
\[
 \langle w,\phi\rangle
 =\lim_j\langle w_j,\phi_j\rangle
 =\lim_j\int_B f_\eta\phi_j=\int_B f_\eta\phi .
\]
Uniqueness identifies $w=G_{D_*}(\cdot,\eta)-\chi\Gamma_\eta$. Moreover,
$\|w_j\|^2=\int_B f_\eta w_j\to\int_B f_\eta w=\|w\|^2$, so the convergence is strong in energy.

The bound $0\le H\le\Gamma$ off the diagonal and the maximum principle on small balls about the poles give local bounds for $H$. Interior estimates in both variables yield $C^2$ convergence on smaller compact sets. By compactness of $I$, $\tau_{D_{b,a}'}\to\tau_{D_{r,a}}$ in $C^2$ near the branch uniformly in $a$, with continuous dependence on $a$ for fixed $b$. The nondegenerate critical points and opposite endpoint signs persist for small $b$, giving a zero of the horizontal determinant as in Proposition~\ref{prop:singular-example}.
\end{proof}

\appendix

\section{Local regularity and a potential estimate}\label{app:decay}

Let $\Gamma^\beta(E)$, $\beta>0$, denote the Folland--Stein H\"older spaces on $E\subset\Hn$ \cite{Fo75}. We use $\|w\|_{\Gamma^\alpha}=\sup|w|+\sup_{\xi\ne\eta}\frac{|w(\xi)-w(\eta)|}{|\eta^{-1}\circ\xi|^\alpha}$ for $0<\alpha<1$, and $w\in\Gamma^{k+\alpha}$ if $W^Iw\in\Gamma^{\alpha}$ for $\deg I\le k$. Then $\Gamma^{2+\alpha}(E)\subset C^1(E)$ with $\|w\|_{C^1(E)}\le C_E\|w\|_{\Gamma^{2+\alpha}(E)}$ for bounded $E$.

We use the interior regularity theorems of Folland \cite{Fo75} with $l>Q/(1-\alpha)$ in part~(a) of Lemma~\ref{lem:interior}. See also \cite{RS}. The estimates on fixed concentric balls follow by the closed graph theorem.

\begin{lemma}\label{lem:interior}
Let $\xi\in\Hn$, $B_s=B(\xi,s)$, $0<\alpha<1$, and let $k\ge0$ be an integer.
\begin{enumerate}[(a)]
\item If $-\Lap w=f$ in $B_2$ with $w,f\in L^\infty(B_2)$, then $\|w\|_{\Gamma^{1+\alpha}(B_1)}\le C(\|w\|_{L^\infty(B_2)}+\|f\|_{L^\infty(B_2)})$.
\item If also $f\in\Gamma^{k+\alpha}(B_2)$, then $\|w\|_{\Gamma^{k+2+\alpha}(B_1)}\le C(\|w\|_{L^\infty(B_2)}+\|f\|_{\Gamma^{k+\alpha}(B_2)})$.
\end{enumerate}
The constants depend only on $Q,\alpha,k$ by left invariance.
\end{lemma}

By the chain rule, if $w$ is bounded in $\Gamma^{k+\alpha}(B_2)$ and $w\ge c>0$, then $w^\gamma$ is bounded in $\Gamma^{k+\alpha}(B_2)$ for every $\gamma\in\R$. For $M>0$, $0\le w\le M$ and $\gamma>0$, H\"older continuity of the power function gives
$\|w^\gamma\|_{\Gamma^{\alpha\min\{\gamma,1\}}}\le C(M,\gamma)\|w\|_{\Gamma^\alpha}^{\min\{\gamma,1\}}$.

To obtain local bounds up to the boundary, we first extend nonnegative subsolutions by zero.

\begin{lemma}\label{lem:ext}
Let $0\le w\in\Ss$ and $0\le V$ with $Vw\in L^{\frac{2Q}{Q+2}}(\Omega)$ satisfy $\int_\Omega\nH w\cdot\nH\phi\le\int_\Omega Vw\phi$ for all $0\le\phi\in\Ss$. Then the extensions $\bar w,\bar V$ by zero satisfy $\int_{\Hn}\nH\bar w\cdot\nH\phi\le\int_{\Hn}\bar V\bar w\phi$ for all $0\le\phi\in S^1(\Hn)$ with compact support.
\end{lemma}

\begin{proof}
For $0\le\phi\in C_c^\infty(\Hn)$ test with $\phi\min\{w/\delta,1\}\in\Ss$ and discard the nonnegative term $\delta^{-1}\int_{\{w<\delta\}}\phi|\nH w|^2$. Letting $\delta\downarrow0$ gives the claim since $\nH w=0$ a.e.\ on $\{w=0\}$. Nonnegative smooth approximation gives the general case.
\end{proof}

\begin{lemma}\label{lem:epsreg}
There exist $\eta_0,C>0$ depending only on $Q$ with the following property. Suppose $q\in[\frac{p+1}{2},p]$ and $0\le w\in\Ss$ satisfies $-\Lap w\le w^q$ weakly in $\Omega$. If $\xi\in\Hn$, $0<s\le1$ and $\|w\|_{L^{p+1}(B(\xi,2s)\cap\Omega)}\le\eta_0$, then
\begin{equation*}
\sup_{B(\xi,s)\cap\Omega}w\le Cs^{-\frac{Q-2}{2}}\|w\|_{L^{p+1}(B(\xi,2s)\cap\Omega)} .
\end{equation*}
\end{lemma}

\begin{proof}
By Lemma~\ref{lem:ext} the zero extension $\bar w$ is a subsolution on $\Hn$. For $\sigma=2/(q-1)\ge\nu$, the function $w_s(\zeta)=s^\sigma\bar w(\xi\circ\delta_s\zeta)$ satisfies $-\Lap w_s\le w_s^q$ and
$\|w_s\|_{L^{p+1}(B(0,2))}=s^{\sigma-\nu}\|\bar w\|_{L^{p+1}(B(\xi,2s))}$.
It suffices to prove the estimate on $B_1\subset B_2$ centred at $0$.

Write $V=w^{q-1}$, $w_L=\min\{w,L\}$ and $g=\psi w w_L^{\beta-1}$ for a nonnegative cutoff $\psi$ in $B_2$ and $\beta\ge1$. Following the truncation argument of \cite{PP}, test the subsolution inequality with $\psi^2w w_L^{2\beta-2}$. Put
\[
 A_L=1+(2\beta-2)\mathbf 1_{\{w<L\}},\qquad
 E_L=\int\psi^2 w_L^{2\beta-2} A_L|\nH w|^2,\qquad
 F_L=\int|\nH\psi|^2 w^2w_L^{2\beta-2}.
\]
The term in which the derivative falls on $\psi^2$ is bounded by $2E_L^{1/2}F_L^{1/2}$, since $A_L\ge1$. Hence
\[
 E_L\le\int Vg^2+\tfrac12E_L+2F_L .
\]
On $\{w<L\}$ the derivative of $w w_L^{\beta-1}$ is $\beta w_L^{\beta-1}\nH w$, while on $\{w>L\}$ the factor $\beta$ is absent. As $\beta^2\le\beta(2\beta-1)$, we obtain
$\int|\nH g|^2\le2\beta E_L+2F_L$. Combining these estimates yields
\begin{equation}\label{eq:cacc}
\int|\nH g|^2\le4\beta\int Vg^2+10\beta\int|\nH\psi|^2w^2w_L^{2\beta-2}.
\end{equation}
Take $\beta=Q/(Q-2)$ and $\psi=1$ on $B_{3/2}$ with $|\nH\psi|\le C$. Since $(q-1)Q/2\le p+1$ and $q-1\ge(p-1)/2$,
\[
 \int Vg^2\le S^{-1}\|V\|_{L^{Q/2}(B_2)}\int|\nH g|^2
 \le C\eta_0^{(p-1)/2}\int|\nH g|^2
\]
for $\eta_0\le1$. Absorbing this term in \eqref{eq:cacc} and letting $L\to\infty$ gives
$\|w\|_{L^{(p+1)\beta}(B_{3/2})}\le C\|w\|_{L^{p+1}(B_2)}$.
Thus $\|V\|_{L^{q_0}(B_{3/2})}\le C$ for $q_0=Q^2/(2(Q-2))>Q/2$.

Now let $\beta\ge1$ and take $\psi$ supported in $B_{3/2}$. Write $q_0'=q_0/(q_0-1)$ and $\kappa=Q/(2q_0)$. The identity
$1/(2q_0')=(1-\kappa)/2+\kappa/(p+1)$ gives
\[
 4\beta\int Vg^2
 \le C\beta\|g\|_2^{2(1-\kappa)}\|g\|_{p+1}^{2\kappa}
 \le \tfrac S2\|g\|_{p+1}^2+C\beta^{1/(1-\kappa)}\|g\|_2^2 .
\]
Absorb the first term by the Sobolev inequality in \eqref{eq:cacc}. Letting $L\to\infty$ whenever $w^{2\beta}$ is integrable on the support of $\psi$, we obtain
\[
 \|\psi w^\beta\|^2_{L^{p+1}}\le C\beta^{1/(1-\kappa)}
 (1+\|\nH\psi\|_\infty^2)\int_{\operatorname{supp}\psi}w^{2\beta},
 \qquad \kappa=\frac{Q}{2q_0}<1.
\]
Set $\beta_k=(Q/(Q-2))^k$ and $R_k=1+2^{-k}$ for $k\ge1$. Take $\psi=1$ on $B_{R_{k+1}}$ with support in $B_{R_k}$ and $|\nH\psi|\le C2^k$. Since $2\beta_1=p+1$ and $(p+1)\beta_k=2\beta_{k+1}$, the preceding inequality gives
\[
 \|w\|_{L^{2\beta_{k+1}}(B_{R_{k+1}})}
 \le \big(C4^k\beta_k^{1/(1-\kappa)}\big)^{1/(2\beta_k)}
       \|w\|_{L^{2\beta_k}(B_{R_k})}.
\]
The logarithm of the product of these factors is bounded by $C\sum_{k\ge1}(1+k)/\beta_k<\infty$. Iteration and passage to the limit give
$\|w\|_{L^\infty(B_1)}\le C\|w\|_{L^{p+1}(B_2)}$. Undoing the initial change of variables gives the factor $s^{-\nu}$.
\end{proof}

\begin{remark}\label{rem:local-source}
On an interior ball the proof applies directly, without zero extension. If $-\Lap f=f_+^q+h$ with $h$ bounded, convex approximation gives $-\Lap|f|\le |f|^q+|h|$. The estimate therefore applies to $w=|f|+\|h\|_\infty^{1/q}$ when its local $L^{p+1}$ norm is small. If $-\Lap f=af$ with $a$ bounded, \eqref{eq:cacc} and Moser iteration with $V=|a|$ bound the supremum of $|f|$ by its $L^{p+1}$ norm on a larger ball times a constant depending on the radii, $Q$ and $\|a\|_\infty$. This linear estimate requires no smallness assumption and extends to Dirichlet solutions across the boundary by Lemma~\ref{lem:ext}.
\end{remark}

\begin{lemma}\label{lem:pot}
For $a>2$, $a\ne Q$ and $\xi\in\Hn$,
\[
 \int_{\Hn}|\eta^{-1}\circ\xi|^{2-Q}(1+|\eta|)^{-a}d\eta
 \le C_{Q,a}(1+|\xi|)^{-\min\{a-2,Q-2\}}.
\]
\end{lemma}

\begin{proof}
Write $R=|\xi|$. The integral is bounded for $R\le1$ by local integrability of the kernel and $a>2$. Let $R>1$. By the triangle inequality for the gauge \cite{Cy} and polar integration, the regions $|\eta|<R/2$ and $|\eta^{-1}\circ\xi|<R/2$ contribute at most
\[
 CR^{2-Q}\int_0^{R/2}(1+\varrho)^{-a}\varrho^{Q-1}\,d\varrho
 \le CR^{2-Q}\max\{1,R^{Q-a}\}
 \qquad\text{and}\qquad CR^{2-a},
\]
respectively. On the complement $|\eta|\le3|\eta^{-1}\circ\xi|$, so the remaining integral is at most $C\int_{R/2}^\infty\varrho^{1-a}\,d\varrho=O(R^{2-a})$.
\end{proof}

\section{Explicit constants and the normalization of \texorpdfstring{$c_2$}{c2}}\label{app:const}

Put $s=|z|^2$, $F=(1+s)^2+t^2$ and $K_n=\pi^n/(n-1)!$. Denote the beta function by $B$.
\begin{proposition}\label{prop:constants}
Let $n\ge1$, $Q=2n+2$, $c_0=(2n)^n$.
\begin{enumerate}[(i)]
\item $C_2=c_0^p\frac{\pi^n}{n!}B(\frac12,\frac{n+1}{2})$, $S_U=c_0^{p+1}K_nB(\frac12,n+\frac12)B(n,n+1)$ and $\gamma_Q=\frac{c_0}{C_2}=\frac{n!}{4n^2\pi^nB(\frac12,\frac{n+1}{2})}$. In particular, $\gamma_4=\frac1{8\pi}$.
\item $Z_0=nc_0F^{-\frac n2-1}\big(1-s^2-t^2\big)$ and $C_3=-\int U^{p-1}Z_0=\frac{(Q-2)^2}{2(Q+2)}C_2$.
\item $C_4=C_5^h=\frac{(Q-2)^2}{4Q}S_U$ and $C_5^v=\frac{(Q-2)^2}{16Q}S_U$.
\item With $C_0=\frac{(Q-2)S_U}{2QC_2^2}$, the constants in Theorems~\ref{thm:1}--\ref{thm:4} are
\[
\begin{aligned}
\frac{C_2^2}{pS_U}&=\frac{(Q-2)^2}{2Q(Q+2)C_0},&
 b_3&=\frac{(Q-2)^2}{2(Q+2)C_0},\\
 b_h&=\frac{2}{(Q+2)C_0},&
 b_v&=\frac{8}{(Q+2)C_0}.
\end{aligned}
\]
\end{enumerate}
\end{proposition}

\begin{proof}
(i) In polar coordinates on $\C^n$, integration of a function of $s=|z|^2$ uses the measure $K_n s^{n-1}\,ds$. With $t=(1+s)r$, the integral factors as
\[
 K_n\int_{\R}\frac{|r|^{2b}}{(1+r^2)^c}\,dr
     \int_0^\infty s^{a+n-1}(1+s)^{2b+1-2c}\,ds .
\]
Substituting $r^2$ in the first factor and using the beta integral in both factors gives, for $a,b\ge0$ and $2c>2b+1+a+n$,
\begin{equation}\label{eq:Iabc}
 I(a,b,c)=\int_{\Hn}s^a|t|^{2b}F^{-c}
 =K_n B\big(b+\tfrac12,c-b-\tfrac12\big)\,B\big(a+n,2c-2b-1-a-n\big).
\end{equation}
Use $C_2=c_0^pI(0,0,\frac{n+2}{2})$, $S_U=c_0^{p+1}I(0,0,n+1)$ and $B(n,1)=1/n$. To identify $\gamma_Q$, observe that as $\theta\downarrow0$,
\[
 \theta^{-\nu}U_{\theta,0}\longrightarrow c_0|\cdot|^{2-Q}
       \quad\text{in }L^1_\loc(\Hn),\qquad
 \theta^{-\nu}U_{\theta,0}^p\rightharpoonup C_2\delta_0
       \quad\text{as measures}.
\]
Indeed the first family is dominated by $c_0|\cdot|^{2-Q}$, which is locally integrable. For any $\phi\in C_c^\infty(\Hn)$ the change of variables $\eta=\delta_\theta\zeta$ gives
\[
 \theta^{-\nu}\int_{\Hn}U_{\theta,0}^p\phi
 =\int_{\Hn}U^p(\zeta)\phi(\delta_\theta\zeta)\,d\zeta
 \longrightarrow C_2\phi(0)
\]
because $Q-\nu(p+1)=0$. Passing to the limit in the bubble equation gives $\gamma_Q C_2=c_0$ since $-\Lap\Gamma=\delta_0$. For $n=1$ we have $C_2=16\pi$.

(ii) Substituting $\cD F=4s(1+s)+4t^2$ in \eqref{eq:Z0} gives the stated formula for $Z_0$. Since $\operatorname{div}\cD=Q$, integration by parts yields
\[
 -\int U^{p-1}Z_0
 =-\frac1p\int\cD(U^p)-\nu C_2
 =\left(\frac Qp-\nu\right)C_2=C_3 .
\]

(iii) To compute the translation norms, differentiate $F$ along the right-invariant fields. For each $j$,
\[
 \tW_j F=4\big((1+s)x_j-ty_j\big),\qquad
 \tW_{n+j} F=4\big((1+s)y_j+tx_j\big).
\]
The mixed terms cancel on squaring, so $\sum_{a\in\cI_h}(\tW_a F)^2=16sF$. Differentiating $U=c_0F^{-n/2}$ gives
\begin{equation}\label{eq:WU}
 \sum_{a\in\cI_h}Z_a^2=4n^2c_0^2s F^{-n-1},\qquad
 TU=-nc_0tF^{-n/2-1}.
\end{equation}
By \eqref{eq:mode-gram}, $C_5^h=2nc_0^{p+1}I(1,0,n+2)$ and $C_5^v=n^2c_0^{p+1}I(0,1,n+3)$. For the two ratios, the recurrence $B(x+1,y)=x B(x,y)/(x+y)$ gives
\[
 \begin{aligned}
 \frac{I(1,0,n+2)}{I(0,0,n+1)}
 &=\frac{n+1/2}{n+1}\,\frac{n(n+1)}{(2n+1)(2n+2)}
   =\frac{n}{4(n+1)},\\
 \frac{C_5^v}{C_5^h}
 &=\frac{n}{2}\,\frac{I(0,1,n+3)}{I(1,0,n+2)}
   =\frac{n}{2}\,\frac{1}{2(n+2)}\,\frac{n+2}{n}=\frac14 .
 \end{aligned}
\]
Thus $C_5^h=4C_5^v=n^2S_U/(2n+2)$. Since $(1-s^2-t^2)^2+4sF+4t^2=F^2$, \eqref{eq:WU} and part~(ii) give
\[
       Z_0^2+\sum_{a\in\cI_h}Z_a^2+4(TU)^2=n^2 U^2 .
\]
Integrating against $U^{p-1}$ gives $C_4=n^2 S_U-2nC_5^h-4C_5^v=C_5^h$.

(iv) Substitute the values of $C_3,C_4,C_5^h,C_5^v$ into \eqref{eq:b} and the definitions of $b_h,b_v$, using \eqref{eq:const} and $p(Q-2)=Q+2$.
\end{proof}

\begin{corollary}\label{cor:explicit}
Let $m=1$ and use the notation of Corollary~\ref{cor:m1}. Assume $\det\mathbf H_{hh}\ne0$ for the translation formulas. Then
\begin{equation*}
\lim_{\eps\to0}\eps\|u_\eps\|^2_{L^\infty(\Omega)}=\frac{c_0^2\tau(\xi^0)}{C_0}.
\end{equation*}
The first eigenvalue is $\mu_1=1/(p-\eps)$. The horizontal and vertical eigenvalues are, respectively,
\begin{gather*}
 1+\frac{\lambda^2\nu_k}{(Q+2)\tau(\xi^0)}\eps^{\frac{Q}{Q-2}}+o\big(\eps^{\frac{Q}{Q-2}}\big),\\
 1+\frac{4\lambda^4}{(Q+2)\tau(\xi^0)}\Big(T^2\tau(\xi^0)-\mathbf h^T\mathbf H_{hh}^{-1}\mathbf h\Big)\eps^{\frac{Q+2}{Q-2}}+o\big(\eps^{\frac{Q+2}{Q-2}}\big).
\end{gather*}
The dilation eigenvalue is $\mu_{2n+3}=1+\frac{(Q-2)^2}{Q+2}\eps+o(\eps)$.
\end{corollary}

\begin{proof}
Lemma~\ref{lem:uloc}(iii) and Proposition~\ref{prop:uU} give $\|u_\eps\|_\infty=\theta^{-\nu}(c_0+o(1))$. Since $\theta^{Q-2}=\lambda^{Q-2}\eps(1+o(1))$ and $\lambda^{Q-2}=C_0/\tau(\xi^0)$ by (C1), this proves the first limit. For the eigenvalues, use Proposition~\ref{prop:constants}(iv) in Corollary~\ref{cor:m1} and Theorem~\ref{thm:4}, with $\rho^3_1=2C_0$ by \eqref{eq:A13}.
\end{proof}

\medskip
\noindent For the coefficient of the logarithmic term in \eqref{eq:Ups}, condition (C1) in \eqref{eq:C12} gives $\Lambda_i(\mathcal M_2\Lambda)_i=c_2/((Q-2)c_1)$, while the localized Pohozaev identity in Proposition~\ref{prop:crit} gives $C_0$ for the same quantity. Hence $c_2=(Q-2)C_0c_1=(Q-2)^2S_U/(2Q)$, in agreement with Proposition~\ref{prop:ex-energy}.

With ordered pairs in \eqref{eq:Ups} and the bubble scale of \cite{CKL}, the corresponding Euclidean coefficient is $\frac{(N-2)^2}{2N}\int_{\R^N}U^{p+1}$. The coefficient in the preprint version of \cite{CKL} is half this value.

In the unit ball of $\R^3$, take $m=1$ and $U=3^{1/4}(1+|x|^2)^{-1/2}$. Here $\tau(0)=1/(4\pi)$, $C_2=\int U^5=4\pi 3^{1/4}$ and $S_U=\int U^6=3\sqrt3\pi^2/4$. For the positive radial Dirichlet solution of $-\Delta w_\eps=3w_\eps^{5-\eps}$, Atkinson and Peletier proved $\eps w_\eps(0)^2\to32/\pi$ (see \cite{Han}). Thus $u_\eps=3^{1/(4-\eps)}w_\eps$ solves $-\Delta u_\eps=u_\eps^{5-\eps}$ and
\[
 \lim_{\eps\to0}\eps\|u_\eps\|_\infty^2=\frac{32\sqrt3}{\pi}
 =\frac{U(0)^2\tau(0)}{C_0},\qquad C_0=\frac{S_U}{6C_2^2}=\frac1{128}.
\]
Halving $c_2$ would give $C_0=1/256$ and the limit $64\sqrt3/\pi$.

\section*{Declarations}

\noindent\textbf{Acknowledgements.}
Z. Tang is partially supported by NSFC grants 12471099 and 12271223.

\smallskip
\noindent\textbf{Data availability.}
No datasets were generated or analysed during this study.

\smallskip
\noindent\textbf{Competing interests.}
The authors declare that they have no competing interests.

\smallskip
\noindent\textbf{Use of generative AI.}
The authors used OpenAI models to explore proof strategies, check calculations, and
revise the exposition. The authors take responsibility for the final manuscript.

\end{document}